\documentclass[11pt]{article}

\usepackage[T1]{fontenc}
\usepackage[utf8]{inputenc}
\usepackage{lmodern}
\usepackage[a4paper,margin=1in]{geometry}
\usepackage{amsmath,amssymb,amsthm,mathtools}
\usepackage{microtype}
\usepackage[colorlinks=true,linkcolor=blue,citecolor=blue,urlcolor=blue]{hyperref}
\usepackage{esint}
\usepackage{comment}
\usepackage[section]{placeins}
\usepackage{graphicx}
\numberwithin{equation}{section}
\theoremstyle{plain}
\newtheorem{theorem}{Theorem}[section]
\newtheorem{proposition}[theorem]{Proposition}
\newtheorem{lemma}[theorem]{Lemma}

\theoremstyle{definition}
\newtheorem{definition}[theorem]{Definition}
\theoremstyle{remark}
\newtheorem{remark}[theorem]{Remark}
\usepackage{amssymb}
\usepackage{float}

\usepackage{mathrsfs}
\DeclareMathOperator{\dist}{dist}
\newcommand{\R}{\mathbb R}
\newcommand{\Z}{\mathbb Z}
\newcommand{\T}{\mathbb T}

\newcommand{\C}{\mathbb C}

\usepackage{xcolor}

\usepackage{algorithm}
\usepackage{algpseudocode}
\usepackage{float}

\usepackage{bm,enumitem,booktabs}
\theoremstyle{definition}

\newcommand{\sgn}{\operatorname{sgn}}
\newcommand{\tr}{\operatorname{tr}}
\newcommand{\pv}{\operatorname{p.v.}}
\newcommand{\V}{\mathcal V}
\newcommand{\K}{K_{\mathrm{BS}}}

\newcommand{\norm}[1]{\left\lVert#1\right\rVert}
\newcommand{\ann}{\mathrm{ann}}
\newcommand{\far}{\mathrm{far}}
\newcommand{\loc}{\mathrm{loc}}
\DeclareMathOperator{\Log}{Log}

\usepackage{todonotes} 
\usepackage{xcolor}

\renewcommand{\leq}{\leqslant}
\renewcommand{\geq}{\geqslant} 

\title{Instantaneous loss of \texorpdfstring{$C^1$}{C1} and
\texorpdfstring{$C^1$}{C1}-Dini boundary regularity for 2D Euler vortex patches}

\author{%
  J.\,C. Cantero\textsuperscript{1},\quad
  T. Hmidi\textsuperscript{2},\quad
  H. Houamed\textsuperscript{3},\quad
  M. Magaña\textsuperscript{1},\quad
  J. Mateu\textsuperscript{1,4}\\[0.8em]
  {\small\textsuperscript{1}Departament de Matemàtiques,
  Universitat Autònoma de Barcelona,}\\[-0.1em]
  {\small 08193 Bellaterra, Barcelona, Spain}\\[0.3em]
  {\small\textsuperscript{2}Division of Science, New York University Abu Dhabi,
  Abu Dhabi, UAE}\\[0.3em]
  {\small\textsuperscript{3}Department of Mathematics, Koç University,
  Istanbul, Türkiye}\\[0.3em]
  {\small\textsuperscript{4}Centre de Recerca Matemàtica,
  08193 Bellaterra, Barcelona, Spain}\\[0.7em]
  {\footnotesize
    \href{mailto:juancarlos.cantero@uab.cat}{\nolinkurl{juancarlos.cantero@uab.cat}}
    \quad
    \href{mailto:th2644@nyu.edu}{\nolinkurl{th2644@nyu.edu}}
    \quad
    \href{mailto:hhouamed@ku.edu.tr}{\nolinkurl{hhouamed@ku.edu.tr}}}\\[0.15em]
  {\footnotesize
    \href{mailto:marc.magana@uab.cat}{\nolinkurl{marc.magana@uab.cat}}
    \quad
    \href{mailto:joan.mateu@uab.cat}{\nolinkurl{joan.mateu@uab.cat}}}%
}

\date{}

\begin{document}
\maketitle

\begin{abstract}
For every prescribed finite time \(T>0\), we construct  vortex patches for the two-dimensional Euler equations whose initial boundaries are arbitrarily close to a circle in \(C^1\). Their boundaries remain Lipschitz on \([0,T]\) and continuously differentiable away from a single material point. At that point, the tangent line is lost instantaneously and fails to exist at every time \(t\in(0,T]\setminus 2\pi\mathbb Z\), while geometric \(C^1\) regularity is recovered at the exceptional times \(t\in[0,T]\cap 2\pi\mathbb Z\).

We also construct a second family of patches whose boundaries remain \(C^1\) throughout \([0,T]\), but whose unit tangents lose Dini continuity at every nonexceptional time and recover it at the same exceptional times.  

The proof relies on a new reformulation of the contour dynamics
equation in terms of the material tangent vector, based on a separation of small and large-scale interactions and a precise
description of the nonlocal influence of the global boundary
geometry on the dynamics near the distinguished particle.
The coupling between the leading even profile and the weighted
odd correction generates persistent angular oscillations at
arbitrarily small scales. A closed linear system governing
the associated determinants reveals the mechanism responsible
for the loss of regularity and identifies the exceptional times
at which these oscillations collapse.
\end{abstract} 

\tableofcontents

\section{Introduction and main results}
\subsection{The vortex patch problem}Vortex patches are an important family of weak solutions to the two-dimensional incompressible Euler equations. In vorticity form on $\R^2$, these read
\begin{equation}\label{eq:euler} \partial_t\varpi+v\cdot\nabla\varpi=0,\qquad
 v=K_{\rm BS}*\varpi,\qquad K_{\rm BS}(x)=\frac{x^\perp}{2\pi|x|^2},
\end{equation}
where $x^\perp=(-x_2,x_1)$. A vortex patch is a solution with initial vorticity $\varpi(0)=\mathbf 1_{D_0}$, where $D_0$ is a bounded simply connected domain. The vorticity is normalized to one on the patch, any other constant amounts to a rescaling of time.
\\
By Yudovich's theorem \cite{Yudovich}, the initial vorticity determines
a unique global solution in the class of bounded integrable vorticities.
The associated area-preserving flow $\Phi_t$ transports the vorticity,
so that the solution remains a vortex patch,
\[
 \varpi(t)=\mathbf 1_{D_t},\qquad D_t=\Phi_t(D_0),\qquad
 \partial D_t=\Phi_t(\partial D_0).
\]
Since $\Phi_t$ is a homeomorphism, $D_t$ remains a bounded simply
connected domain with the same area as $D_0$. In particular, the Jordan
curve structure of the boundary is preserved. However, the general
log-Lipschitz regularity of the velocity does not ensure the persistence
of finer geometric properties of the interface, such as the existence
of a tangent line.
\\
This raises a natural question: does an initially $C^1$ vortex patch
boundary retain a tangent line at every point, even for a short time?
In this paper, we construct patches for which the tangent line
disappears instantaneously at a single material point and reappears
at explicitly determined times. For a second family of patches,
the tangent remains continuous throughout the evolution, but loses
and recovers Dini continuity at the same times.
Both phenomena occur for initial boundaries arbitrarily close
to the circle in $C^1$.
The problem of persistence of vortex patch boundary regularity
has a long history. Early numerical investigations of the contour
dynamics equation suggested the possible formation of singularities
in finite time, lending support to a conjecture of Majda
\cite{Majda1986,Buttke1989}. These numerical observations were
subsequently challenged by Dritschel and McIntyre
\cite{DritschelMcIntyre1990}.

The contour dynamics formulation, originally developed
as a numerical method by Zabusky, Hughes and Roberts
\cite{ZHR1979}, reduces the evolution of a vortex patch
to a nonlinear integro-differential equation for its
boundary. Constantin and Titi \cite{CT} investigated the
dynamics of nearly circular vortex patches and derived
a hierarchy of nonlinear, area-preserving approximate
equations. Bertozzi \cite{Bertozzi} subsequently established
local well-posedness of the contour dynamics equation
for regular $C^{k,\alpha}$ Jordan curves, with $k\geq 1$
and $0<\alpha<1$, leaving open the fundamental question
of global persistence of boundary regularity.
This question was settled by the fundamental work of Chemin \cite{Chemin,Chemin1995}, who
established the global persistence of $C^{1,\alpha}$
regularity for every $0<\alpha<1$. His approach relies on
the propagation of striated regularity, combined with
a logarithmic estimate for the Lipschitz norm of the
velocity. 
Bertozzi and
Constantin \cite{BC} subsequently gave an alternative proof based on
the evolution of a defining function and the cancellation properties
of the associated singular integrals. Notice that a more direct proof, relying
on an elementary algebraic argument, was later provided by Serfati
\cite{Serfati}.
\\
The restriction $0<\alpha<1$ in Chemin's theorem is not merely
technical. At the upper endpoint, Kiselev and Luo \cite{KL}
established global persistence of $W^{2,p}$ regularity for
$1<p<\infty$ and proved ill-posedness in both $C^2$ and $C^{1,1}$.
More precisely, they constructed $C^2$ vortex patches whose
curvature becomes unbounded immediately and whose $C^2$ regularity
is recovered at discrete times. Their analysis identifies a
dispersive Hilbert transform term in the evolution equation
for the curvature.

Related endpoint phenomena arise in the classical theory of the
incompressible Euler equations. Bourgain and Li \cite{BourgainLi2015}
and Elgindi and Masmoudi
\cite{ElgindiMasmoudi2014,ElgindiMasmoudi2020}
established strong ill-posedness for the velocity in the integer
spaces $C^m$, $m\geq1$, using different approaches. In the case
$m=1$, the former exploit anisotropic deformations of the
Lagrangian flow, while the latter rely on the nonlocal structure
of the pressure and suitable commutator estimates. For vortex
patches, the jump in vorticity already precludes a globally
$C^1$ velocity, even for smooth interfaces. The corresponding
geometric question concerns the persistence of the tangent
direction along the transported boundary.

The difficulty at the lower endpoint $C^1$ is already apparent
in the approach of Bertozzi and Constantin \cite{BC}.
Indeed, the cancellation underlying their argument allows one
to control the stretching term through a singular integral
involving increments of the tangent vector field. While this
estimate preserves H\"older regularity, it entails a logarithmic
loss at the level of general moduli of continuity.
In particular, mere continuity is insufficient to guarantee
the absolute convergence of the singular integral.
Even the Dini condition, although sufficient to ensure this
convergence, does not in general yield a closed estimate
in the same regularity class.\\
Recently, Lee \cite{Lee} introduced an approach based on the
coupled evolution of the contour and its Hilbert transform.
Under suitable structural assumptions on the modulus of
continuity, he established a local persistence result with
a logarithmic loss of regularity. Whether this loss is
intrinsic to the evolution of the patch boundary remains
a delicate question, closely related to the interplay between
different scales and the cancellations governing the evolution
of the tangent direction.

Our results show that a genuine loss of modulus can occur,
leading in particular to the instantaneous breakdown of
Dini continuity.

In a related recent work, Soler \cite{Soler2026} established local
well-posedness for vortex patches whose unit tangent  belongs to the critical Besov
space $B_{p,1}^{1/p}$, $1<p<\infty$, a condition which
allows for non-Dini continuous tangents. He also proved
the failure of continuous dependence in geometric $C^1$
and in weaker Besov topologies. The question of whether
an individual initially $C^1$ patch can lose continuity
of its tangent remains open in that work. Our
Theorem~\ref{thm:main} answers this question.

\medskip
\noindent
\textbf{Related active scalar equations.}
The regularity theory of Euler vortex patches extends to a
broader class of nonlinear transport equations. Cantero, Mateu,
Orobitg and Verdera \cite{CMOV} proved persistence of
$C^{1,\alpha}$ regularity for patches in $\R^n$ whose velocities
are generated by odd kernels, homogeneous of degree $1-n$
and smooth away from the origin. This class includes the
Biot--Savart kernel, Newtonian aggregation in $\R^n$ and the
three-dimensional quasi-geostrophic equation. Verdera
\cite{Verdera} subsequently gave a simplified proof in the
planar case.
At the $C^2$ endpoint, Cantero and Maga\~na
\cite{CanteroMagana} extended the analysis of Kiselev and Luo
to velocities of the form
\[
 v=L(\nabla N)*\mathbf{1}_{D_t},
\]
where $N$ denotes the Newtonian potential and $L$ is a linear
map of the plane. Their results highlight the influence of
the algebraic structure of the kernel on the persistence of
boundary regularity. In particular, while the Euler equations
correspond to a rotation by $\pi/2$, $C^2$ regularity persists
when $L$ is a multiple of the identity, as in the aggregation
equation.

In a related context, Hmidi and Li \cite{HmidiLi2019}
established local well-posedness for the planar Newtonian
aggregation equation in the critical Dini class for symmetric
patches bounded by two graphs. Their framework allows for
cusp singularities at the endpoints, as Dini regularity is
required only along each branch separately.

For more singular kernels, an extensive literature is devoted
to the generalized surface quasi-geostrophic equations
$\mathrm{SQG}_\alpha$, which interpolate between the Euler
equations ($\alpha=0$) and the SQG equation ($\alpha=1$),
with the convention
\[
 v=\nabla^\perp(-\Delta)^{-1+\alpha/2}\theta
\]
up to an overall sign. Early numerical investigations by
C\'ordoba, Fontelos, Mancho and Rodrigo \cite{CFMR2005}
provided evidence of finite-time singularity formation in
this family. Rodrigo \cite{Rodrigo2005} established local
existence for smooth SQG fronts through a Nash--Moser
iteration, while Gancedo \cite{Gancedo2008} developed a
local existence theory in Sobolev spaces for
$0<\alpha\leq1$. Uniqueness for SQG patches was subsequently
proved by A.~C\'ordoba, D.~C\'ordoba and Gancedo \cite{CCG2018}. Gancedo, Nguyen and Patel \cite{GNP2022}
obtained local well-posedness in $H^{2+s}$ for arbitrarily
small $s>0$. In a recent preprint, Chen and Sun \cite{chen2026} reached the endpoint $H^2$ for SQG patches and uniqueness at the same regularity in the generalized case for $0<\alpha<1$. In contrast, Kiselev and Luo
\cite{KiselevLuo2025} established strong ill-posedness in
every $C^{2,\beta}$ space with $0\leq\beta<1$, showing that
the instability extends beyond integer regularity.

A unified approach to Sobolev regularity for a family of
radial interaction potentials was recently developed by
Maga\~na \cite{Magana}, who established local $H^3$
persistence under an arc-chord condition. This framework
encompasses the Euler, generalized SQG and shallow-water
quasi-geostrophic equations.

\medskip
\noindent
\textbf{Singular vortex patches.}
A different line of research concerns the evolution of
vortex patches with initially singular boundaries.
Danchin \cite{Danchin,DanchinCusp}, see also Chemin \cite{Chemin1995}, established propagation
of regularity away from the transported singular set and
investigated the persistence of cusps under quantitative
assumptions on their geometry. Such localized estimates
may deteriorate as one approaches the singular set,
whereas the description of its evolving geometry requires
control across arbitrarily small scales.

Elgindi and Jeong \cite{EJ1} obtained such control for
patches with corners meeting at the origin and global
$m$-fold rotational symmetry, $m\geq3$. Within suitable
scale-invariant spaces, they established global
well-posedness and derived a closed system of ordinary
differential equations governing the angles of the incident
rays. Their framework also accommodates logarithmic spirals.
For more general configurations, they identified obstructions
to the continuous evolution of corners, including generic
obstructions for right angles and for configurations whose
rotational symmetry is restricted to a neighborhood of
the vertex. Their companion work \cite{EJ2} exhibits
periodic angular dynamics as well as examples of cusping
and spiraling in infinite time.

More recently, Elgindi and Jo \cite{EJo} established
instantaneous cusp formation from acute corners.
Their quantitative result concerns the area fraction
occupied by the patch near the transported vertex.
More precisely, as $r\downarrow0$, they identify times
$t=\eta(r)\to0$ at which this fraction tends to zero.
For the exceptional opening $\pi/2$, Huang, Tong and
Zheng \cite{HTZ} constructed uniformly rotating
$m$-fold symmetric patches with right-angle corners
for every $m\geq12$. The vertices of these patches
lie away from the center of rotation and their openings
are preserved by the rigid motion.

In the preceding works on singular patches, the singularity
is already present in the initial configuration. In the
present paper, we start from a regular $C^1$ interface
and show that the flow itself generates a singularity.
More precisely, at every fixed nonexceptional time,
the limiting secant directions on each side of the
distinguished particle fill a nontrivial arc. Consequently,
even a one-sided tangent line fails to exist.
The underlying mechanism is the accumulation, over
infinitely many scales, of an angular perturbation
whose amplitude vanishes at the distinguished particle.

\subsection{First main contribution: Loss and recovery of \texorpdfstring{$C^1$}{C1} regularity}

Let $\mathbb T=\mathbb R/(2\pi\mathbb Z)$, $e(\varphi)=(\cos\varphi,\sin\varphi)$,
$e_1=(1,0)$ and $e_2=(0,1)$. We orient curves counterclockwise and use
the reference circle $\gamma_{\rm circ}(\theta)=(\sin\theta,-\cos\theta)$.
For a material parametrization we write
\begin{equation}\label{intro:material}
 \partial_t\gamma(t,\theta)=v(t,\gamma(t,\theta)),\qquad
 w(t,\theta)=\partial_\theta\gamma(t,\theta).
\end{equation}
The label $\theta$ is arclength initially. We mark $\theta=0$ and set
$r=|\theta|$ near the mark. For $0<\delta<e^{-4}$ and $0<r\le\delta$, put
\begin{equation}\label{intro:weight}
 L(r)=\log(1/r),\qquad \lambda(r)=L(r)^{-1},\qquad
 \widehat\partial_r=r\partial_r .
\end{equation}

\begin{definition}[Admissible profile]\label{intro:profile}
Let $I\subset\mathbb R$ be a compact interval with nonempty interior containing
$0$. A function $Q\in C^2((0,\delta];I)$ is admissible if
\begin{equation}\label{eq:Q}
 Q=0\ \text{on }[\delta e^{-2},\delta],\qquad
 |\widehat\partial_r Q(r)|\le C\lambda(r),\qquad
 |\widehat\partial_r^2 Q (r) |\le C\lambda^2(r) .
\end{equation}
For such a profile define $b(0)=0$ and
\begin{equation}\label{intro:data}
 \begin{gathered}
 a(r)=-rQ'(r),\qquad b(\theta)=\operatorname{sgn}(\theta)a(|\theta|),\\
 q_-=\liminf_{r\downarrow0}Q(r),\qquad
 q_+=\limsup_{r\downarrow0}Q(r),\qquad J=[q_-,q_+] .
 \end{gathered}
\end{equation}
\end{definition}
The cluster set of $Q$ is $J$ by continuity. Although $a(r)\to0$, the
primitive $Q(r)=\int_r^\delta a(u)\,du/u$ may oscillate indefinitely.

\begin{theorem}[Geometric $C^1$ regularity]\label{thm:main}
Fix $0<\beta<1$, an admissible $Q$ and $T>0$. There exists
$\varepsilon_0=\varepsilon_0(T,Q,\beta)>0$ such that for each
$0<\varepsilon\le\varepsilon_0$ there is a bounded simply connected domain
$D_0^\varepsilon$ with the following properties.
\begin{enumerate}
\renewcommand{\labelenumi}{\textup{(\roman{enumi})}}
\item Its boundary admits a counterclockwise arclength parametrization
$\gamma_0^\varepsilon\in C^1(\mathbb T)\cap C^2_{\rm loc}(\mathbb T\setminus\{0\})$
with $\|\gamma_0^\varepsilon-\gamma_{\rm circ}\|_{C^1}\le C\varepsilon$ and
\begin{equation}\label{local-des}
 \partial_\theta\gamma_0^\varepsilon(\theta)
 =e(\theta+\varepsilon b(\theta)),\qquad |\theta|\le\delta .
\end{equation}
\item Its Yudovich evolution admits a uniformly Lipschitz material boundary
parametrization on $[0,T]$, with uniform $C^{1,\beta}$ bounds on each
compact arc of $\mathbb T\setminus\{0\}$.
\item For every $t\in[0,T]$,
\[
 \partial D_t^\varepsilon\text{ is geometrically }C^1
 \quad\Longleftrightarrow\quad q_-=q_+\quad\text{or}\quad t\in2\pi\mathbb Z .
\]
If $q_-<q_+$ and $t\notin2\pi\mathbb Z$, the boundary has no tangent
line at $\gamma(t,0)$.
\end{enumerate}
\end{theorem}

The figures below illustrate the local geometry of the constructed boundary and the emergence of angular oscillations near the distinguished particle
\begin{figure}[H]
    \centering
    \includegraphics[width=0.75\textwidth]{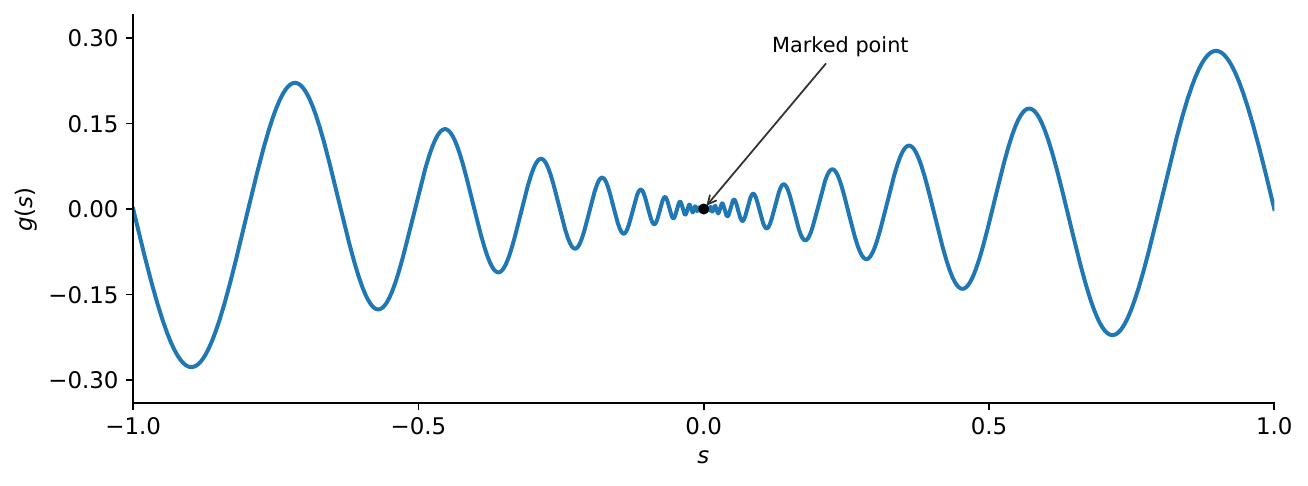}
    \caption{Schematic illustration of the boundary near the distinguished particle at a nonexceptional time in the case \(q_-<q_+\). The figure depicts the qualitative loss of a tangent line; the shape and scale of the oscillations are illustrative and do not represent a particular constructed profile.}
    \label{fig:oscillatory-patch}
\end{figure}
\begin{figure}[htbp]
    \centering
\includegraphics[width=0.7\textwidth]{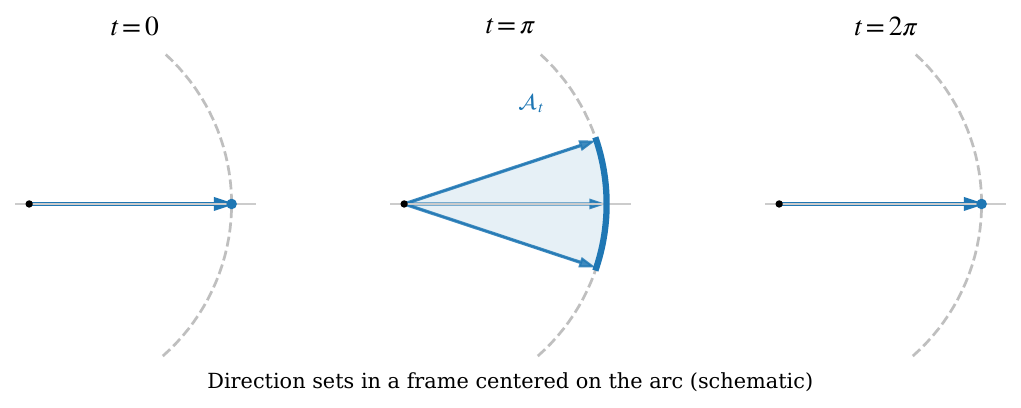}
    \caption{Schematic evolution of the set \(\mathcal A_t\) of limiting unit tangent directions as the boundary approaches the distinguished particle, in the case \(q_-<q_+\). The set is a nontrivial arc at \(t=\pi\) and reduces to a single direction at the exceptional times \(t=0\) and \(t=2\pi\). The three times shown are within the prescribed time interval when \(T\geq 2\pi\).}
    \label{fig:direction-arcs}
\end{figure}
\paragraph{Examples of admissible profiles.}
Write $x=L(r)$ and $Q(r)=F(x)$ near zero. Then $a(r)=F'(x)$ and
$\widehat\partial_r^2 Q(r)=F''(x)$. It suffices that $F$ be bounded,
$F'=O(x^{-1})$ and $F''=O(x^{-2})$ at infinity. In each example a smooth
cutoff away from zero enforces \eqref{eq:Q}.
\[
\begin{array}{c|c|c}
 F(x)& a(e^{-x}) & J\\ \hline
 \sin(\log(x)) &  x^{-1}\cos(\log(x)) &[-1,1]\\
 \sin(\log\log x)& (x\log x)^{-1}\cos(\log\log x)&[-1,1]
\end{array}
\]

\subsection{Second main contribution: Loss and recovery of Dini regularity}

In the case $q_-=q_+$, Theorem~\ref{thm:main} ensures
the persistence of $C^1$ regularity throughout the prescribed
time interval. We now investigate the persistence of the modulus
of continuity of the unit tangent 
on the Dini class.

\paragraph{Functional spaces.}

Let $\omega:[0,\pi]\to\mathbb R_+$ be a continuous,
nondecreasing concave function satisfying
$$
\omega(0)=0,\qquad \omega(h)>0,\quad h>0.
$$
We define $C^{1,\omega}(\mathbb T)$ as the space of functions
$\gamma\in C^1(\mathbb T)$ such that
$$
\|\gamma\|_{C^{1,\omega}}
:=
\|\gamma\|_{C^1}
+
\sup_{\theta\neq\eta}
\frac{|\partial_\theta\gamma(\theta)
-\partial_\theta\gamma(\eta)|}
{\omega(d_{\mathbb T}(\theta,\eta))}
<\infty.
$$

For a regular $C^1$ Jordan curve $\Gamma$, denote by $\tau$
its oriented unit tangent and by $d_\Gamma$ the shorter
arclength distance on $\Gamma$. The modulus of continuity
of $\tau$ is defined by
$$
\omega_\tau(h)
:=
\sup_{\substack{x,y\in\Gamma\\d_\Gamma(x,y)\leq h}}
|\tau(x)-\tau(y)|.
$$
We say that $\Gamma$ is of class $C^{1,\mathrm{Dini}}$ if
$$
\int_0^\delta\omega_\tau(h)\,\frac{dh}{h}<\infty.
$$
In particular, for every $\alpha\in(0,1)$, we have
$$
C^{1,\alpha}
\subsetneq C^{1,\mathrm{Dini}}
\subsetneq C^1.
$$

\paragraph{Assumptions on the modulus and the profile.}

We consider a modulus of continuity $\omega$ satisfying
\begin{equation}\label{eq:dini-modulus}
\int_0^\delta\omega(h)\,\frac{dh}{h}<\infty,
\qquad
\int_0^\delta\omega(h)L(h)\,\frac{dh}{h}=\infty.
\end{equation}
For an admissible profile $Q$, define
$$
D_Q(h):=\operatorname{osc}_{0<r\leq h}Q(r)
=\sup_{0<u,v\leq h}|Q(u)-Q(v)|.
$$
Recall that
$$
\lim_{h\downarrow0}D_Q(h)=q_+-q_-.
$$
We shall be interested in profiles
$Q\in C^\infty((0,\delta];I)$ satisfying
\begin{equation}\label{eq:dini-profile}
q_-=q_+=q_*,
\qquad
\int_0^\delta D_Q(h)\,\frac{dh}{h}=\infty.
\end{equation}
In addition, we impose the following compatibility and
decay conditions:
\begin{equation}\label{eq:dini-profile-bounds}
\begin{aligned}
|a(r)|+r|a'(r)|&\leq C\omega(r),
|a(r)|\leq C\lambda^2(r),\\[3pt]
|\widehat{\partial}_r a(r)|&\leq C\lambda^3(r),
\end{aligned}
\qquad 0<r\leq\delta,
\end{equation}
where $a(r)=-rQ'(r)$.
The existence of such a profile for every modulus satisfying
\eqref{eq:dini-modulus} will be established in
Section~\ref{sec:prescribed}.

\paragraph{Examples.}

The following examples are given near the origin, with
suitable smooth cutoffs for the profiles away from it.

\medskip
\noindent
\textbf{(i) Logarithmic modulus.}
Consider
$$
\omega(h)=\frac{1}{L(h)^2},
\qquad
Q(r)=\frac{1}{L(r)}.
$$
Then
$$
a(r)=-\frac{1}{L(r)^2},
\qquad
q_-=q_+=0,
\qquad
D_Q(h)=\frac{1}{L(h)}.
$$
Hence
$$
\int_0^\delta\omega(h)\,\frac{dh}{h}<\infty,
\qquad
\int_0^\delta D_Q(h)\,\frac{dh}{h}=\infty.
$$

\medskip
\noindent
\textbf{(ii) Iterated logarithmic moduli.}
For $0<p\leq1$, consider
$$
\omega(h)=
\frac{1}{L(h)^2(\log L(h))^p},
\qquad
Q(r)=
\frac{1}{L(r)(\log L(r))^p}.
$$
We have
$$
a(r)=-\omega(r)
\left(1+\frac{p}{\log L(r)}\right),
\qquad
q_-=q_+=0.
$$
Moreover,
$$
\int_0^\delta D_Q(h)\,\frac{dh}{h}
=
\int_{L(\delta)}^\infty
\frac{dx}{x(\log x)^p}
=\infty.
$$
In particular, the borderline case $p=1$ yields a divergence
of order $\log\log\log(1/h)$.

\medskip

We are now in a position to state our second main result.

\begin{theorem}[Loss and recovery of Dini regularity]
\label{intro:dini}
Fix $0<\beta<1$, $T>0$, and a pair $(\omega,Q)$ satisfying
\eqref{eq:dini-modulus}--\eqref{eq:dini-profile-bounds},
with $Q$ admissible and smooth away from the origin.
There exists $\varepsilon_0(T)>0$ such that, for every
$0<\varepsilon\leq\varepsilon_0(T)$, there is a bounded
simply connected domain $D_0^\varepsilon$ with the following
properties.

\begin{enumerate}
\item[(i)] \textbf{Initial geometry.}
Its boundary admits a counterclockwise arclength
parametrization
$$
\gamma_0^\varepsilon
\in C^{1,\omega}(\mathbb T)
\cap C^{\infty}_{\mathrm{loc}}(\mathbb T\setminus\{0\}),
$$
satisfying
$$
\partial_\theta\gamma_0^\varepsilon(\theta)
=e\big(\theta+\varepsilon b(\theta)\big),
\qquad |\theta|\leq\delta,
$$
and
$$
\|\gamma_0^\varepsilon-\gamma_{\mathrm{circ}}\|
_{C^{1,\omega}(\mathbb T)}
\leq C\varepsilon.
$$

\item[(ii)] \textbf{Persistence of $C^1$ regularity.}
Its Yudovich evolution
$\varpi^\varepsilon(t)=\mathbf 1_{D_t^\varepsilon}$
admits a regular material parametrization satisfying
$$
\gamma^\varepsilon(t,\cdot)
\in C^1(\mathbb T)
\cap C^{1,\beta}_{\mathrm{loc}}(\mathbb T\setminus\{0\}),
\qquad t\in[0,T].
$$

\item[(iii)] \textbf{Loss and recovery of Dini regularity.}
For every $t\in[0,T]$,
$$
{
\partial D_t^\varepsilon\in C^{1,\mathrm{Dini}}
\quad\Longleftrightarrow\quad
t\in2\pi\mathbb Z.
}
$$
\end{enumerate}
\end{theorem}

We prove Theorem~\ref{intro:dini} in Section~\ref{sec:scale-proof}.

\begin{remark}
The distinction between the two instability regimes is
entirely encoded in the oscillation of the profile $Q$.
More precisely,
$$
\begin{aligned}
\text{Loss of }C^1:
&\qquad
\lim_{h\downarrow0}D_Q(h)>0,
\\[6pt]
\text{Loss of }C^{1,\mathrm{Dini}}:
&\qquad
\lim_{h\downarrow0}D_Q(h)=0,
\qquad
\int_0^\delta D_Q(h)\,\frac{dh}{h}=\infty.
\end{aligned}
$$
The oscillation criterion for the  Dini class  is given in
Proposition~\ref{thm:law}.
\end{remark}

\subsection{Main steps of the proof}
\label{sec:strategy}

The two ill-posedness results established in this paper
originate from the same dynamical mechanism. They differ
essentially in the choice of the initial profile $Q$ and
in the precision of the estimates required to describe
the angular oscillation of the evolving tangent vector.
\\
Our approach relies on two successive decompositions.
The first separates the leading small-scale behavior of
the tangent vector near a distinguished particle from
the global geometry of the boundary. The second separates
the contributions of the different spatial scales in
the Biot--Savart integral. The interaction between these
scales gives rise to a coupled evolution system from which
we extract an exact law governing the angular variation
of the tangent.

\paragraph{Step 1. The tangent equation and the separation
of scales.}

Working in material coordinates, we introduce
$$
w(t,\theta)=\partial_\theta\gamma(t,\theta),
\qquad
C_w(\theta,\eta)
=\int_\eta^\theta w(\alpha)\,d\alpha.
$$ 
Differentiating the contour dynamics equation and exploiting
the cancellation at the diagonal, we obtain the closed
evolution equation
\begin{equation}\label{eq:intro-tangent-dynamics}
\partial_t w(\theta)
=
\mathcal V(w)(\theta)
:=
\int_{\mathbb T}
K_{\mathrm{BS}}\big(C_w(\theta,\eta)\big)
\Big[
w(\theta)\cdot
\big(w(\eta)-w(\theta)\big)^\perp
\Big]\,d\eta.
\end{equation}
Under a uniform chord-arc condition, the kernel has a
singularity of order $|\theta-\eta|^{-1}$. Estimating
the integral in absolute value therefore leads naturally
to the Dini integral of the modulus of continuity of $w$,
which may diverge at the $C^1$ endpoint.
To capture the cancellations between the different scales,
we introduce three unknowns $X=(W,U,Z)$ and seek a solution
of \eqref{eq:intro-tangent-dynamics} in the form
\begin{equation}\label{eq:intro-small-scale}
w(t,\theta)
=
\chi(\theta)
\Big[
W(t,Q(r))+b(\theta)U(t,Q(r))
\Big]
+Z(t,\theta),
\qquad r=|\theta|,
\end{equation}
where $\chi$ is a smooth cutoff localized near the
distinguished label $\theta=0$ and
$$
b(\theta)=\operatorname{sgn}(\theta)a(r),
\qquad
a(r)=-rQ'(r).
$$
\begin{figure}[htbp]
    \centering
    \includegraphics[width=0.85\textwidth]{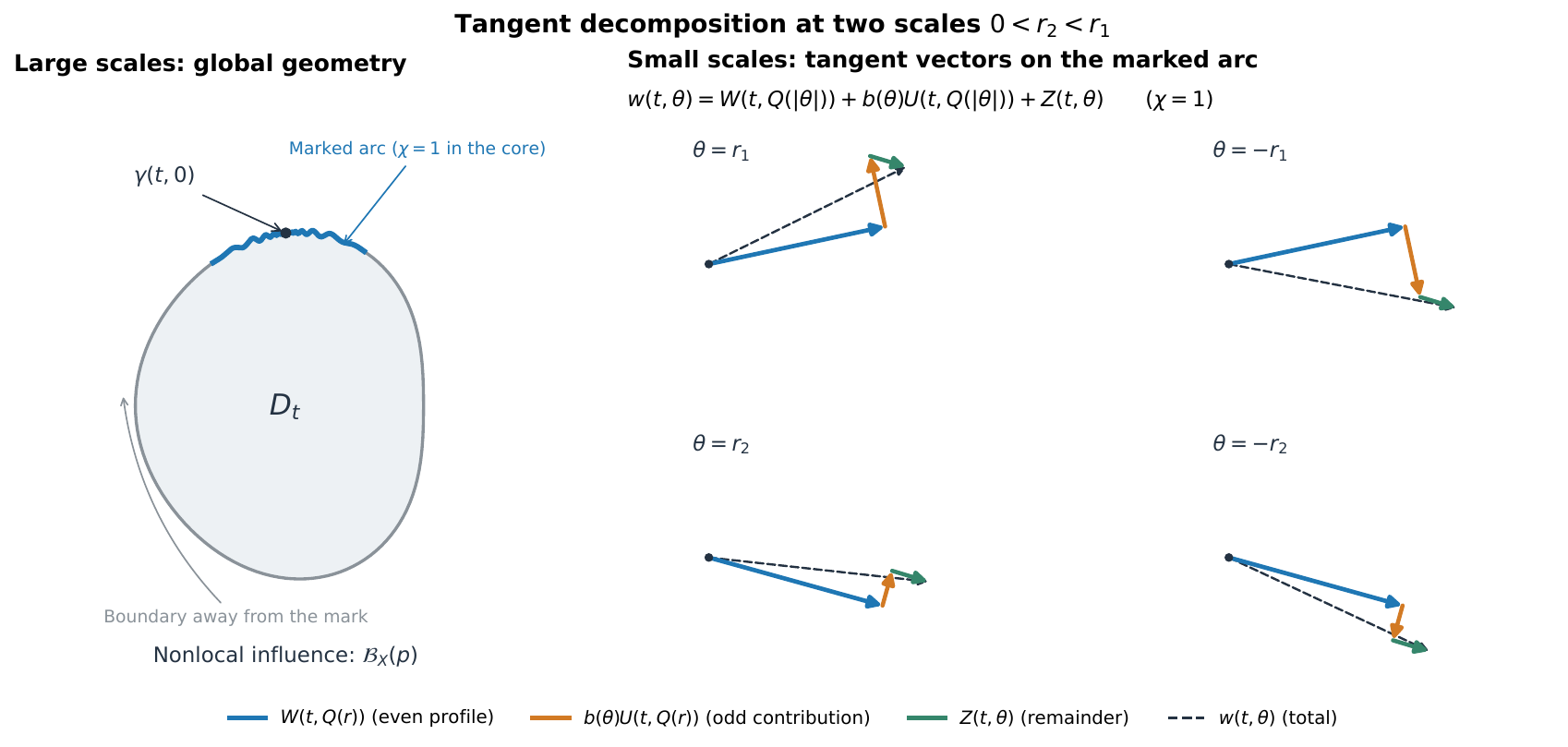}
    \caption{Separation of small and large scales in the tangent
    dynamics and decomposition into the even profile $W$,
    the odd contribution $bU$, and the remainder $Z$.}
    \label{fig:tangent-decomposition}
\end{figure}
The leading-order dynamics at small scales is described
by the two profiles $W(t,p)$ and $U(t,p)$, with $p\in I$
an independent variable. More precisely,
\begin{itemize}
\item The even profile $W(t,Q(r))$ determines the leading
direction of the tangent at scale $r$.

\item The odd component $\pm a(r)U(t,Q(r))$ describes
the asymmetry between the two sides of the distinguished
particle. Although it vanishes as $r\to0$, its accumulation
over larger scales generates a leading-order contribution
to the evolution of $W$.

\item The global remainder $Z$ describes the geometry
of the boundary away from the distinguished particle
and collects the lower-order corrections at small scales.
\end{itemize}
The initial geometry prescribed in \eqref{local-des} gives
$$
w_0^\varepsilon(\pm r)
=
e_1\pm\varepsilon a(r)e_2
+O\big(r+\varepsilon^2a(r)^2\big),
$$
which motivates the choice
$$
W_0^\varepsilon(p)=e_1,
\qquad
U_0^\varepsilon(p)=\varepsilon e_2.
$$
In particular, the leading even profile is initially
independent of $p$, while the odd profile carries a
nontrivial transverse component.
\\
The functional framework introduced in
Section~\ref{sec:tangent} distinguishes the even and odd
parts of the remainder through the estimates
$$
|Z_{\mathrm e}(t,r)|\lesssim\lambda(r),
\qquad
|Z_{\mathrm o}(t,r)|\lesssim\lambda^2(r),
$$
together with suitable annular H\"older bounds.
The additional logarithmic power in the odd component
is dictated by the large-scale interaction, since
$$
\int_0^r\lambda^2(u)\,\frac{du}{u}
=\lambda(r),
\qquad
\int_0^r\lambda(u)\,\frac{du}{u}
=\infty.
$$

\paragraph{Step 2. Large-scale and small-scale interactions.}

The main analytical difficulty is to establish that the
nonlinear contour dynamics preserves the decomposition
\eqref{eq:intro-small-scale}.
Fix an observation scale $r=|\theta|$ and introduce
$$
K_\theta(\eta)
=K_{\mathrm{BS}}\big(C_w(\theta,\eta)\big),
\qquad
N_w(\theta,\eta)
=w(\theta)\cdot
\big(w(\eta)-w(\theta)\big)^\perp.
$$
Splitting the integral at scale $r$ and freezing the
observation point at the distinguished particle in the
outer region, we obtain
\begin{equation}\label{eq:intro-scale-splitting}
\begin{aligned}
\mathcal V(w)(\theta)
={}&
\underbrace{
\int_{|\eta|>r}
K_0(\eta)N_w(\theta,\eta)\,d\eta
}_{\displaystyle B_{\mathrm{far},X}(r)[w(\theta)]}
+
\underbrace{
\int_{|\eta|<r}
K_\theta(\eta)N_w(\theta,\eta)\,d\eta
}_{\displaystyle I_X(\theta)}
\\[6pt]
&+
\underbrace{
\int_{|\eta|>r}
\big(K_\theta(\eta)-K_0(\eta)\big)
N_w(\theta,\eta)\,d\eta
}_{\displaystyle G_X(\theta)}.
\end{aligned}
\end{equation}
The distinction between these contributions follows from
the estimates, valid for $|\eta|\geq2r$,
$$
|K_0(\eta)|\lesssim\frac1{|\eta|},
\qquad
|K_\theta(\eta)-K_0(\eta)|
\lesssim\frac{r}{|\eta|^2}.
$$
Thus, the frozen operator retains the cumulative effect
of all larger scales, whereas the correction $G_X$ has
a summable contribution from distant scales and can be
treated together with the inner interaction $I_X$.

\medskip
\noindent
\emph{Large-scale interactions.}
Pairing the contributions of the labels $\eta=\pm u$
reveals the leading contribution of the odd component.
The fundamental observation is that, for every continuous
function $H$ on $I$,
\begin{equation}\label{eq:intro-primitive}
\int_r^\delta a(u)H(Q(u))\,\frac{du}{u}
=
\int_0^{Q(r)}H(p)\,dp.
\end{equation}
Hence the cumulative interaction over larger scales can
be expressed through the profile variable $Q(r)$, even
when $Q$ oscillates infinitely often near the origin.
This gives the decomposition \eqref{eq:direct-B-final},
$$
B_{\mathrm{far},X}(r)
=
\mathcal B_X(Q(r))
+\mathcal C_{\mathrm{far},X}(r),
$$
where the correction is of order $O(\lambda(r))$ and
the leading operator has the complex representation
$$
\mathcal B_X(p)[z]
=
\frac{i}{4}z+\kappa_X(p)\overline z,
\qquad
\kappa_X(p)
=
-\frac{M_X}{4\pi}
+\frac1{2\pi}\int_0^pG_X(v)\,dv.
$$
Two properties of this representation are essential.
The operator $\mathcal B_X(p)$ is trace-free, and the
dependence on the global geometry enters through an
additive coefficient $M_X$ independent of $p$.

\medskip
\noindent
\emph{Small-scale interactions.}
To analyze $I_X+G_X$, we rescale the material labels
according to
$$
\theta=r\xi,\qquad \eta=ry.
$$
At comparable scales, the admissibility assumptions on
$Q$ yield
$$
Q(r|y|)-Q(r)
=
-a(r)\log|y|
+O\big(\lambda^2(r)|\log|y||^2\big).
$$
The first-order contribution generates a logarithmic
moment in the rescaled singular integral. Its explicit
computation yields
$$
I_X(\theta)+G_X(\theta)
=
b(\theta)\mathfrak A(W)(Q(r))
+\mathcal E_X(\theta),
$$
with
$$
\mathfrak A(W)(p)
=
-\frac{\pi}{4}
\frac{\det(W(p),W_p(p))}{|W(p)|^2}
W(p)^\perp.
$$
The error $\mathcal E_X$ is of order $O(\lambda^2)$
in the rescaled H\"older norms, as established in
Section~\ref{sec:local-interactions}.
\\
The two interactions therefore play complementary roles.
The large-scale contribution transfers the odd asymmetry
into the variation of $W$ with respect to $p$, whereas
the small-scale contribution feeds $\partial_pW$ back
into the evolution of the odd profile $U$.

\paragraph{Step 3. Construction of the solution and
exact angular dynamics.}

Combining the preceding decompositions, we obtain the
coupled evolution system
\begin{equation}\label{eq:intro-coupled-system}
\begin{aligned}
\partial_tW(t,p)
&=\mathcal B_{X(t)}(p)[W(t,p)],\\[3pt]
\partial_tU(t,p)
&=\mathcal B_{X(t)}(p)[U(t,p)]
+\mathfrak A(W(t))(p),\\[3pt]
\partial_tZ(t,\theta)
&=F_Z(X(t))(\theta),
\end{aligned}
\end{equation}
where the equation for $Z$ is determined by the exact
reconstruction identity
\eqref{eq:Vdirect-reconstruction}.
\\
The estimates on the large-scale and small-scale
interactions establish the local Lipschitz continuity
of the associated vector field in $\mathcal X_Q$ and
the preservation of the closure condition
$$
\int_{\mathbb T}w_X(\theta)\,d\theta=0.
$$
Since the material parametrization of the unit disk
rotates with angular velocity $1/2$, we work in the
rotating coordinates $Y(t)=R_{-t/2}X(t)$, in which
the circular state $X_d$ becomes an equilibrium.
A contraction argument followed by Gr\"onwall's inequality
gives
$$
\|Y(t)-X_d\|_{\mathcal Y_Q}
\leq C\varepsilon e^{Lt}.
$$
Consequently, for every prescribed finite time horizon
$T>0$, the solution remains in a fixed geometric
neighborhood of the disk provided that $\varepsilon$
is sufficiently small. The reconstruction of the material
boundary and its identification with the Yudovich evolution
are established in Sections~\ref{sec:mapping}
and~\ref{sec:geometric-loss}.
\\
We now turn to the angular dynamics of the leading profiles.
Introduce
$$
d(t,p)=\det(W(t,p),W_p(t,p)),
\qquad
c(t,p)=\det(W(t,p),U(t,p)).
$$
The trace-free structure of $\mathcal B_X$ cancels
the common linear contribution in the evolution of
these determinants, while differentiation with respect
to $p$ eliminates the global coefficient $M_X$.
As a consequence, the interaction between the two scales
reduces to the closed linear system
$$
\begin{aligned}
\partial_t d&=\frac1\pi c,
&\qquad d(0,p)&=0,\\[4pt]
\partial_t c&=-\frac{\pi}{4}d,
&\qquad c(0,p)&=\varepsilon.
\end{aligned}
$$
The first equation originates from the large-scale
interaction and the second from the local logarithmic
moment.
Writing $W=|W|e^{i\phi}$, we obtain the exact angular
identity
\begin{equation}\label{eq:intro-angular-law}
\partial_p\phi(t,p)
=
\frac{2\varepsilon}{\pi|W(t,p)|^2}
\sin\frac t2.
\end{equation}
This identity, valid for the full nonlinear evolution,
is the common source of both instability mechanisms.
In particular, the direction of $W(t,p)$ becomes
independent of $p$ precisely at the exceptional times
$t\in2\pi\mathbb Z$.

\paragraph{Step 4. Loss and recovery of boundary regularity.}

The regularity of the evolving boundary is determined
by the oscillation of the prescribed profile,
$$
D_Q(r)
=\operatorname{osc}_{0<u\leq r}Q(u),
\qquad
\lim_{r\downarrow0}D_Q(r)=q_+-q_-.
$$
We distinguish two regimes.

\medskip
\noindent
\emph{The $C^1$ regime.}
The estimates on the remainder and the slow variation
of $Q$ across comparable scales give
$$
\begin{aligned}
w(t,\pm r)
&=W(t,Q(r))+O_T(\lambda(r)),\\[4pt]
\frac{\gamma(t,\pm r)-\gamma(t,0)}{\pm r}
&=W(t,Q(r))+O_T(\lambda(r)).
\end{aligned}
$$
Thus, on either side of the distinguished particle,
the unit tangents and the oriented unit secants have
the same accumulation set,
$$
\mathcal A_t
=
\left\{
\frac{W(t,p)}{|W(t,p)|}:
p\in[q_-,q_+]
\right\}.
$$
By \eqref{eq:intro-angular-law}, its angular length
satisfies
$$
|\mathcal A_t|
=
\frac{2\varepsilon}{\pi}
\left|\sin\frac t2\right|
\int_{q_-}^{q_+}\frac{dp}{|W(t,p)|^2}
\asymp
\varepsilon\left|\sin\frac t2\right|
(q_+-q_-).
$$
If $q_-<q_+$ and $t\notin2\pi\mathbb Z$, the limiting
secants contain nonparallel directions, excluding the
existence of a tangent line at the distinguished particle.
Otherwise, $\mathcal A_t$ reduces to a singleton and
the signed arclength parametrization is of class $C^1$.

\medskip
\noindent
\emph{The Dini regime.}
We now assume that $q_-=q_+$ and investigate the rate
at which $D_Q(r)$ vanishes.
The preceding remainder estimate is insufficient for
this purpose, since
$$
\int_0^\delta\lambda(r)\,\frac{dr}{r}=\infty.
$$
Under the stronger assumptions
$$
|a(r)|\lesssim\lambda^2(r),
\qquad
|\widehat{\partial}_r a(r)|\lesssim\lambda^3(r),
$$
we propagate the improved bounds
$$
|Z_{\mathrm e}(t,r)|\lesssim_T\lambda^2(r),
\qquad
|Z_{\mathrm o}(t,r)|\lesssim_T\lambda^3(r),
$$
together with the corresponding annular H\"older estimates.
The proof relies on a truncation of the additional
logarithmic weight and uniform estimates with respect
to the truncation parameter, as developed in
Lemma~\ref{lem:mod-strong}. For our examples, a lower bound on the angular variation matching
the upper bound is decisive. It must hold for the unit tangent in
arclength, since oscillation of the material speed alone is compatible
with a smooth boundary. 
\\
Combining these estimates with the angular identity
\eqref{eq:intro-angular-law} and passing to arclength,
we obtain
$$
\begin{aligned}
c_T\varepsilon\left|\sin\frac t2\right|D_Q(h)
-C_T\lambda^2(h)
&\leq\omega_{\tau_t}(h)\\
&\leq
C_T\varepsilon\left|\sin\frac t2\right|D_Q(h)
+C_T\lambda^2(h).
\end{aligned}
$$
Since the error is Dini integrable, the persistence of
Dini regularity is governed by the integrability of
$D_Q$ with respect to the logarithmic measure $dh/h$.
\\
In particular, at every nonexceptional time, the two
regularity criteria take the following form, under their
respective assumptions,
$$
\begin{aligned}
\partial D_t^\varepsilon\in C^1
&\quad\Longleftrightarrow\quad
\lim_{h\downarrow0}D_Q(h)=0,
\\[6pt]
\partial D_t^\varepsilon\in C^{1,\mathrm{Dini}}
&\quad\Longleftrightarrow\quad
\int_0^\delta D_Q(h)\,\frac{dh}{h}<\infty.
\end{aligned}
$$
At the exceptional times $t\in2\pi\mathbb Z$, the leading
angular oscillation vanishes, and the corresponding
regularity follows from the remainder estimates.

\section{The tangent equation and small and large scale decomposition}\label{sec:tangent}

In this section, we derive the evolution equation satisfied by the material tangent of the boundary and we decompose it into contributions coming from different scales. More precisely, near the marked point, the profiles $W$ and $U$ describe the leading behavior of the tangent across logarithmic scales, whereas a global remainder $Z$ captures the tangent away from the marked point, as well as all lower-order corrections near it.

\paragraph{Labels and complex notation.} 
Let us begin with collecting the conventions used throughout the paper. 
Labels $\theta\in\T$ are represented in $(-\pi,\pi]$, and integrals over $\T$ are computed on $[-\pi,\pi]$. We write $d_\T(\theta,\eta)$ for the shorter distance between two labels and $|\theta|=d_\T(\theta,0)$.  Identifying $\R^2$ with $\C$, we write for $z,\zeta\in \C$ that 
\[
z^\perp=iz,\qquad z\cdot\zeta=\operatorname{Re}(\overline z\zeta),\qquad \det(z,\zeta)=\operatorname{Im}(\overline z\zeta),\qquad z\cdot\zeta^\perp=\operatorname{Im}(z\overline\zeta).
\]
In particular,  $e(\varphi)=e^{i\varphi}$, $e_1=1$ and $e_2=i$. 

Every real-linear map $A:\C\to\C$ can be written uniquely as $Az=\alpha z+\gamma\overline z$ with $\alpha,\gamma\in\C$; we use the operator norm $\norm{A}=\sup_{|z|=1}|Az|$, and note that
\begin{equation}\label{eq:real-linear}
\norm{A}\le|\alpha|+|\gamma|,\qquad \tr A=2\operatorname{Re}\alpha .
\end{equation}
Particularly, the  map $z\mapsto\gamma\overline z$ is a reflection composed with a dilation, hence it is trace-free.

\subsection{Tangent equation}  \label{subsec:tangent-eq}

Let $\gamma(t,\theta)$, $\theta\in\T$, be a counterclockwise material parametrization of $\partial D_t$, which thus satisies 
\[
\partial_t\gamma(t,\theta)=v(t,\gamma(t,\theta)),\qquad v(t,x)=\int_{D_t}\K(x-y)\,dy,\qquad \K(x)=\frac{x^\perp}{2\pi|x|^2}.
\]
We assume that, for each time, $\gamma(t,\cdot)$ is a Lipschitz Jordan curve satisfying a uniform chord-arc condition $|\gamma(t,\theta)-\gamma(t,\eta)|\ge c\,d_\T(\theta,\eta)$, that its tangent
\[
w(t,\theta)=\partial_\theta\gamma(t,\theta)
\]
does not vanish at the regular labels, and that it is locally $C^{\beta}$ away from the marked label $\theta=0$. The label $\theta$ follows the particles; it need not remain an arclength coordinate. We suppress time in the formulas below. Since the curve is closed,
\[
\int_\T w(\theta)\,d\theta=0.
\]
Consequently, its chords are determined entirely by $w$ through the identity 
\begin{equation}\label{eq:chord}
C_w(\theta,\eta):=\gamma(\theta)-\gamma(\eta)=\int_\eta^\theta w(\tau)\,d\tau.
\end{equation}
The integral is taken using periodic lifts; the zero-mean condition makes it independent of the chosen lifts. On the other hand, Green's formula gives the boundary velocity
\begin{equation}\label{eq:boundary-velocity}
 V_w(\theta)
 :=v(t,\gamma(t,\theta))
 =-\frac1{2\pi}\int_{\T}
\log|C_w(\theta,\eta)|\,w(\eta)\,d\eta.
\end{equation}
Differentiating at a regular label $\theta\ne0$ yields
\begin{equation}
 \partial_\theta V_w(\theta)
 =-\frac1{2\pi}\pv\!\int_{\T}
 \frac{C_w(\theta,\eta)\cdot w(\theta)}
      {|C_w(\theta,\eta)|^2}\,w(\eta)\,d\eta.
\end{equation}
Note that the cancellation underlying the tangent equation follows from the elementary  identity
\[
 d^\perp(p\cdot u^\perp)
 =p(d\cdot u)-u(d\cdot p),
\]
or, equivalently,
\begin{equation}
 -\frac{u(d\cdot p)}{2\pi|d|^2}
 =\K(d)(p\cdot u^\perp)
   -\frac{p}{2\pi}\frac{d\cdot u}{|d|^2},
\end{equation}
which is valid for any  two-dimensional vectors $p,u$ and (non-vanishing) $d$.
This is, more precisely, applied  with
$d=C_w(\theta,\eta)$, $p=w(\theta)$, and $u=w(\eta)$, together with the identities  
\[
 \pv\!\int_{\T}
 \frac{C_w(\theta,\eta)\cdot w(\eta)}
      {|C_w(\theta,\eta)|^2}\,d\eta=0
\]
and
\[
 w(\theta)\cdot w(\eta)^\perp
 =w(\theta)\cdot\bigl(w(\eta)-w(\theta)\bigr)^\perp.
\]
Since $\partial_t w=\partial_\theta V_w$, we obtain the closed equation
\begin{equation}\label{eq:tangent}
 \partial_t w(\theta)=\mathcal V(w)(\theta)
 :=\int_{\T}
 \K\!\left(C_w(\theta,\eta)\right)
 \left[
 w(\theta)\cdot\bigl(w(\eta)-w(\theta)\bigr)^\perp
 \right]\,d\eta,
 \qquad \theta\in\T \setminus\{0\}.
\end{equation}
Observe that the evolution of $w$ only depends on the tangent field $w$ itself, and that the difference $w(\eta)-w(\theta)$ displays the diagonal cancellation explicitly. Further notice that there is no transport term, because the parametrization is material, and that no symmetry of the curve is assumed.

We conclude this paragraph by recording a consequence of the preceding derivation, which will be used to verify the closure of the curve. If $\V(w)$ is bounded on $\T\setminus\{0\}$, then $V_w$, which is continuous on $\T$ and differentiable on $\T\setminus\{0\}$ with derivative $\V(w)$, is Lipschitz on $\T$. Therefore, it holds that
\begin{equation}\label{eq:zero-mean-V}
	\int_\T\V(w)(\theta)\,d\theta=\int_\T\partial_\theta V_w(\theta)\,d\theta=0.
\end{equation}

\subsection{Scales  decomposition}
We are now going to make the ansatz \eqref{eq:intro-small-scale} precise. Near the marked point, the tangent is described scale by scale: at the scale $r=|\theta|$, it is read off from two profiles $W$ and $U$, which are evaluated at the profile variable $p=Q(r)\in I$, while everything else is collected in a remainder $Z$ defined on the whole curve. The cutoff connects the profile description near the marked point to the rest of the curve.

In more precise terms, we begin by extending $Q$ and $a$ by zero to $(\delta,\pi]$. Since $Q\in C^2((0,\delta])$ vanishes on $[\delta e^{-2},\delta]$, the odd function $$b(\theta)=\sgn(\theta)a(|\theta|)$$ belongs to $C^1(\T\setminus\{0\})$, and it is continuous at $0$ because $a(r)\to0$. Next, we choose a smooth even periodic cutoff $\chi$, with $0\leq\chi\leq1$, which is equal to one for $|\theta|\leq\delta/2$ and to zero for $\delta\leq|\theta|\leq\pi$. Since $\delta e^{-2}<\delta/2$, we have that
\begin{equation*}
	\chi b=b.
\end{equation*}
Now, given the evolving unknown $X=(W,U,Z)$, we define the tangent  profile by setting 
\begin{equation}\label{eq:reconstruct}
\begin{aligned}
\mathcal{P}_X(t,\theta)&=W(t,Q(|\theta|))+b(\theta)U(t,Q(|\theta|)),\\
w_X(t,\theta)&=\chi(\theta)\mathcal{P}_X(t,\theta)+Z(t,\theta).
\end{aligned}
\end{equation}

\subsection{Banach spaces and geometric estimates}\label{subsec:spaces}

Here, we introduce suitable norms for the global remainder $Z$ in the decomposition \eqref{eq:reconstruct}. Recall that the remainder contains the tangent away from the marked point and lower-order corrections near it. Accordingly, we measure its behavior near the mark on the annuli
\begin{equation}
    A_r=[r/e,r],\qquad A_{r,+}=A_r,\qquad A_{r,-}=-A_r,
\end{equation}
by separating its size from its local H\"older oscillation, and we further separate its even and odd parts. Hence, for $0<r\leq\delta/2$, the cutoff is equal to one and the reconstruction reads
\begin{equation}\label{eq:inner}
	w_X(\epsilon r)=\underbrace{W(Q(r))+Z_{\mathrm{e}}(r)}_{\text{even part}}+\epsilon\underbrace{\big[a(r)U(Q(r))+Z_{\mathrm{o}}(r)\big]}_{\text{odd part}},\qquad\epsilon=\pm1.
\end{equation}
where 
\begin{equation}
 Z_{\mathrm e}(\theta)=\tfrac12[Z(\theta)+Z(-\theta)],\qquad
 Z_{\mathrm o}(\theta)=\tfrac12[Z(\theta)-Z(-\theta)].
\end{equation}

\paragraph{\bf The scheme of the estimates.}
Before introducing the norms, let us explain how the two parts in \eqref{eq:inner} enter the evolution, since this dictates the choice of weights. We fix an observation label $\theta$, with $r=|\theta|\leq\delta$, and recall the splitting \eqref{eq:intro-scale-splitting} of $\V(w)(\theta)$ into the frozen far-field operator $B_{\mathrm{far},X}(r)$ and the near-field interactions $I_X+G_X$.
\begin{itemize}
	\item \emph{Far field.} In $B_{\mathrm{far},X}(r)$, the labels $\eta=\pm u$, with $u>r$, are paired. After pairing, the even part of the tangent only contributes through its products with the odd part, and the operator is governed by the odd part at all larger scales, integrated against $du/u$. The explicit odd component $a(u)U(Q(u))$ is integrated exactly by \eqref{eq:intro-primitive}, which produces the profile operator $\mathcal{B}_X(Q(r))$. On the other hand, the odd part of the remainder only produces an error, which is finite and of size $O(\lambda(r))$ precisely when
	\begin{equation*}
		|Z_{\mathrm{o}}(u)|\lesssim\lambda^2(u),
	\end{equation*}
	because
	\begin{equation*}
		\int_0^r\lambda^2(u)\,\frac{du}u=\lambda(r)
		\qquad\text{while}\qquad
		\int_0^r\lambda(u)\,\frac{du}u=\infty.
	\end{equation*}
	The even part of the remainder, however, may be as large as $O(\lambda)$.
	\item \emph{Near field.} After the rescaling $\theta=r\xi$ and $\eta=ry$, the near-field interactions only involve the increments $w(ry)-w(r\xi)$ between comparable scales. Their size is therefore governed by the oscillation of $Z$ on the annuli $A_{s,\pm}$, with $s$ comparable to $r$, rather than by the size of $Z$. Thus, both parities must have a local oscillation of order $O(\lambda^2)$ for these interactions to produce errors of size $O(\lambda^2)$, which is compatible with the odd bound above.
	\item \emph{Closure of the class.} Conversely, the evolution of $Z$ produces terms of the same type. Indeed, the far-field correction $\mathcal{C}_{\far,X}(r)$ has size $O(\lambda(r))$ and oscillation $O(\lambda^2(r))$. Acting on the even profile, it produces even terms of size $O(\lambda)$ and, acting on the odd component $aU(Q)$, it produces odd terms of size $O(\lambda^2)$. This is made precise in \eqref{eq:FZ-parity} and Proposition \ref{prop:Vdirect-map}, below.
\end{itemize}
All in all, the even part of the remainder will be of order $O(\lambda)$ with an oscillation of order $O(\lambda^2)$, whereas the odd part will be of order $O(\lambda^2)$, both in size and oscillation.

\paragraph{The norms.} For a function $F$ on the punctured marked arc, we define
\begin{equation}\label{eq:annnorm}
 \norm F_{\ann}
=\sup_{0<r\leqslant\delta}\lambda^{-2}(r)\sum_{\epsilon=\pm1}
 \left(\norm F_{L^\infty(A_{r,\epsilon})} +r^\beta[F]_{C^\beta(A_{r,\epsilon})}\right).
\end{equation}
This norm will be used for calculated error terms whose size and rescaled oscillation are both $O(\lambda^2)$. The space $\mathcal{Z}$ consists of the functions $Z\in C^\beta_{\loc}(\T\setminus\{0\})$ with finite norm
\begin{equation}\label{eq:Zspace}
 \begin{split}
 \norm Z_{\mathcal Z}:={}&
   \norm Z_{C^\beta(E_\delta)}
   +\sup_{0<r\leqslant\delta}\Bigl\{
 \lambda^{-1}(r)\norm{Z_{\mathrm e}}_{L^\infty(A_r)}
 +\lambda^{-2}(r)r^\beta[Z_{\mathrm e}]_{C^\beta(A_r)}\\
 &\hspace{29mm}
 \qquad \qquad + \lambda^{-2}(r)\bigl(\norm{Z_{\mathrm o}}_{L^\infty(A_r)}
                  +r^\beta[Z_{\mathrm o}]_{C^\beta(A_r)}\bigr)
 \Bigr\},
 \end{split}
\end{equation}
where we have denoted
\begin{equation*}
	E_\delta=\{\theta\in\T:|\theta|\geq\delta/2\}.
\end{equation*}
Observe that the exterior norm is periodic across $\pm\pi$. Moreover, because the projections $Z_{\mathrm e}$ and $Z_{\mathrm o}$ have fixed parities, their restrictions to positive annuli determine their behavior on both sides of the mark. In particular, one has, for all $0< |\theta|\leq \delta$, that
\begin{equation}\label{eq:Z-pointwise}
	|Z_{\mathrm{e}}(\theta)|\leq\lambda(|\theta|)\norm{Z}_{\mathcal{Z}},\qquad |Z_{\mathrm{o}}(\theta)|\leq\lambda(|\theta|)^2\norm{Z}_{\mathcal{Z}},\qquad r^\beta\left( [Z_{\mathrm{e}}]_{C^\beta (A_r)}+[Z_{\mathrm{o}}]_{C^\beta (A_r)}\right)\leq\lambda(r)^2\norm{Z}_{\mathcal{Z}}.
\end{equation}
Since $\lambda(\delta)<1/4$, this also gives the control
\begin{equation*}
	\norm{Z}_{L^\infty(\T)}\leq\norm{Z}_{\mathcal{Z}}.
\end{equation*}
It is to be emphasized that no radial derivative of $Z$ is imposed. Accordingly, the two-weight annular norm \eqref{eq:annnorm} is only used for errors with a stronger decay, and it is not required to be finite for $Z$ itself.

Next, we define the space for the coupled evolution and impose the closed-curve constraint. The profile $W$ is taken in $C^2(I)$, because the forcing in the equation for $U$ involves $W_p$. One derivative is then available to control that forcing in $C^1(I)$. Thus, we set
\begin{equation}\label{eq:Xnorm}
	\mathcal{Y}_Q=C^2(I;\R^2)\times C^1(I;\R^2)\times\mathcal{Z},\qquad \norm{X}_{\mathcal{Y}_Q}=\norm{W}_{C^2(I)}+\norm{U}_{C^1(I)}+\norm{Z}_{\mathcal{Z}}.
\end{equation}
Since $w_X$ represents the tangent to a closed curve, its integral over $\T$ must vanish. Therefore, we work in the closed subspace
\begin{equation*}
	\mathcal{X}_Q=\left\{X\in\mathcal{Y}_Q:\int_\T w_X(\theta)\,d\theta=0\right\}.
\end{equation*}
The zero-mean condition ensures that any primitive of $w_X$ is periodic, while Lemma \ref{lem-geome-ball}, below, guarantees its embeddedness and orientation for inputs close to the disk.

The unit disk provides the reference state
\begin{equation*}
	X_d=(e_1,0,Z_d),\qquad Z_d(\theta)=e(\theta)-\chi(\theta)e_1,
\end{equation*}
whose reconstructed tangent
\begin{equation*}
	w_{X_d}(\theta)=e(\theta)
\end{equation*}
is the tangent of $\gamma_{\mathrm{circ}}$. The subscript ``$d$'' is reserved for the unit disk. For any $\rho>0$, we define the closed ball
\begin{equation}\label{ball-closed}
	\overline{B}_\rho(X_d)=\Big\{X\in\mathcal{X}_Q:\norm{X-X_d}_{\mathcal{Y}_Q}\leq\rho\Big\}.
\end{equation}
For sufficiently small values of $\rho$, these balls provide the geometric neighborhood in which the vector-field estimates and the contraction argument will be applied. For any $X\in\overline B_\rho(X_d)$, we will often write $w=w_X$.

\begin{lemma}\label{lem-geome-ball}
The spaces $\mathcal{Z}$, $\mathcal{Y}_Q$ and $\mathcal{X}_Q$ are Banach spaces, and $X_d\in\mathcal{X}_Q$. Moreover, fix $\zeta\in(0,1/\pi)$. Then, there is $\rho_0>0$ such that, for every $0<\rho\leq\rho_0$ and every $X=(W,U,Z)\in\overline B_\rho(X_d)$, the reconstructed tangent $w=w_X$ satisfies
	\begin{equation}\label{eq:geometric-bounds}
		\norm{w-e}_{L^\infty(\T)}\leq\zeta,\qquad |W(p)-e_1|<\frac13\quad(p\in I),\qquad |w(\theta)-e_1|<\frac13\quad(0<|\theta|\leq\delta),
	\end{equation}
	and its primitive
	\begin{equation}\label{eq:primitive}
		\gamma_X(\theta)=(0,-1)+\int_0^\theta w(\tau)\,d\tau
	\end{equation}
	is a positively oriented Lipschitz Jordan curve satisfying
	\begin{equation}\label{eq:chord-arc}
		\Big(\frac2\pi-\zeta\Big)d_\T(\theta,\eta)\leq|\gamma_X(\theta)-\gamma_X(\eta)|\leq(1+\zeta)\,d_\T(\theta,\eta),\qquad \theta,\eta\in\T.
	\end{equation}
	Near $\gamma_X(0)$, the curve is a Lipschitz graph over the direction $e_1$, and $\gamma_X\in C^{1,\beta}_{\loc}(\T\setminus\{0\})$. More precisely, for every compact set $K\subset\T\setminus\{0\}$, there is $C_K>0$ such that, for all $X\in\mathcal{Y}_Q$,
	\begin{equation}\label{eq:reconstruction-bounds}
		\norm{w_X}_{L^\infty(\T)}\leq C\norm{X}_{\mathcal{Y}_Q},\qquad \norm{w_X}_{C^\beta(K)}\leq C_K\norm{X}_{\mathcal{Y}_Q}.
	\end{equation}
	Since the ball is convex, the same conclusions hold along affine segments joining two of its points.
\end{lemma}
\begin{proof}
We begin with the reconstruction bounds

\paragraph{\bf Reconstruction bounds.}
	Let us denote
	\begin{equation*}
		C_a=\sup_{(0,\delta]}|a|,
	\end{equation*}
	which is finite by \eqref{eq:Q}. Since $0\leq\chi\leq1$ and $\norm{Z}_{L^\infty}\leq\norm{Z}_{\mathcal{Z}}$, it holds that
	\begin{equation*}
		\norm{w_X}_{L^\infty(\T)}\leq\norm{W}_{L^\infty(I)}+C_a\norm{U}_{L^\infty(I)}+\norm{Z}_{L^\infty}\leq C_{\mathrm{rec}}\norm{X}_{\mathcal{Y}_Q},
	\end{equation*}
	where we have set
	\begin{equation*}
		C_{\mathrm{rec}}:=1+C_a.
	\end{equation*}

	As for the H\"older bound, let $K\subset\T\setminus\{0\}$ be compact and set $r_K=\min_K|\theta|>0$. On the set $K\cap\{|\theta|\leq\delta\}$, we have that
	\begin{equation*}
		|\partial_\theta Q(|\theta|)|=\frac{|a(|\theta|)|}{|\theta|}\leq \frac{C_a}{r_K}
		\qquad\text{and}\qquad
		|\partial_\theta b(\theta)|=\frac{|\widehat{\partial}_r a(|\theta|)|}{|\theta|}\leq \frac C{r_K}.
	\end{equation*}
	Hence, the cutoff term $\chi\mathcal P_X$ is Lipschitz on $K$ with constant $Cr_K^{-1}(\norm{W}_{C^1(I)}+\norm{U}_{C^1(I)})$, and it vanishes for $|\theta|\geq\delta$.

	For the remainder, we set
	\begin{equation*}
		d_0=\min\{(1-e^{-1})r_K,\delta/2\}
	\end{equation*}
	and take $\theta,\eta\in K$, with $d_\T(\theta,\eta)\leq d_0$. Then, either both labels lie in $E_\delta$ or, with $s=\max(|\theta|,|\eta|)\leq\delta$, both lie in the same signed annulus $A_{s,\epsilon}$. Indeed, the smaller one is at least $s-d_0\geq s/e$ and they have the same sign. In the first case, the exterior norm applies. In the second case, we have that $Z=Z_{\mathrm{e}}+\epsilon Z_{\mathrm{o}}$ on $A_{s,\epsilon}$, so that \eqref{eq:Z-pointwise} gives
	\begin{equation*}
		[Z]_{C^\beta(A_{s,\epsilon})}\leq2s^{-\beta}\lambda(s)^2\norm{Z}_{\mathcal{Z}}\leq2r_K^{-\beta}\norm{Z}_{\mathcal{Z}}.
	\end{equation*}
	Finally, for $d_\T(\theta,\eta)>d_0$, we employ the bound
	\begin{equation*}
		|Z(\theta)-Z(\eta)|\leq2\norm{Z}_{L^\infty}\leq2d_0^{-\beta}d_\T(\theta,\eta)^\beta\norm{Z}_{\mathcal{Z}}.
	\end{equation*}
	This completes the proof of \eqref{eq:reconstruction-bounds}.

	\paragraph{\bf Completeness.}
	A Cauchy sequence $(Z_n)$ in $\mathcal{Z}$ is a Cauchy sequence in $L^\infty(\T)$ and, by the reconstruction bounds above, in $C^\beta(K)$, for every compact set $K\subset\T\setminus\{0\}$. It therefore converges uniformly to some $Z\in C^\beta_{\loc}(\T\setminus\{0\})$. Since every term in \eqref{eq:Zspace} is a supremum of quantities which depend continuously on finitely many point values, we obtain that
	\begin{equation*}
		\norm{Z_n-Z}_{\mathcal{Z}}\leq\liminf_{m\to\infty}\norm{Z_n-Z_m}_{\mathcal{Z}},
	\end{equation*}
	which tends to zero as $n\to\infty$. Thus, $\mathcal{Z}$ is a Banach space, and so is the product $\mathcal{Y}_Q$. Moreover, the map $X\mapsto\int_\T w_X\,d\theta$ is linear and bounded by \eqref{eq:reconstruction-bounds}, whence its kernel $\mathcal{X}_Q$ is closed.

	Let us now show that the disk state belongs to $\mathcal{X}_Q$. First, it is readily seen that $\int_\T e(\theta)\,d\theta=0$. Second, near zero, it holds that
	\begin{equation*}
		Z_d(\epsilon r)=(\cos r-1)e_1+\epsilon\sin r\,e_2,
	\end{equation*}
	which  yields 
	\begin{equation*}
 \|Z_{d,\mathrm e}\|_{L^\infty(A_{r,\pm })}\leq r^2
		\qquad\text{and}\qquad
		r^\beta \left( [Z_{d,\mathrm e}]_{C^\beta(A_r)}+[Z_{d,\mathrm o}]_{C^\beta(A_r)} \right) +\|Z_{d,\mathrm o}\|_{L^\infty(A_r)}\leq Cr.
	\end{equation*}
	Since $r\lambda(r)^{-2}$ is bounded and $Z_d$ is smooth on $E_\delta$, we conclude that $Z_d\in\mathcal{Z}$.

	\paragraph{\bf Uniform bounds in the ball.}
	Setting
	\begin{equation*}
		\rho_0:=\frac{\min\{\zeta,\frac13-\delta\}}{2C_{\mathrm{rec}}},
	\end{equation*}
	let $0<\rho\leq\rho_0$ and $X\in\overline B_\rho(X_d)$. Since $X\mapsto w_X$ is linear and $w_{X_d}=e$, the reconstruction bounds yield  
	\begin{equation*}
		\norm{w_X-e}_{L^\infty}=\norm{w_{X-X_d}}_{L^\infty}\leq C_{\mathrm{rec}}\rho\leq\frac12\min\Big\{\zeta,\frac13-\delta\Big\}.
	\end{equation*}
	In particular, we have that $\norm{w_X-e}_{L^\infty}\leq\zeta$. Moreover, for any $p\in I$, it holds that
	\begin{equation*}
		|W(p)-e_1|\leq\norm{W-e_1}_{C^2(I)}\leq\rho\leq\frac16.
	\end{equation*}
	Finally, since $|e(\theta)-e_1|=2|\sin(\theta/2)|\leq|\theta|\leq\delta$, for $|\theta|\leq\delta$, we find that
	\begin{equation*}
		|w(\theta)-e_1|\leq|e(\theta)-e_1|+\norm{w-e}_{L^\infty}<\delta+\Big(\frac13-\delta\Big)=\frac13,\qquad 0<|\theta|\leq\delta,
	\end{equation*}
	which completes the proof of \eqref{eq:geometric-bounds}.

	\paragraph{\bf Embedding.}
	The zero-mean condition makes $\gamma_X$ periodic, and $\gamma_X$ is Lipschitz with $\gamma_X'=w$ on $\T\setminus\{0\}$. Let $\theta,\eta\in\T$ and set $d=d_\T(\theta,\eta)$. Then, since
	\begin{equation*}
		\gamma_{\mathrm{circ}}(\theta)=(0,-1)+\int_0^\theta e(\tau)\,d\tau,
	\end{equation*}
	we may write that
	\begin{equation*}
		\gamma_X(\theta)-\gamma_X(\eta)=\int_\eta^\theta(w-e)(\tau)\,d\tau+\big(\gamma_{\mathrm{circ}}(\theta)-\gamma_{\mathrm{circ}}(\eta)\big).
	\end{equation*}
	The function $w-e$ has zero mean, so that the first integral may be computed along the shorter arc and is bounded by $\zeta d$. On the other hand, the second term has modulus
	\begin{equation*}
		|e^{i\theta}-e^{i\eta}|=2\sin(d/2),
	\end{equation*}
	which lies between $2d/\pi$ and $d$, for $0\leq d\leq\pi$. This establishes \eqref{eq:chord-arc}. Since $\zeta<1/\pi<2/\pi$, we deduce that $\gamma_X$ is injective on $\T$, whereby it is a bi-Lipschitz Jordan curve.

	\paragraph{\bf Orientation.}
	For any $\theta\in(-\pi,\pi]$, we have that
	\begin{equation*}
		|\gamma_X(\theta)-\gamma_{\mathrm{circ}}(\theta)|=\left|\int_0^\theta(w-e)\right|\leq\pi\zeta<1.
	\end{equation*}
	Hence, the affine homotopy
	\begin{equation*}
		H(s,\theta)=(1-s)\gamma_{\mathrm{circ}}(\theta)+s\gamma_X(\theta),\qquad s\in[0,1],
	\end{equation*}
	satisfies
	\begin{equation*}
		|H(s,\theta)|\geq|\gamma_{\mathrm{circ}}(\theta)|-s|\gamma_X(\theta)-\gamma_{\mathrm{circ}}(\theta)|\geq1-\pi\zeta>0.
	\end{equation*}
	It is therefore a homotopy of closed curves in $\R^2\setminus\{0\}$, so that the winding number of $\gamma_X$ around the origin equals that of $\gamma_{\mathrm{circ}}$, namely $1$. Since a Jordan curve has winding number $\pm1$ around the points of its interior and $0$ around the exterior ones, we infer that the origin lies inside $\gamma_X$ and that $\gamma_X$ is positively oriented.

	\paragraph{\bf Regularity.}
	For $-\delta\leq\eta\leq\theta\leq\delta$, the bound $|w-e_1|<\frac13$ on the marked arc gives that
	\begin{equation*}
		\begin{aligned}
			\gamma_{X,1}(\theta)-\gamma_{X,1}(\eta)&\geq\int_\eta^\theta\big(1-|w(\tau)-e_1|\big)d\tau\geq\frac23(\theta-\eta),
			\\
			|\gamma_{X,2}(\theta)-\gamma_{X,2}(\eta)|&\leq\frac13(\theta-\eta).
		\end{aligned}
	\end{equation*}
	Thus, $\gamma_{X,1}$ is an increasing bi-Lipschitz homeomorphism of $[-\delta,\delta]$ onto an interval $I_1$, and $\gamma_X([-\delta,\delta])$ is the graph of the function
	\begin{equation*}
		f=\gamma_{X,2}\circ\gamma_{X,1}^{-1},
	\end{equation*}
	which satisfies $|f(x)-f(x')|\leq\frac12|x-x'|$ on $I_1$. Furthermore, by \eqref{eq:chord-arc}, the labels with $|\eta|\geq\delta$ satisfy
	\begin{equation*}
		|\gamma_X(\eta)-\gamma_X(0)|\geq\Big(\frac2\pi-\zeta\Big)\delta.
	\end{equation*}
	Hence, the part of the curve contained in the disk of radius $(\frac2\pi-\zeta)\delta$ about $\gamma_X(0)$ lies in this graph. At last, away from the mark, \eqref{eq:reconstruction-bounds} and the lower bound $|w|\geq1-\zeta$ show that $w$ is a nonvanishing $C^\beta$ tangent on every compact set $K\subset\T\setminus\{0\}$, so that $\gamma_X\in C^{1,\beta}_{\loc}(\T\setminus\{0\})$. This completes the proof of the lemma.

\end{proof}

From now on, we fix $\zeta\in(0,1/\pi)$ and $\rho\in(0,\rho_0]$ as in Lemma \ref{lem-geome-ball}, and we refer to $\overline B_\rho(X_d)$ as the geometric ball. Note that \eqref{eq:geometric-bounds} entails  
\begin{equation}\label{eq:speed-bounds}
	1-\zeta\leq|w_X(\theta)|\leq1+\zeta,\qquad \frac23<|W(p)|<\frac43,
\end{equation}
for all $X\in\overline B_\rho(X_d)$, $\theta\neq0$ and $p\in I$.

\section{Scale calculus and the exact initial curve}\label{sec:initial}

The far-field and local interaction estimates compare the tangent at different distances from the marked point. Accordingly, we begin this section by establishing the corresponding scale estimates for the fixed profile $Q$ and for the remainder $Z$. These estimates also identify the accumulation set of $Q$, which will eventually determine the possible tangent directions.

Then, we express the initial tangent in terms of the three-component decomposition \eqref{eq:reconstruct}. It is to be emphasized that the initial profiles and remainder must satisfy the closure condition and lie close to the disk state in the evolution norm. This places the initial data in the neighborhood where the coupled system will be constructed, later on, in Section \ref{sec:mapping}.

\subsection{Estimates directly in the original coordinate}

Here, we estimate the increments of the fixed profile and of the remainder between two radii $r$ and $ru$. Inward ratios $0<u\leq1$ are always allowed, whereas outward ratios $u>1$ are allowed in the moderate range
\begin{equation*}
	|\log u|\leq\tfrac12\log(1/r),
\end{equation*}
on which the weight $\lambda$ does not change by more than a fixed factor. More precisely, one has that
\begin{equation}\label{eq:moderate}
	\lambda(rv)=\frac{\lambda(r)}{1-\lambda(r)\log v}\in\Big[\tfrac23\lambda(r),2\lambda(r)\Big],\qquad |\log v|\leq\tfrac12\log(1/r).
\end{equation}
For inward ratios, we simply use that $\lambda$ is increasing, whence
\begin{equation*}
	\lambda(rv)\leq\lambda(r),\qquad 0<v\leq1.
\end{equation*}

\begin{lemma}\label{lem:scale}
	For any $0<u\leq1$ and $0<r\leq\delta$, it holds that
	\begin{equation}\label{eq:Q-inc-inward}
		\begin{aligned}
			|Q(ru)-Q(r)|&\leq C\lambda(r)|\log u|,
			\\
			|Q(ru)-Q(r)+a(r)\log u|&\leq C\lambda(r)^2|\log u|^2.
		\end{aligned}
	\end{equation}
	Moreover, for any $|\log u|\leq\frac12\log(1/r)$ with $ru\leq\delta$, one has that
	\begin{equation}\label{eq:Q-inc-moderate}
		\begin{aligned}
			|Q(ru)-Q(r)|&\leq C\lambda(r)|\log u|,
			\\
			|a(ru)-a(r)|&\leq C\lambda(r)^2|\log u|,
			\\
			|Q(ru)-Q(r)+a(r)\log u|&\leq C\lambda(r)^2|\log u|^2.
		\end{aligned}
	\end{equation}
	Finally, the cluster set of $Q(r)$, as $r\downarrow0$, is the interval $J$.
\end{lemma}

\begin{proof}
Since $Q'(s)=-a(s)/s$ and $a'(s)=\widehat{\partial}_s a(s)/s$, the change of variables $s=rv$ gives that
	\begin{equation*}
		Q(ru)-Q(r)=-\int_1^u a(rv)\,\frac{dv}{v},\qquad a(ru)-a(r)=\int_1^u\widehat{\partial}_r a(rv)\,\frac{dv}{v}.
	\end{equation*}
	Recall that \eqref{eq:Q} provides us with the bounds
	\begin{equation*}
		|a|\leq C\lambda
		\qquad\text{and}\qquad
		|\widehat{\partial}_r a|=|\widehat{\partial}_r^2Q|\leq C\lambda^2.
	\end{equation*}
	For $0<u\leq1$, the integration variable satisfies $\lambda(rv)\leq\lambda(r)$, which gives the first bound in \eqref{eq:Q-inc-inward}, as well as the estimate
	\begin{equation*}
		|a(rv)-a(r)|\leq C\lambda(r)^2|\log v|.
	\end{equation*}
	Then, subtracting $-a(r)\log u$ from the first identity above, we find that
	\begin{equation*}
		Q(ru)-Q(r)+a(r)\log u=-\int_1^u\big[a(rv)-a(r)\big]\frac{dv}{v},
	\end{equation*}
	and inserting the preceding bound on $a(rv)-a(r)$ produces the factor $\frac12|\log u|^2$. This establishes \eqref{eq:Q-inc-inward}. In the moderate range, \eqref{eq:moderate} shows that $\lambda(rv)\leq2\lambda(r)$ on the entire integration segment, so that the same proof applies and yields \eqref{eq:Q-inc-moderate}.
\\
	As for the cluster set, observe that $Q((0,s])$ is an interval, for every $s>0$, by continuity. Hence, the cluster set
	\begin{equation*}
		\bigcap_{s>0}\overline{Q((0,s])}
	\end{equation*}
	is the intersection of the decreasing compact intervals $[\inf_{(0,s]}Q,\sup_{(0,s]}Q]$, which is precisely $[q_-,q_+]=J$. This completes the proof of the lemma.
\end{proof}

\begin{lemma}[Remainder increments]\label{lem:Z-increments}
	For any $Z\in\mathcal{Z}$, $0<r\leq\delta$ and $0<u\leq1$, it holds that
	\begin{equation}\label{eq:Ze-increments}
		|Z_{\mathrm{e}}(ru)-Z_{\mathrm{e}}(r)|\leq C\norm{Z}_{\mathcal{Z}}\lambda^2(r)(1+|\log u|).
	\end{equation}
	The same estimate holds for moderate outward ratios, that is, whenever $|\log u|\leq\frac12\log(1/r)$ and $ru\leq\delta$. Moreover, for every fixed compact interval $J_*$ of one sign away from zero, there are $C,r_0>0$ such that
	\begin{equation}\label{eq:Z-rescaled-increments}
		\norm{Z_{\mathrm{e}}(r\,\cdot)-Z_{\mathrm{e}}(r)}_{C^\beta(J_*)}+\norm{Z_{\mathrm{o}}(r\,\cdot)}_{C^\beta(J_*)}\leq C\lambda^2(r)\norm{Z}_{\mathcal{Z}},
	\end{equation}
	for all $0<r\leq r_0$, where $Z_{\mathrm{e}}(r\,\cdot)$ and $Z_{\mathrm{o}}(r\,\cdot)$ denote the functions $y\mapsto Z_{\mathrm{e}}(ry)$ and $y\mapsto Z_{\mathrm{o}}(ry)$, respectively. All these estimates also hold for input differences, with the same weights.
\end{lemma}

\begin{proof}
	Two points $x$ and $y$ of the same annulus $A_s$ satisfy $|x-y|\leq s$. Therefore, \eqref{eq:Z-pointwise} gives that
	\begin{equation*}
		|Z_{\mathrm{e}}(x)-Z_{\mathrm{e}}(y)|\leq[Z_{\mathrm{e}}]_{C^\beta(A_s)}s^\beta=[Z_{\mathrm{e}}]_s\leq\lambda(s)^2\norm{Z}_{\mathcal{Z}}.
	\end{equation*}
	Now, we chain the radii $r,r/e,r/e^2,\dots$ down to $ru$. Consecutive points lie in a common annulus, there are at most $1+|\log u|$ steps, and the inward weights are no larger than $\lambda(r)$. Thus, summing the preceding bounds gives \eqref{eq:Ze-increments}. For moderate outward ratios, all intermediate weights are bounded by $2\lambda(r)$, by virtue of \eqref{eq:moderate}, and the same argument applies.
\\
	We now turn to the proof of \eqref{eq:Z-rescaled-increments}. Let $J_*\subset(0,\infty)$, since negative intervals are handled by reflection. We choose $r_0$ so small that
	\begin{equation*}
		rJ_*\subset(0,\delta]
		\qquad\text{and}\qquad
		|\log y|\leq\tfrac12\log(1/r),
	\end{equation*}
	for all $y\in J_*$ and $r\leq r_0$. The bound on the values of $Z_{\mathrm{e}}(r\,\cdot)-Z_{\mathrm{e}}(r)$ follows from \eqref{eq:Ze-increments}. As for the seminorm, we cover $rJ_*$ by finitely many annuli $A_s$, whose number and ratios $s/r$ only depend on $J_*$. In the variable $y$, the annulus $A_s$ corresponds to the interval $r^{-1}A_s$. Hence, since $\lambda(s)\leq2\lambda(r)$ and $s\geq cr$, we obtain that
	\begin{equation*}
		[Z_{\mathrm{e}}(r\,\cdot)]_{C^\beta(r^{-1}A_s)}=r^\beta[Z_{\mathrm{e}}]_{C^\beta(A_s)}\leq Cs^\beta[Z_{\mathrm{e}}]_{C^\beta(A_s)}\leq C\lambda(r)^2\norm{Z}_{\mathcal{Z}}.
	\end{equation*}
	Let $d_*>0$ be a Lebesgue number of the cover $\{r^{-1}A_s\}$ of $J_*$, which only depends on $J_*$. Then, pairs of points at distance less than $d_*$ lie in a common annulus and are controlled by the preceding bound, whereas pairs at distance at least $d_*$ are controlled by the value bound times $2d_*^{-\beta}$.
\\
	The odd projection is treated in the same way, by using its value bound
	\begin{equation*}
		|Z_{\mathrm{o}}(ry)|\leq\lambda(ry)^2\norm{Z}_{\mathcal{Z}}\leq4\lambda(r)^2\norm{Z}_{\mathcal{Z}}
	\end{equation*}
	instead of \eqref{eq:Ze-increments}. Finally, since the projections and subtractions are linear, the proof applies unchanged to input differences, which concludes the proof of the lemma.
\end{proof}

\subsection{Initial data in reconstruction variables}\label{Sec-closure}

We now correct the tangent given by \eqref{local-des} outside the marked arc, so that its integral vanishes. This produces a periodic initial curve while preserving the prescribed local tangent. We then compute the corresponding variables $(W,U,Z)$.
\\
To that end, we choose a smooth odd periodic function $g$, supported in $\{\delta\leq|\theta|\leq\pi\}$, such that
\begin{equation*}
	\int_\T g(\theta)\sin\theta\,d\theta\neq0.
\end{equation*}
For instance, one can take $g=\psi\sin\theta$, where $\psi\geq0$ is a smooth even cutoff supported in the same region and not identically zero. Then, we set
\begin{equation*}
	\mathcal{C}(\varepsilon,\mu)=\int_\T\cos\big(\theta+\varepsilon b(\theta)+\mu g(\theta)\big)\,d\theta.
\end{equation*}
Since $b$ and $g$ are bounded, the function $\mathcal{C}$ is smooth in $(\varepsilon,\mu)$. Moreover, it is readily seen that
\begin{equation*}
	\mathcal{C}(0,0)=0
	\qquad\text{and}\qquad
	\partial_\mu\mathcal{C}(0,0)=-\int_\T g\sin\theta\,d\theta\neq0.
\end{equation*}
Therefore, the implicit function theorem provides us with $\varepsilon_{\mathrm{init}}>0$ and a $C^1$ function $\mu(\varepsilon)$ on $[0,\varepsilon_{\mathrm{init}}]$ such that
\begin{equation*}
	\mathcal{C}(\varepsilon,\mu(\varepsilon))=0,\qquad \mu(0)=0,\qquad |\mu(\varepsilon)|\leq C\varepsilon.
\end{equation*}
Further notice that the phase $\theta+\varepsilon b(\theta)+\mu g(\theta)$ is odd, so that its sine is odd and has a vanishing integral. It follows that
\begin{equation}\label{eq:initial-tangent}
	w_0^\varepsilon(\theta)=e\big(\theta+\varepsilon b(\theta)+\mu(\varepsilon)g(\theta)\big)
\end{equation}
is a unit vector field with zero mean. It is continuous on $\T$, of class $C^1$ on $\T\setminus\{0\}$, smooth there if $Q$ is smooth, and it coincides with $e(\theta+\varepsilon b(\theta))$ for $|\theta|\leq\delta$. Its primitive starting from $(0,-1)$ is a closed curve
\begin{equation*}
	\gamma_0^\varepsilon\in C^1(\T)\cap C^2_{\loc}(\T\setminus\{0\}),
\end{equation*}
which is parametrized by arclength. Since $|e(\theta+v)-e(\theta)|\leq|v|$, its tangent satisfies
\begin{equation*}
	\norm{w_0^\varepsilon-e}_{L^\infty(\T)}\leq C\varepsilon.
\end{equation*}
Next, we compute the variables $(W,U,Z)$ associated with the initial data. We define
\begin{equation}\label{eq:initial-reconstruction}
	\begin{aligned}
		W_0(p)&=e_1,\qquad U_0(p)=\varepsilon e_2,
		\\
		Z_0(\theta)&=w_0^\varepsilon(\theta)-\chi(\theta)\big[e_1+\varepsilon b(\theta)e_2\big],
		\\
		X_0^\varepsilon&=(W_0,U_0,Z_0).
	\end{aligned}
\end{equation}
By construction, we have that $w_{X_0^\varepsilon}=w_0^\varepsilon$. Since the profiles are constant, there only remains to estimate the remainder $Z_0$ relatively to the disk remainder $Z_d$. For $0<r\leq\delta/2$, one has that $\chi=1$ and $g=0$, so that
\begin{equation*}
	w_0^\varepsilon(\epsilon r)=e(\epsilon\Theta_\varepsilon(r)),
\end{equation*}
where
\begin{equation*}
	\Theta_\varepsilon(r):=r+\varepsilon a(r)
\end{equation*}
is the angle of the initial tangent at the labels $\pm r$. Consequently, we find that
\begin{equation}\label{eq:Z0-near}
	Z_{0,\mathrm e}(r)=\big(\cos\Theta_\varepsilon(r)-1\big)e_1,\qquad Z_{0,\mathrm o}(r)=\big(\sin\Theta_\varepsilon(r)-\varepsilon a(r)\big)e_2,
\end{equation}
and that the difference $H=Z_0-Z_d$ has the even and odd parts
\begin{equation*}
	\begin{aligned}
		H_{\mathrm e}(r)&=\big(\cos\Theta_\varepsilon(r)-\cos r\big)e_1,
		\\
		H_{\mathrm o}(r)&=\big(\sin\Theta_\varepsilon(r)-\sin r-\varepsilon a(r)\big)e_2=\Big(\int_r^{\Theta_\varepsilon(r)}(\cos x-1)\,dx\Big)e_2.
	\end{aligned}
\end{equation*}
Then, using that $\widehat{\partial}_r\Theta_\varepsilon=r+\varepsilon\widehat{\partial}_r a$, we compute the logarithmic derivatives
\begin{equation*}
	\begin{aligned}
		\widehat{\partial}_r H_{\mathrm e}&=[-r\big(\sin\Theta_\varepsilon-\sin r\big)-\varepsilon\,\widehat{\partial}_r a\,\sin\Theta_\varepsilon]e_1,
		\\
		\widehat{\partial}_r H_{\mathrm o}&=[r\big(\cos\Theta_\varepsilon-\cos r\big)+\varepsilon\,\widehat{\partial}_r a\,\big(\cos\Theta_\varepsilon-1\big)]e_2.
	\end{aligned}
\end{equation*}
Since
\begin{equation*}
	|\Theta_\varepsilon-r|=\varepsilon|a|,\qquad |\Theta_\varepsilon|\leq r+\varepsilon|a|,\qquad |a|\leq C\lambda,\qquad |\widehat{\partial}_r a|\leq C\lambda^2,
\end{equation*}
the above formulas give, for any $0<\varepsilon\leq1$, that
\begin{equation}\label{eq:initial-remainder-estimates}
	\begin{aligned}
		|H_{\mathrm e}(r)|&\leq C\varepsilon\big(r+\lambda^2(r)\big), &\qquad |\widehat{\partial}_r H_{\mathrm e}(r)|&\leq C\varepsilon\big(r+\lambda^3(r)\big),
		\\
		|H_{\mathrm o}(r)|&\leq C\varepsilon\big(r+\lambda^3(r)\big), &\qquad |\widehat{\partial}_r H_{\mathrm o}(r)|&\leq C\varepsilon\big(r+\lambda^4(r)\big).
	\end{aligned}
\end{equation}
For instance, one has that
\begin{equation*}
	|H_{\mathrm o}(r)|\leq\frac{\varepsilon|a|\max(r,|\Theta_\varepsilon|)^2}{2}
	\qquad\text{and}\qquad
	|\widehat{\partial}_r H_{\mathrm e}(r)|\leq r\varepsilon|a|+\varepsilon|\widehat{\partial}_r a|(r+\varepsilon|a|).
\end{equation*}
The corresponding annular H\"older estimates then follow from \eqref{eq:annular-derivative}. Since $r\lambda(r)^{-m}$ is bounded for every fixed $m>0$, the estimates \eqref{eq:initial-remainder-estimates} yield an $O(\varepsilon)$ bound for the weighted terms in \eqref{eq:Zspace} with $0<r\leq\delta/2$.

On the other hand, on the region $\{|\theta|\geq\delta/(2e)\}$, the function
\begin{equation*}
	H=w_0^\varepsilon-e-\chi\varepsilon be_2
\end{equation*}
is $C^1$ with norm $O(\varepsilon)$, because $v=\varepsilon b+\mu(\varepsilon)g$ has a $C^1$ norm of order $O(\varepsilon)$ there. Since $\lambda(r)\geq\lambda(\delta/2)$ for $r\geq\delta/2$, this controls the exterior norm as well as the annuli with $\delta/2<r\leq\delta$. Consequently, we obtain that
\begin{equation*}
	\norm{Z_0-Z_d}_{\mathcal{Z}}\leq C\varepsilon.
\end{equation*}
All in all, combining this estimate with
\begin{equation*}
	\norm{W_0-e_1}_{C^2(I)}=0,\qquad \norm{U_0-0}_{C^1(I)}=\varepsilon,
\end{equation*}
and with the closure condition $\int_\T w_0^\varepsilon\,d\theta=0$, we conclude that
\begin{equation}\label{eq:initial-data-admissibility}
	X_0^\varepsilon\in\mathcal{X}_Q,\qquad \norm{X_0^\varepsilon-X_d}_{\mathcal{Y}_Q}\leq C_0\varepsilon,\qquad 0\leq\varepsilon\leq\varepsilon_{\mathrm{init}}.
\end{equation}
In particular, for small values of $\varepsilon$, the initial state $X_0^\varepsilon$ lies in the geometric ball, and Lemma \ref{lem-geome-ball} shows that $\gamma_0^\varepsilon$ is a positively oriented Jordan curve.

\section{Functional  decomposition}\label{sec:decomposition}
Our aim in this section is to express the tangent functional in a form which is compatible with the reconstruction variables and their associated norms. The key step consists in isolating the cumulative interaction with larger spatial scales, which carries the potentially singular behavior near the origin. This contribution is encoded in a real-linear far-field operator, whereas the remaining terms are controlled through the cancellation structure of the tangent equation established in Section \ref{sec:tangent}.

This decomposition allows us to separate the evolution of the profiles $W$ and $U$ from that of the remainder $Z$, thereby reducing the well-posedness problem to a fixed-point argument in the reconstruction space.

Let us fix a state $X=(W,U,Z)$ in the geometric ball $\overline B_\rho(X_d)$. We suppress the time variable and we use exactly the reconstructed tangent $w_X$ from \eqref{eq:reconstruct}, together with the curve $\gamma_X$ given by \eqref{eq:primitive}. We define the chords
\begin{equation}\label{eq:CX}
	C_X(\theta,\eta)=\int_\eta^\theta w_X(\alpha)\,d\alpha=\gamma_X(\theta)-\gamma_X(\eta),
\end{equation}
where the tangent is extended periodically in the integral. Recall that the zero-mean condition makes $C_X(\theta,\eta)$ independent of the choice of periodic lifts. In particular, it holds that
\begin{equation*}
	C_X(\theta,\eta)=C_X(\theta,0)-C_X(\eta,0).
\end{equation*}
For $\theta\neq0$, we further introduce the scalar tangent increment
\begin{equation}\label{eq:NX}
	\mathcal{N}_X(\theta,\eta):=w_X(\theta)\cdot\big(w_X(\eta)-w_X(\theta)\big)^\perp.
\end{equation}
Then, the exact tangent functional \eqref{eq:tangent} reads
\begin{equation}\label{eq:VX}
	\V(w_X)(\theta)=\int_\T\K\big(C_X(\theta,\eta)\big)\mathcal{N}_X(\theta,\eta)\,d\eta.
\end{equation}

\paragraph{\bf Inner interaction and far-field subtraction.}
We fix $0<|\theta|\leq\delta$ and set $r=|\theta|$. First, we split
\begin{equation}\label{eq:VX-split}
	\V(w_X)(\theta)=\int_{|\eta|<r}\K\big(C_X(\theta,\eta)\big)\mathcal{N}_X(\theta,\eta)\,d\eta+\int_{|\eta|>r}\K\big(C_X(\theta,\eta)\big)\mathcal{N}_X(\theta,\eta)\,d\eta.
\end{equation}
Then, in the second integral above, we add and subtract the kernel based at the marked point, that is, we write that
\begin{equation*}
	\K\big(C_X(\theta,\eta)\big)=\K\big(C_X(0,\eta)\big)+\Big[\K\big(C_X(\theta,\eta)\big)-\K\big(C_X(0,\eta)\big)\Big].
\end{equation*}
Recall that, in complex notation, one has that
\begin{equation}\label{eq:KBS-complex}
	\K(z)=\frac{i}{2\pi\overline z},\qquad z\cdot v^\perp=\operatorname{Im}(z\overline v)=\frac{z\overline v-\overline zv}{2i}.
\end{equation}
Accordingly, for any $0<r\leq\pi$, we define the far-field real-linear operator
\begin{equation}\label{eq:trial-Bfar}
	B_{\far,X}(r)[z]:=\frac{1}{4\pi}\int_{|\eta|>r}\frac{\overline{w_X(\eta)}\,z-w_X(\eta)\,\overline z}{\overline{C_X(0,\eta)}}\,d\eta,\qquad z\in\C.
\end{equation}
By \eqref{eq:chord-arc}, we have that
\begin{equation*}
	|C_X(0,\eta)|\geq c|\eta|\geq cr
\end{equation*}
on the domain of integration, whereby the above integral converges absolutely. Moreover, setting $z=w_X(\theta)$, we see from \eqref{eq:KBS-complex} that
\begin{equation*}
	\K\big(C_X(0,\eta)\big)\mathcal{N}_X(\theta,\eta)=\frac1{4\pi}\,\frac{\overline{w_X(\eta)}z-w_X(\eta)\overline z}{\overline{C_X(0,\eta)}},
\end{equation*}
and therefore that
\begin{equation*}
	\int_{|\eta|>r}\K\big(C_X(0,\eta)\big)\mathcal{N}_X(\theta,\eta)\,d\eta=B_{\far,X}(r)[w_X(\theta)].
\end{equation*}
This yields the exact decomposition
\begin{equation}\label{eq:VX-decomp}
	\V(w_X)(\theta)=B_{\far,X}(r)[w_X(\theta)]+\mathcal{I}_X(\theta)+\mathcal{G}_X(\theta),
\end{equation}
where we have denoted the inner interaction
\begin{equation}\label{eq:IX}
	\mathcal{I}_X(\theta):=\int_{|\eta|<r}\K\big(C_X(\theta,\eta)\big)\mathcal{N}_X(\theta,\eta)\,d\eta
\end{equation}
and the kernel-difference interaction
\begin{equation}\label{eq:GX}
	\mathcal{G}_X(\theta):=\int_{|\eta|>r}\Big[\K\big(C_X(\theta,\eta)\big)-\K\big(C_X(0,\eta)\big)\Big]\mathcal{N}_X(\theta,\eta)\,d\eta.
\end{equation}
These are precisely the terms $I_X$ and $G_X$ from \eqref{eq:intro-scale-splitting}.

In order to keep track of the three actual sources, we write  
\begin{equation}\label{eq:sources}
	w_X=w_X^W+w_X^U+w_X^Z,\qquad w^W_X=\chi W(Q(|\cdot|)),\quad w^U_X=bU(Q(|\cdot|)),\quad w^Z_X=Z,
\end{equation}
where we used that $\chi b=b$. Then, for $j\in\{W,U,Z\}$, we set
\begin{equation}\label{eq:Nj}
	\mathcal{N}^j_X(\theta,\eta)=w_X(\theta)\cdot\big(w^j_X(\eta)-w^j_X(\theta)\big)^\perp,
\end{equation}
and we introduce the corresponding interactions
\begin{equation}\label{eq:Ij}
	\mathcal{I}^j_X(\theta)=\int_{|\eta|<r}\K\big(C_X(\theta,\eta)\big)\mathcal{N}^j_X(\theta,\eta)\,d\eta
\end{equation}
and
\begin{equation}\label{eq:Gj}
	\mathcal{G}^j_X(\theta)=\int_{|\eta|>r}\Big[\K\big(C_X(\theta,\eta)\big)-\K\big(C_X(0,\eta)\big)\Big]\mathcal{N}^j_X(\theta,\eta)\,d\eta.
\end{equation}
Since $\sum_j\mathcal{N}^j_X=\mathcal{N}_X$, it is readily seen that
\begin{equation*}
	\mathcal{I}_X=\sum_j\mathcal{I}^j_X
	\qquad\text{and}\qquad
	\mathcal{G}_X=\sum_j\mathcal{G}^j_X.
\end{equation*}

\subsection{Direct decomposition of the far-field operator}
We now decompose $B_{\far,X}$ into a profile term and a radial correction. The decomposition itself is given in Proposition \ref{prop:far}, while Lemma \ref{lem:map-coefficients} provides the regularity and Lipschitz bounds of its coefficients, uniformly on the geometric ball.

The decomposition rests on the secants issued from the marked point. More precisely, for $\epsilon\in\{\pm1\}$ and $0<u\leq\pi$, we define the oriented secants and the tangents
\begin{equation}\label{eq:direct-secants}
	m_\epsilon(u)=\frac{\gamma_X(\epsilon u)-\gamma_X(0)}{\epsilon u}=\int_0^1w_X(\epsilon us)\,ds,\qquad w_\epsilon(u)=w_X(\epsilon u),
\end{equation}
so that
\begin{equation}\label{eq:secant-chords}
	C_X(0,u)=-u\,m_+(u),\qquad C_X(0,-u)=u\,m_-(u).
\end{equation}
By virtue of \eqref{eq:chord-arc}, it holds that
\begin{equation*}
	|m_\pm(u)|\geq c_0:=\frac2\pi-\zeta>0,\qquad 0<u\leq\pi,
\end{equation*}
whereas \eqref{eq:geometric-bounds} entails that
\begin{equation*}
	|m_\pm(u)-1|<\frac13,\qquad 0<u\leq\delta.
\end{equation*}

Recall that $Q$ and $a$ are extended by zero to $(\delta,\pi]$. We introduce the profile coefficient
\begin{equation}\label{eq:direct-G}
	G_X(p)=\frac{U(p)}{\overline{W(p)}}-\frac{W(p)\overline{U(p)}}{\overline{W(p)}^{\,2}},\qquad p\in I,
\end{equation}
the paired residual
\begin{equation}\label{eq:direct-E-global}
	E_X(u)=\frac{w_+(u)}{\overline{m_+(u)}}-\frac{w_-(u)}{\overline{m_-(u)}}-2a(u)G_X(Q(u)),\qquad 0<u\leq\pi,
\end{equation}
the logarithmic coefficient
\begin{equation}\label{eq:FX}
	F_X(r)=\Log\left(\frac{\overline{m_+(r)}}{\overline{m_-(r)}}\right),\qquad 0<r\leq\delta,
\end{equation}
as well as the integrated residuals
\begin{equation}\label{eq:direct-M-T}
	M_X=-\int_0^\pi E_X(u)\,\frac{du}{u},\qquad T_X(r)=\int_0^rE_X(u)\,\frac{du}{u}.
\end{equation}
Here, $\Log$ denotes the principal branch of the logarithm. Let us check that it is well defined in \eqref{eq:FX}. For $0<r\leq\delta$, both secants lie in the disk $\{|z-1|<\frac13\}$, whence
\begin{equation*}
	\left|\frac{\overline{m_+(r)}}{\overline{m_-(r)}}-1\right|=\frac{|m_+(r)-m_-(r)|}{|m_-(r)|}<\frac{2/3}{2/3}=1.
\end{equation*}
Thus, the ratio lies in the disk of radius one about $1$, which is contained in the open right half-plane. Moreover, the arguments of $\overline{m_\pm(r)}$ lie in $(-\frac\pi6,\frac\pi6)$, so that
\begin{equation*}
	F_X(r)=\Log\overline{m_+(r)}-\Log\overline{m_-(r)}.
\end{equation*}
The integrals in \eqref{eq:direct-M-T} converge absolutely by \eqref{eq:direct-paired-expansion}, below. Further notice that
\begin{equation*}
	G_X(p)=\frac{2i\det(W(p),U(p))}{\overline{W(p)}^{\,2}}.
\end{equation*}

\begin{proposition}[Main decomposition of the far-field operator]\label{prop:far}
	For every $X=(W,U,Z)\in\overline B_\rho(X_d)$ and $0<r\leq\delta$, the far-field operator has the exact decomposition
	\begin{equation}\label{eq:direct-B-final}
		B_{\far,X}(r)[z]=\mathcal{B}_X(Q(r))[z]+\mathcal{C}_{\far,X}(r)[z],\qquad z\in\C,
	\end{equation}
	where
	\begin{equation}\label{eq:direct-B-profile}
		\mathcal{B}_X(p)[z]=\frac i4z+\kappa_X(p)\overline z,\qquad \kappa_X(p)=-\frac{M_X}{4\pi}+\frac1{2\pi}\int_0^pG_X(v)\,dv,
	\end{equation}
	and
	\begin{equation}\label{eq:direct-B-remainder}
		\mathcal{C}_{\far,X}(r)[z]=\frac1{4\pi}\big(F_X(r)z-T_X(r)\overline z\big).
	\end{equation}
	Moreover, one has that $|M_X|\leq C$ and, for all $0<r\leq\delta$,
	\begin{equation}\label{eq:direct-T-bounds}
		|F_X(r)|+|T_X(r)|\leq C\lambda(r),\qquad |\widehat{\partial}_r F_X(r)|+|\widehat{\partial}_r T_X(r)|\leq C\lambda^2(r).
	\end{equation}
\end{proposition}

\begin{proof}
The proof is divided into four parts. The first one describes the secants near the marked point, while the second and third ones compute the two complex coefficients of $B_{\far,X}$. The last part gathers the resulting identities.

\paragraph{\bf Structure of the secants.}
	For $0<u\leq\delta/2$, we set $p=Q(u)$ and we consider the even and odd parts of the tangents and of the secants
	\begin{equation*}
		w_{\mathrm e}=\frac12(w_++w_-),\quad w_{\mathrm o}=\frac12(w_+-w_-),\quad m_{\mathrm e}=\frac12(m_++m_-),\quad m_{\mathrm o}=\frac12(m_+-m_-).
	\end{equation*}
	Since $\chi=1$ on $[-u,u]$, the reconstruction \eqref{eq:inner} and the averages \eqref{eq:direct-secants} give that
	\begin{equation}\label{eq:secant-structure}
		\begin{aligned}
			w_{\mathrm e}(u)&=W(p)+\sigma_w(u), &\qquad w_{\mathrm o}(u)&=a(u)U(p)+e_w(u),
			\\
			m_{\mathrm e}(u)&=W(p)+\sigma_m(u), &\qquad m_{\mathrm o}(u)&=a(u)U(p)+e_m(u),
		\end{aligned}
	\end{equation}
	where the freezing errors $\sigma_w$, $\sigma_m$ and the jump errors $e_w$, $e_m$ are given by
	\begin{equation}\label{eq:secant-errors}
		\begin{aligned}
			\sigma_w(u)&=Z_{\mathrm{e}}(u),\qquad \sigma_m(u)=\int_0^1\big[W(Q(ut))-W(Q(u))\big]dt+\int_0^1Z_{\mathrm{e}}(ut)\,dt,
			\\
			e_w(u)&=Z_{\mathrm{o}}(u),\qquad e_m(u)=\int_0^1\big[a(ut)U(Q(ut))-a(u)U(Q(u))\big]dt+\int_0^1Z_{\mathrm{o}}(ut)\,dt.
		\end{aligned}
	\end{equation}

	Observe that the odd component $aU(Q)$ varies slowly across scales. Indeed, the identity $\widehat{\partial}_s Q=-a$ gives that
	\begin{equation*}
		\widehat{\partial}_s\big[a(s)U(Q(s))\big]=\widehat{\partial}_s a(s)\,U(Q(s))-a(s)^2U_p(Q(s)),
	\end{equation*}
	which is bounded by $C\lambda(s)^2$. Therefore, integrating between $r$ and $ru$, for inward and moderate outward ratios as in Lemma \ref{lem:scale}, we obtain that
	\begin{equation}\label{eq:far-slow-increments}
		\big|a(ru)U(Q(ru))-a(r)U(Q(r))\big|\leq C\lambda(r)^2|\log u|.
	\end{equation}
	Then, further employing the bound
	\begin{equation*}
		|W(Q(ut))-W(Q(u))|\leq\norm{W_p}_{L^\infty}|Q(ut)-Q(u)|\leq C\lambda(u)|\log t|,
	\end{equation*}
	the bounds \eqref{eq:Z-pointwise}, the monotonicity of $\lambda$ and the fact that $\int_0^1|\log t|\,dt=1$, we find that
	\begin{equation}\label{eq:secant-error-bounds}
		|\sigma_w(u)|+|\sigma_m(u)|\leq C\lambda(u),\qquad |e_w(u)|+|e_m(u)|\leq C\lambda(u)^2.
	\end{equation}

	It is to be emphasized that the secants are differentiable, even though $Z$ need not be. Indeed, since
	\begin{equation*}
		m_\epsilon(u)=\frac1u\int_0^uw_X(\epsilon s)\,ds
	\end{equation*}
	and $w_X$ is continuous on $\T\setminus\{0\}$, it holds that
	\begin{equation}\label{eq:secant-derivative}
		\widehat{\partial}_u m_\epsilon(u)=w_\epsilon(u)-m_\epsilon(u),\qquad 0<u\leq\pi.
	\end{equation}
	Now, let us denote the secant jump
	\begin{equation*}
		\Delta m=m_+-m_-=2m_{\mathrm o}.
	\end{equation*}
	Then, by \eqref{eq:secant-structure} and \eqref{eq:secant-derivative}, we have the identities
	\begin{equation}\label{eq:jump-identities}
		\Delta m=2aU(p)+2e_m,\qquad \widehat{\partial}_u\Delta m=2(w_{\mathrm o}-m_{\mathrm o})=2(e_w-e_m),\qquad \widehat{\partial}_u m_-=\sigma_w-\sigma_m-e_w+e_m.
	\end{equation}
	In particular, the first-order odd tangent and secant jumps coincide, and we obtain that
	\begin{equation}\label{eq:jump-bounds}
		|\Delta m(u)|\leq C\lambda(u),\qquad |\widehat{\partial}_u\Delta m(u)|\leq C\lambda(u)^2,\qquad |\widehat{\partial}_u m_-(u)|\leq C\lambda(u).
	\end{equation}
	Note that these computations only use endpoint values and averages of $Z$, and never its derivative. For $\delta/2<u\leq\delta$, all the quantities above are bounded, while $\lambda(u)\geq\lambda(\delta/2)>0$. Hence, upon increasing $C$, \eqref{eq:jump-bounds} holds for all $0<u\leq\delta$.

\paragraph{\bf The logarithmic coefficient.}
	We separate the two complex coefficients in \eqref{eq:trial-Bfar} by writing that
	\begin{equation}\label{eq:direct-two-coefficients}
		B_{\far,X}(r)[z]=\frac1{4\pi}\big(\Lambda_X(r)z-J_X(r)\overline z\big),
	\end{equation}
	where
	\begin{equation*}
		\Lambda_X(r)=\int_{r<|\eta|\leq\pi}\frac{\overline{w_X(\eta)}}{\overline{C_X(0,\eta)}}\,d\eta,\qquad J_X(r)=\int_{r<|\eta|\leq\pi}\frac{w_X(\eta)}{\overline{C_X(0,\eta)}}\,d\eta.
	\end{equation*}
	We claim that
	\begin{equation}\label{eq:direct-Lambda}
		\Lambda_X(r)=i\pi+F_X(r),\qquad 0<r\leq\delta.
	\end{equation}
	To see this, first observe that, since the labels $\pi$ and $-\pi$ coincide, the set $\{r<|\eta|\leq\pi\}$ is an arc of $\T$ running from $r$ to $-r$ through $\pi$, on which $C_X(0,\eta)\neq0$. Let $\ell(\eta)$ be a continuous logarithm of $C_X(0,\eta)$ along this arc. Since $\partial_\eta C_X(0,\eta)=-w_X(\eta)$, the integrand of $\Lambda_X$ is equal to $-\partial_\eta\overline{\ell(\eta)}$. Thus, integrating along the arc and using \eqref{eq:secant-chords}, we find that
	\begin{equation*}
		e^{\Lambda_X(r)}=e^{\overline{\ell(r)}-\overline{\ell(-r)}}=\frac{\overline{C_X(0,r)}}{\overline{C_X(0,-r)}}=-\frac{\overline{m_+(r)}}{\overline{m_-(r)}}=e^{i\pi+F_X(r)}.
	\end{equation*}
	Consequently, we have that
	\begin{equation*}
		\Lambda_X(r)-F_X(r)\in i\pi+2\pi i\Z.
	\end{equation*}
	Now, along the affine segment $X_s=(1-s)X_d+sX$, with $s\in[0,1]$, which stays in the geometric ball, both $\Lambda_{X_s}(r)$ and $F_{X_s}(r)$ depend continuously on $s$. Indeed, the integrands depend continuously on $s$, the denominators are bounded below by $c_0r$, and the secant ratio stays in the disk where $\Log$ is analytic. Hence, the difference $\Lambda_{X_s}(r)-F_{X_s}(r)$ is constant in $s$, and it suffices to compute it for the disk. For $\gamma_{\mathrm{circ}}$, one has that
	\begin{equation*}
		m_\pm(r)=\frac{2\sin(r/2)}{r}e^{\pm ir/2},\qquad F_{\mathrm{circ}}(r)=-ir.
	\end{equation*}
	Moreover, the integrand of $\Lambda$ is given by
	\begin{equation*}
		\frac{e^{-i\eta}}{-i(e^{-i\eta}-1)}=\frac i{1-e^{i\eta}}=-\frac12\cot(\eta/2)+\frac i2.
	\end{equation*}
	Its real part is odd and integrates to zero, whereby $\Lambda_{\mathrm{circ}}(r)=i(\pi-r)$. This completes the justification of \eqref{eq:direct-Lambda}. Observe that the branch constant $i\pi$ produces the fixed map $z\mapsto iz/4$.

	Next, since the segment joining $m_-(r)$ to $m_+(r)$ stays in the disk $\{|z-1|<\frac13\}$, where $\Log$ is analytic, the chosen logarithm gives that
	\begin{equation}\label{eq:direct-F-segment}
		F_X(r)=\int_0^1\frac{\overline{\Delta m(r)}}{\overline{m_-(r)}+t\,\overline{\Delta m(r)}}\,dt.
	\end{equation}
	Since the denominator is bounded below, \eqref{eq:jump-bounds} gives that $|F_X(r)|\leq C\lambda(r)$. Moreover, differentiating the identity $F_X=\Log\overline{m_+}-\Log\overline{m_-}$ and using that
	\begin{equation*}
		\overline{m_+}^{\,-1}-\overline{m_-}^{\,-1}=-\frac{\overline{\Delta m}}{\overline{m_+}\,\overline{m_-}},
	\end{equation*}
	we arrive at the exact identity
	\begin{equation}\label{eq:direct-F-derivative-identity}
		\widehat{\partial}_r F_X=\frac{\overline{\widehat{\partial}_r\Delta m}}{\overline{m_+}}-\overline{\widehat{\partial}_r m_-}\,\frac{\overline{\Delta m}}{\overline{m_+}\,\overline{m_-}}.
	\end{equation}
	The first numerator in the right-hand side above carries two weights, whereas, in the second term, $\widehat{\partial}_r m_-$ and $\Delta m$ carry one weight each. Thus, \eqref{eq:jump-bounds} yields that $|\widehat{\partial}_r F_X(r)|\leq C\lambda^2(r)$.

	\paragraph{\bf The pairing coefficient.}
	Changing variables $\eta=u$ on the positive arc and $\eta=-u$ on the negative one, and using \eqref{eq:secant-chords}, we obtain that
	\begin{equation}\label{eq:direct-J-paired}
		J_X(r)=-\int_r^\pi\left(\frac{w_+(u)}{\overline{m_+(u)}}-\frac{w_-(u)}{\overline{m_-(u)}}\right)\frac{du}{u}.
	\end{equation}
	Note that this change of variables does not introduce any endpoint term. The paired fraction is exactly given by
	\begin{equation}\label{eq:direct-paired-fraction}
		\frac{w_+}{\overline{m_+}}-\frac{w_-}{\overline{m_-}}=\frac{w_+\overline{m_-}-w_-\overline{m_+}}{\overline{m_+}\,\overline{m_-}}=\frac{2\big(w_{\mathrm o}\overline{m_{\mathrm e}}-w_{\mathrm e}\overline{m_{\mathrm o}}\big)}{\overline{m_+}\,\overline{m_-}}.
	\end{equation}
	It is to be emphasized that only the odd parts enter linearly, since the even parts always appear multiplied by odd ones.

	Now, for $0<u\leq\delta/2$ and $p=Q(u)$, we insert \eqref{eq:secant-structure} in the preceding identity. Then, the numerator becomes $\mathcal{N}_0+\mathcal{N}_1$, where
	\begin{equation*}
		\begin{aligned}
			\mathcal{N}_0&=a(u)\big(U(p)\overline{W(p)}-W(p)\overline{U(p)}\big),
			\\
			\mathcal{N}_1&=a\,U(p)\overline{\sigma_m}-a\,\sigma_w\overline{U(p)}+e_w\overline{m_{\mathrm e}}-w_{\mathrm e}\overline{e_m}.
		\end{aligned}
	\end{equation*}
	On the other hand, the denominator
	\begin{equation*}
		\mathcal{D}=\overline{m_+}\,\overline{m_-}=\overline{m_{\mathrm e}}^2-\overline{m_{\mathrm o}}^2
	\end{equation*}
	satisfies $|\mathcal{D}|\geq c_0^2$ and
	\begin{equation*}
		\overline{W(p)}^{\,2}-\mathcal{D}=-\overline{\sigma_m}\big(2\overline{W(p)}+\overline{\sigma_m}\big)+\overline{m_{\mathrm o}}^2.
	\end{equation*}
	By the definition \eqref{eq:direct-G}, we have that $2\mathcal{N}_0/\overline{W(p)}^{\,2}=2a(u)G_X(p)$. Hence, the residual \eqref{eq:direct-E-global} can be written as
	\begin{equation}\label{eq:EX-formula}
		E_X(u)=\frac{2\mathcal{N}_1}{\mathcal{D}}+\frac{2\mathcal{N}_0\big(\overline{W(p)}^{\,2}-\mathcal{D}\big)}{\mathcal{D}\,\overline{W(p)}^{\,2}},\qquad 0<u\leq\delta/2.
	\end{equation}
	By \eqref{eq:secant-error-bounds}, $\mathcal{N}_1$ is a sum of products of either two one-weight factors or a two-weight factor with a bounded one, while $\mathcal{N}_0$ and $\overline{W}^2-\mathcal{D}$ carry one weight each. Therefore, since $|W|\geq\frac23$, we obtain that
	\begin{equation*}
		|E_X(u)|\leq C\lambda(u)^2,\qquad 0<u\leq\delta/2.
	\end{equation*}
	For $\delta/2<u\leq\pi$, the residual \eqref{eq:direct-E-global} is bounded, because $|m_\pm|\geq c_0$. All in all, since $\lambda(u)\geq\lambda(\delta/2)$ for $u\geq\delta/2$, we conclude that
	\begin{equation}\label{eq:direct-paired-expansion}
		|E_X(u)|\leq C\lambda(u)^2\quad(0<u\leq\delta),\qquad |E_X(u)|\leq C\quad(\delta<u\leq\pi).
	\end{equation}

	\paragraph{\bf Conclusion of the proof.}
	We substitute the definition \eqref{eq:direct-E-global} into \eqref{eq:direct-J-paired} and we set
	\begin{equation*}
		\Phi_X(p):=\int_0^pG_X(v)\,dv.
	\end{equation*}
	Since $Q'(u)=-a(u)/u$ and $Q(\pi)=0$, the fundamental identity \eqref{eq:intro-primitive} takes the form
	\begin{equation*}
		\int_r^\pi a(u)G_X(Q(u))\,\frac{du}u=-\int_r^\pi\frac{d}{du}\Phi_X(Q(u))\,du=\Phi_X(Q(r)).
	\end{equation*}
	It follows that
	\begin{equation*}
		J_X(r)=-2\int_0^{Q(r)}G_X(p)\,dp-\int_r^\pi E_X(u)\,\frac{du}u.
	\end{equation*}
	The residual in the right-hand side above is absolutely integrable. Indeed, in view of \eqref{eq:direct-paired-expansion}, this follows from the fact that
	\begin{equation*}
		\int_0^r\lambda^2(u)\,\frac{du}u=\lambda(r)\qquad\text{whereas}\qquad\int_0^r\lambda(u)\,\frac{du}u=+\infty.
	\end{equation*}
	Hence, the quantities in \eqref{eq:direct-M-T} are well defined and satisfy
	\begin{equation*}
		|M_X|\leq C,\qquad |T_X(r)|\leq C\lambda(r),\qquad \widehat{\partial}_r T_X=E_X,
	\end{equation*}
	which, together with the bounds on $F_X$ established in the analysis of the logarithmic coefficient, proves \eqref{eq:direct-T-bounds}. Then, splitting the last integral at zero gives that
	\begin{equation}\label{eq:direct-J-final}
		J_X(r)=M_X-2\int_0^{Q(r)}G_X(p)\,dp+T_X(r).
	\end{equation}
	Finally, combining \eqref{eq:direct-Lambda} and \eqref{eq:direct-J-final} with \eqref{eq:direct-two-coefficients}, we arrive at
	\begin{equation*}
		B_{\far,X}(r)[z]=\frac i4z+\left(-\frac{M_X}{4\pi}+\frac1{2\pi}\int_0^{Q(r)}G_X(p)\,dp\right)\overline z+\frac1{4\pi}\big(F_X(r)z-T_X(r)\overline z\big).
	\end{equation*}
	This is exactly \eqref{eq:direct-B-final}, with the profile operator and the correction specified in the statement, thereby completing the proof of the proposition.

\end{proof}

Observe that the function $G_X$ only depends on $W$ and $U$, whereas the secants, the logarithmic coefficient and the paired fractions are computed from $w_X$. Consequently, $E_X$, $M_X$, $T_X$, $\mathcal{B}_X$ and the radial correction are all functions of the single input $X=(W,U,Z)$. Along an evolution, the quantity $M(t)=M_{X(t)}$ generally varies in time. It is to be emphasized that it is neither an additional unknown, nor a conserved quantity.

\begin{lemma}\label{lem:map-coefficients}
	Uniformly on the geometric ball, the profile derivative is given by
	\begin{equation}\label{eq:direct-B-profile-derivative}
		\partial_p\mathcal{B}_X(p)[z]=\frac{G_X(p)}{2\pi}\overline z,
	\end{equation}
	and the profile coefficients satisfy
	\begin{equation}\label{eq:map-coefficient-bounds}
		\begin{aligned}
			\norm{\kappa_X}_{C^2(I)}+\norm{\mathcal{B}_X}_{C^2(I)}&\leq C,
			\\
			\norm{\delta_X\kappa}_{C^2(I)}+\norm{\delta_X\mathcal{B}}_{C^2(I)}&\leq C\norm{X_1-X_2}_{\mathcal{Y}_Q}.
		\end{aligned}
	\end{equation}
	Moreover, the correction, regarded as a radial function on the punctured marked arc, satisfies
\begin{equation}\label{eq:correction-norm}
 \begin{aligned}
 \norm{\mathcal C_{\mathrm{far},X}}_{L^\infty(A_r)}
       &\leqslant C\lambda(r),&
 r^\beta[\mathcal C_{\mathrm{far},X}]_{C^\beta(A_r)}
       &\leqslant C\lambda^2(r),\\
 \norm{\delta_X \mathcal C_{\mathrm{far}}}_{L^\infty(A_r)}
       &\leqslant C\lambda(r)\|X_1-X_2\|_{\mathcal Y_Q},&
 r^\beta[\delta_X \mathcal C_{\mathrm{far}}]_{C^\beta(A_r)}
       &\leqslant C\lambda^2(r)\|X_1-X_2\|_{\mathcal Y_Q} ,
 \end{aligned}
\end{equation}
for all $0<r\leq\delta$.
\end{lemma}

\begin{proof}  
    	Throughout the proof, we will make use of the elementary identities
	\begin{equation}\label{eq:input-product-difference}
		A_1B_1-A_2B_2=(A_1-A_2)B_1+A_2(B_1-B_2),\qquad q_1^{-1}-q_2^{-1}=\frac{q_2-q_1}{q_1q_2}.
	\end{equation}
	They show that the difference of two products is bounded by the sum of the weights of the factors, provided each factor and its input difference carry the same weight. They also show that reciprocals of quantities bounded away from zero have input differences of the size of the input differences of the quantities themselves.

	\paragraph{\bf Linear structure.}
	We fix $0<u\leq\delta/2$ and $p=Q(u)$. The quantities $W(p)$, $U(p)$, $w_\pm(u)$, $m_\pm(u)$ and the errors \eqref{eq:secant-errors} are linear in the input $X$, because $Q$, $a$ and $\chi$ are fixed. Hence, their input differences obey the bounds \eqref{eq:secant-error-bounds} with an additional factor $\norm{X_1-X_2}_{\mathcal{Y}_Q}$, that is
	\begin{equation}\label{eq:far-jump-differences}
		\begin{aligned}
			|\delta_X\sigma_w|+|\delta_X\sigma_m|&\leq C\lambda(u)\norm{X_1-X_2}_{\mathcal{Y}_Q},
			\\
			|\delta_Xe_w|+|\delta_Xe_m|&\leq C\lambda(u)^2\norm{X_1-X_2}_{\mathcal{Y}_Q}.
		\end{aligned}
	\end{equation}
	Moreover, we have that
	\begin{equation*}
		|\delta_XW(p)|+|\delta_XU(p)|+|\delta_Xw_\pm(u)|+|\delta_Xm_\pm(u)|\leq C\norm{X_1-X_2}_{\mathcal{Y}_Q},
	\end{equation*}
	where the last two terms are controlled for all $0<u\leq\pi$ by \eqref{eq:reconstruction-bounds}.

	\paragraph{\bf The residual and the global coefficient.}
	We apply $\delta_X$ to \eqref{eq:EX-formula} and use \eqref{eq:input-product-difference}. In $\mathcal{N}_1$, each product has either two factors with one weight or one factor with two weights, so that, by \eqref{eq:far-jump-differences}, its difference carries two weights. The factor $\mathcal{N}_0$ and the factor
	\begin{equation*}
		\overline W^2-\mathcal{D}=-\overline{\sigma_m}(2\overline W+\overline{\sigma_m})+\overline{m_{\mathrm o}}^2
	\end{equation*}
	carry one weight, also for differences, since $m_{\mathrm o}=aU+e_m$. Furthermore, all reciprocals have denominators bounded below. Therefore, it holds that
	\begin{equation}\label{eq:far-error-Lipschitz}
		|\delta_XE(u)|\leq C\lambda^2(u)\norm{X_1-X_2}_{\mathcal{Y}_Q},\qquad 0<u\leq\delta.
	\end{equation}
	For $\delta/2<u\leq\delta$, this follows from the bounded case, since $\lambda(u)\geq\lambda(\delta/2)$. On $(\delta,\pi]$, the paired denominators are separated from zero, so that the difference is bounded by $C\norm{X_1-X_2}_{\mathcal{Y}_Q}$. Thus, integrating in \eqref{eq:direct-M-T}, we deduce that
	\begin{equation}\label{eq:far-MT-Lipschitz}
		\begin{gathered}
			|\delta_XM|\leq C\norm{X_1-X_2}_{\mathcal{Y}_Q},
			\\
			|\delta_XT(r)|\leq C\lambda(r)\norm{X_1-X_2}_{\mathcal{Y}_Q},\qquad |\widehat{\partial}_r(\delta_XT)(r)|\leq C\lambda^2(r)\norm{X_1-X_2}_{\mathcal{Y}_Q}.
		\end{gathered}
	\end{equation}

	\paragraph{\bf The logarithmic coefficient.}
	In \eqref{eq:direct-F-segment}, the jump $\Delta m=2aU+2e_m$ carries one weight, also for differences, and the denominators are bounded below. In \eqref{eq:direct-F-derivative-identity}, the first numerator is $2(e_w-e_m)$, which carries two weights, whereas the second term is the product of
	\begin{equation*}
		\widehat{\partial}_r m_-=\sigma_w-\sigma_m-e_w+e_m
	\end{equation*}
	and $\Delta m$, which carry one weight each. Hence, we obtain that
	\begin{equation}\label{eq:far-F-Lipschitz}
		|\delta_XF(r)|\leq C\lambda(r)\norm{X_1-X_2}_{\mathcal{Y}_Q},\qquad |\widehat{\partial}_r(\delta_XF)(r)|\leq C\lambda(r)^2\norm{X_1-X_2}_{\mathcal{Y}_Q},
	\end{equation}
	for $0<r\leq\delta/2$, and also for $\delta/2<r\leq\delta$ upon increasing $C$.

	\paragraph{\bf Profile coefficients.}
	We use the notation $f_p=\partial_pf$. The coefficient \eqref{eq:direct-G} has the derivative
	\begin{equation*}
		(G_X)_p=\frac{U_p}{\overline W}-\frac{U\overline{W_p}+W_p\overline U+W\overline{U_p}}{\overline W^{\,2}}+\frac{2W\overline U\,\overline{W_p}}{\overline W^{\,3}}.
	\end{equation*}
	Since $|W|\geq\frac23$, $W\in C^2(I)$ and $U\in C^1(I)$, the identities \eqref{eq:input-product-difference} give that
	\begin{equation*}
		\norm{G_X}_{C^1(I)}\leq C,\qquad \norm{\delta_XG}_{C^1(I)}\leq C\norm{X_1-X_2}_{\mathcal{Y}_Q}.
	\end{equation*}
	Moreover, the scalar profile coefficient in \eqref{eq:direct-B-profile} satisfies $\kappa_X(0)=-M_X/(4\pi)$ and
	\begin{equation*}
		(\kappa_X)_p=\frac{G_X}{2\pi},\qquad (\kappa_X)_{pp}=\frac{(G_X)_p}{2\pi}.
	\end{equation*}
	These formulas, combined with \eqref{eq:far-MT-Lipschitz}, establish the bounds on $\kappa_X$ in \eqref{eq:map-coefficient-bounds}. Since $\mathcal{B}_X(p)$ is the map $z\mapsto\frac i4z+\kappa_X(p)\overline z$, the bounds on $\mathcal{B}_X$ follow from \eqref{eq:real-linear}, and differentiating in $p$ gives \eqref{eq:direct-B-profile-derivative}.

	\paragraph{\bf The correction.}
	By \eqref{eq:real-linear}, the operator \eqref{eq:direct-B-remainder} has a norm which is bounded by $(|F_X(r)|+|T_X(r)|)/(4\pi)$, while its logarithmic derivative has a norm bounded by $(|\widehat{\partial}_r F_X|+|\widehat{\partial}_r T_X|)/(4\pi)$. Therefore, the first line of \eqref{eq:correction-norm} follows from \eqref{eq:direct-T-bounds}, the monotonicity of $\lambda$ and the inequality 
\begin{equation}\label{eq:annular-derivative}
	r^\beta [f]_{C^\beta (A_{r,\pm})}\leq r^\beta|A_r|^{1-\beta} \norm{\partial_\theta f}_{L^\infty(A_{r,\pm})}\leq e\, \norm{\theta\partial_\theta f}_{L^\infty(A_{r,\pm})},
\end{equation}    
which is valid for any function $f  $ belonging to $C^1 (A_{r,\pm})$, $r\in (0,\delta]$.
 The second line, on the other hand, follows in the same way from \eqref{eq:far-MT-Lipschitz} and \eqref{eq:far-F-Lipschitz}, thereby concluding the proof of the lemma.
\end{proof}

\subsection{Decomposition of the contour dynamics}
\label{sec:evolution}

We now distribute the tangent velocity among the three evolving components. The profile terms determine the first two equations, while the remaining terms determine the equation for $Z$.

Let us fix $X=(W,U,Z)$ in the geometric ball. It is to be emphasized that the profile variable $p\in I$ and the material label $\theta$ are independent. For $0<|\theta|\leq\delta$, we write $r=|\theta|$ and $q=Q(r)$. Then, the decomposition \eqref{eq:VX-decomp} gives that
\begin{equation}\label{eq:VX-sources}
	\V(w_X)(\theta)=B_{\far,X}(r)[w_X(\theta)]+\sum_{j=W,U,Z}\big(\mathcal{I}^j_X(\theta)+\mathcal{G}^j_X(\theta)\big).
\end{equation}
The local logarithmic moment computed in Section \ref{sec:local-interactions} produces the explicit forcing
\begin{equation}\label{eq:Vdirect-A}
	\mathfrak{A}_X(p)=\mathfrak{A}(W)(p):=\frac{i\pi}{4\overline{W(p)}}\operatorname{Im}\big(W(p)\overline{W_p(p)}\big)=\frac\pi8\left(\frac{W(p)}{\overline{W(p)}}\overline{W_p(p)}-W_p(p)\right).
\end{equation}
Since $\operatorname{Im}(W\overline{W_p})=-\det(W,W_p)$ and $W^\perp=iW=i|W|^2/\overline W$, this coincides with the expression
\begin{equation*}
	\mathfrak{A}(W)=-\frac\pi4\det(W,W_p)|W|^{-2}W^\perp
\end{equation*}
from Section \ref{sec:strategy}. Moreover, the forcing satisfies
\begin{equation*}
	\partial_p\mathfrak{A}(W)=\frac\pi8\left[\left(\frac{W_p}{\overline W}-\frac{W\overline{W_p}}{\overline W^{\,2}}\right)\overline{W_p}+\frac W{\overline W}\overline{W_{pp}}-W_{pp}\right].
\end{equation*}
Therefore, the uniform lower bound on $|W|$, the product inequality and the identities \eqref{eq:input-product-difference} give that
\begin{equation}\label{eq:map-A-Lipschitz}
	\norm{\mathfrak{A}(W)}_{C^1(I)}\leq C,\qquad \norm{\mathfrak{A}(W_1)-\mathfrak{A}(W_2)}_{C^1(I)}\leq C\norm{W_1-W_2}_{C^2(I)}.
\end{equation}

The leading local term is $b(\theta)\mathfrak{A}(W)(q)$. Observe that its factor $b$ is odd and has size $O(\lambda)$, which matches the component $bU(Q)$. Accordingly, we set
\begin{equation}\label{eq:EW}
	\mathcal{E}^W_X(\theta)=\mathcal{I}^W_X(\theta)+\mathcal{G}^W_X(\theta)-b(\theta)\mathfrak{A}(W)(q),
\end{equation}
\begin{equation}\label{eq:EU}
	\mathcal{E}^U_X(\theta)=\mathcal{I}^U_X(\theta)+\mathcal{G}^U_X(\theta)
\end{equation}
and
\begin{equation}\label{eq:EZ}
	\mathcal{E}^Z_X(\theta)=\mathcal{I}^Z_X(\theta)+\mathcal{G}^Z_X(\theta).
\end{equation}
Then, denoting $\mathcal{E}_X=\sum_j\mathcal{E}^j_X$, we obtain that
\begin{equation}\label{eq:VX-local}
	\V(w_X)(\theta)=B_{\far,X}(r)[w_X(\theta)]+b(\theta)\mathfrak{A}(W)(q)+\mathcal{E}_X(\theta).
\end{equation}
In Section \ref{sec:local-interactions}, we compute the extracted logarithmic moment and we prove the two-weight annular bounds and the Lipschitz estimates for $\mathcal{E}^j_X$. It is to be emphasized that these are calculated errors, and not additional unknowns.

Now, using the far-field decomposition \eqref{eq:direct-B-final}, we define the profile fields
\begin{equation}\label{eq:Vdirect-FW}
	F_W(X)(p)=\mathcal{B}_X(p)[W(p)]
\end{equation}
and
\begin{equation}\label{eq:Vdirect-FU}
	F_U(X)(p)=\mathcal{B}_X(p)[U(p)]+\mathfrak{A}(W)(p),
\end{equation}
as well as the remainder field
\begin{equation}\label{eq:Vdirect-FZ}
	F_Z(X)(\theta)=\V(w_X)(\theta)-\chi(\theta)\big[F_W(X)(Q(|\theta|))+b(\theta)F_U(X)(Q(|\theta|))\big].
\end{equation}
The cutoff product vanishes outside the marked arc, so that $F_Z$ is defined on the whole punctured circle. Note that the vector field
\begin{equation*}
	\mathcal{F}(X)=(F_W(X),F_U(X),F_Z(X))
\end{equation*}
depends on the full input. Indeed, $\mathcal{B}_X$ contains the global coefficient $M_X$, and every local kernel uses the reconstructed tangent $w_X$.

By real-linearity and the identity $\chi b=b$, we have, on the marked arc, that
\begin{equation}\label{eq:Bfar-w}
	\begin{aligned}
		B_{\far,X}(r)[w_X(\theta)]={}&\chi(\theta)\mathcal{B}_X(q)[W(q)]+b(\theta)\mathcal{B}_X(q)[U(q)]
		\\
		&+B_{\far,X}(r)[Z(\theta)]+\chi(\theta)\mathcal{C}_{\far,X}(r)[W(q)]+b(\theta)\mathcal{C}_{\far,X}(r)[U(q)].
	\end{aligned}
\end{equation}
Thus, substituting \eqref{eq:VX-local} and \eqref{eq:Bfar-w} into \eqref{eq:Vdirect-FZ} gives, for any $0<|\theta|\leq\delta$, that
\begin{equation}\label{eq:FZ-inner}
	F_Z(X)(\theta)=B_{\far,X}(r)[Z(\theta)]+\chi(\theta)\mathcal{C}_{\far,X}(r)[W(q)]+b(\theta)\mathcal{C}_{\far,X}(r)[U(q)]+\mathcal{E}_X(\theta).
\end{equation}
Observe that this identity includes the cutoff transition. Since the coefficients are radial, its even and odd parts are given by
\begin{equation}\label{eq:FZ-parity}
	\begin{aligned}
		(F_Z(X))_{\mathrm e}(r)&=B_{\far,X}(r)[Z_{\mathrm{e}}(r)]+\chi(r)\mathcal{C}_{\far,X}(r)[W(q)]+(\mathcal{E}_X)_{\mathrm e}(r),
		\\
		(F_Z(X))_{\mathrm o}(r)&=B_{\far,X}(r)[Z_{\mathrm{o}}(r)]+a(r)\mathcal{C}_{\far,X}(r)[U(q)]+(\mathcal{E}_X)_{\mathrm o}(r).
	\end{aligned}
\end{equation}
Thus, the even part has size $O(\lambda)$ and the odd part has size $O(\lambda^2)$, as required by \eqref{eq:Zspace}. The corresponding annular H\"older and Lipschitz bounds are established in Proposition \ref{prop:Vdirect-map}, below.

All in all, the resulting Cauchy system reads
\begin{equation}\label{eq:structured-cauchy-system}
	\left\{
	\begin{aligned}
		\partial_tW(t,p)&=\mathcal{B}_{X(t)}(p)[W(t,p)], &\qquad& p\in I,
		\\
		\partial_tU(t,p)&=\mathcal{B}_{X(t)}(p)[U(t,p)]+\mathfrak{A}(W(t,\cdot))(p), && p\in I,
		\\
		\partial_tZ(t,\theta)&=F_Z(X(t))(\theta), && \theta\neq0,
		\\
		X(0)&=X_0^\varepsilon,
	\end{aligned}
	\right.
\end{equation}
or, equivalently, $\partial_tX=\mathcal{F}(X)$ in the space \eqref{eq:Xnorm}. By \eqref{eq:Vdirect-FZ}, it holds, for every $X$ in the geometric ball, that
\begin{equation}\label{eq:Vdirect-reconstruction}
	\V(w_X)(\theta)=\chi(\theta)\big[F_W(X)(Q(|\theta|))+b(\theta)F_U(X)(Q(|\theta|))\big]+F_Z(X)(\theta),
\end{equation}
that is, $\V(w_X)=w_{\mathcal{F}(X)}$ is the reconstructed tangent of $\mathcal{F}(X)$. Along a solution, the differentiation of \eqref{eq:reconstruct} gives that
\begin{equation*}
	\begin{aligned}
		\partial_tw_{X(t)}(\theta)&=\chi(\theta)\big[(\partial_tW)(t,q)+b(\theta)(\partial_tU)(t,q)\big]+\partial_tZ(t,\theta)
		\\
		&=w_{\mathcal{F}(X(t))}(\theta)=\V(w_{X(t)})(\theta).
	\end{aligned}
\end{equation*}
Here, the functions $Q$, $b$ and $\chi$ are fixed in time. Therefore, the first two equations are differentiated at fixed $p$, whereas the third one is differentiated at a fixed material label $\theta$. In particular, no transport derivative in $p$ appears.

\section{Singular integrals and local interactions}
\label{sec:local-interactions}

In this section, we estimate the local integral terms and their dependence on the trial input. More specifically, in Lemma \ref{lem:local-Cauchy}, we begin by establishing a Cauchy-kernel estimate which treats the diagonal singularity. This estimate gives the regularity of the tangent velocity on arcs separated from the marked point, as shown in Lemma \ref{lem:regular-arcs}. After rescaling, it also provides the two-weight bounds for the local errors near the marked point, which are stated in Lemma \ref{lem:map-local}. It is to be emphasized that the latter lemma is the place where the logarithmic moment, and hence the forcing $\mathfrak{A}(W)$, is computed.

\subsection{A two-sided Cauchy estimate}
The result below provides a H\"older bound for an integral with a canceled Cauchy singularity. The same bound also gives a Lipschitz dependence on the coefficient and on the density.

\begin{lemma}\label{lem:local-Cauchy}
	Let $0<\beta<1$,   $J\Subset J_1$ be bounded intervals, and   $\rho\in C^\infty_c(\R;\R)$ be an even function such that $\xi-\operatorname{supp}\rho\subset J_1$, for every $\xi\in J$. For any $g\in C^\beta(J_1)$ and any jointly $C^\beta$ coefficient $A$ on $J_1\times J_1$ with values in the real-linear maps of $\C$, we define
	\begin{equation*}
		T_Ag(\xi)=\int_{J_1}\frac{\rho(\xi-y)}{\xi-y}A(\xi,y)\big[g(y)-g(\xi)\big]\,dy,\qquad\xi\in J.
	\end{equation*}
	Then, it holds that
	\begin{equation}\label{eq:map-CZ}
		\norm{T_Ag}_{C^\beta(J)}\leq C\norm{A}_{C^\beta(J_1\times J_1)}\norm{g}_{C^\beta(J_1)},
	\end{equation}
	where $C>0$ only depends on $\beta$, $J$, $J_1$ and $\rho$. Moreover, one has that
	\begin{equation}\label{eq:Cauchy-difference}
		\norm{T_{A_1}g_1-T_{A_2}g_2}_{C^\beta(J)}\leq C\Big(\norm{A_1-A_2}_{C^\beta(J_1\times J_1)}\norm{g_1}_{C^\beta(J_1)}+\norm{A_2}_{C^\beta(J_1\times J_1)}\norm{g_1-g_2}_{C^\beta(J_1)}\Big).
	\end{equation}
\end{lemma}

\begin{proof}
	For convenience of notation, we write
	\begin{equation*}
		M=\norm{A}_{C^\beta(J_1\times J_1)},\qquad H=[g]_{C^\beta(J_1)},\qquad K(t)=\frac{\rho(t)}t.
	\end{equation*}
	The integral defining $T_Ag$ converges absolutely and satisfies
	\begin{equation*}
		\norm{T_Ag}_{L^\infty(J)}\leq MH\int_\R|\rho(t)||t|^{\beta-1}\,dt\leq CMH.
	\end{equation*}
	We now prove the corresponding H\"older estimate. To that end, we separate the diagonal coefficient by setting 
	\begin{equation*}
		a(\xi)=A(\xi,\xi),\qquad B(\xi,y)=A(\xi,y)-A(\xi,\xi),
	\end{equation*}
	so that
	\begin{equation*}
		T_Ag(\xi)=a(\xi)Sg(\xi)+Rg(\xi),
	\end{equation*}
	where
	\begin{equation*}
		Sg(\xi)=\int_{J_1}K(\xi-y)\big[g(y)-g(\xi)\big]dy,\qquad Rg(\xi)=\int_{J_1}K(\xi-y)B(\xi,y)\big[g(y)-g(\xi)\big]dy.
	\end{equation*}

	\paragraph{\bf The constant-coefficient term.}
	The same value estimate as above gives that $\norm{Sg}_{L^\infty(J)}\leq CH$. Now, we fix $\xi,\xi'\in J$, we set $d=|\xi-\xi'|$ and we first suppose that
	\begin{equation*}
		0<d<\frac14\dist(J,\partial J_1).
	\end{equation*}
	Then, we introduce
	\begin{equation*}
		E=[\xi-2d,\xi+2d]\subset J_1,\qquad F=J_1\setminus E,\qquad k_\eta(y)=K(\eta-y).
	\end{equation*}
	For $y\in F$, we have that $|y-\xi'|\geq|y-\xi|-d\geq\frac12|y-\xi|$. Hence, since $|K'(t)|\leq C|t|^{-2}$ on the bounded set $J_1-J_1$, the mean value theorem gives that
	\begin{equation*}
		|k_\xi(y)-k_{\xi'}(y)|\leq C\frac{d}{|y-\xi|^2}.
	\end{equation*}
	Next, we split the difference as
	\begin{equation*}
		\begin{aligned}
			Sg(\xi)-Sg(\xi')={}&\int_Ek_\xi(y)\big[g(y)-g(\xi)\big]dy-\int_Ek_{\xi'}(y)\big[g(y)-g(\xi')\big]dy
			\\
			&+\int_F\big[k_\xi(y)-k_{\xi'}(y)\big]\big[g(y)-g(\xi)\big]dy+\big[g(\xi')-g(\xi)\big]\int_Fk_{\xi'}(y)\,dy.
		\end{aligned}
	\end{equation*}
	Since $E\subset[\xi'-3d,\xi'+3d]$, the two integrals over $E$ are bounded by $CHd^\beta$. On the other hand, the integral over $F$ is bounded by
	\begin{equation*}
		CHd\int_{2d}^\infty s^{\beta-2}\,ds\leq CHd^\beta.
	\end{equation*}
	As for the last term, the support condition and the evenness of $\rho$ imply that
	\begin{equation*}
		\pv\int_{J_1}k_{\xi'}(y)\,dy=\pv\int_\R\frac{\rho(t)}{t}\,dt=0,
	\end{equation*}
	whence
	\begin{equation*}
		\int_Fk_{\xi'}=-\pv\int_Ek_{\xi'}.
	\end{equation*}
	Setting $\tau=\xi'-\xi$, the variable $t=\xi'-y$ ranges over $[\tau-2d,\tau+2d]$ when $y\in E$. The symmetric part $[-(2d-|\tau|),2d-|\tau|]$ contributes zero by oddness, and the remaining interval has endpoints $2d-|\tau|=d$ and $2d+|\tau|=3d$. Consequently, we obtain that
	\begin{equation*}
		\left|\int_Fk_{\xi'}(y)\,dy\right|\leq\norm{\rho}_\infty\int_d^{3d}\frac{dt}t=\norm{\rho}_\infty\log3,
	\end{equation*}
	so that the last term is bounded by $CHd^\beta$, as well. For larger values of $d$, the $L^\infty$ bound suffices. All in all, we have shown that $\norm{Sg}_{C^\beta(J)}\leq CH$. Then, since
	\begin{equation*}
		\norm{a(\xi)}\leq M
		\qquad\text{and}\qquad
		\norm{a(\xi)-a(\xi')}\leq M(2|\xi-\xi'|)^\beta,
	\end{equation*}
	classical product laws in H\"older space   gives that $\norm{aSg}_{C^\beta(J)}\leq CMH$.

	\paragraph{\bf The off-diagonal term.}
	For $t\in\operatorname{supp}\rho$ and $\xi\in J$, the support assumption ensures that $\xi-t\in J_1$. We set
	\begin{equation*}
		B_t(\xi)=A(\xi,\xi-t)-A(\xi,\xi).
	\end{equation*}
	Then, changing variables gives that
	\begin{equation*}
		Rg(\xi)=\int_\R\frac{\rho(t)}tB_t(\xi)\big[g(\xi-t)-g(\xi)\big]dt.
	\end{equation*}
	The H\"older bounds yield that
	\begin{equation*}
		\norm{B_t(\xi)}\leq M|t|^\beta,\qquad |g(\xi-t)-g(\xi)|\leq H|t|^\beta
	\end{equation*}
	and, for all $\xi,\xi'\in J$, that
	\begin{equation*}
		\norm{B_t(\xi)-B_t(\xi')}\leq CM|\xi-\xi'|^\beta,\qquad \big|g(\xi-t)-g(\xi)-\big(g(\xi'-t)-g(\xi')\big)\big|\leq2H|\xi-\xi'|^\beta.
	\end{equation*}
	It follows that
	\begin{equation*}
		\begin{aligned}
			\norm{Rg}_{L^\infty(J)}&\leq MH\int_\R|\rho(t)||t|^{2\beta-1}\,dt\leq CMH,
			\\
			|Rg(\xi)-Rg(\xi')|&\leq CMH|\xi-\xi'|^\beta\int_\R|\rho(t)||t|^{\beta-1}\,dt.
		\end{aligned}
	\end{equation*}
	Hence, we obtain that $\norm{Rg}_{C^\beta(J)}\leq CMH$, which, combined with the bound on $aSg$, establishes \eqref{eq:map-CZ}.

	Finally, by real-linearity, it holds that
	\begin{equation*}
		T_{A_1}g_1-T_{A_2}g_2=T_{A_1-A_2}g_1+T_{A_2}(g_1-g_2),
	\end{equation*}
	and applying \eqref{eq:map-CZ} to both terms in the right-hand side above proves \eqref{eq:Cauchy-difference}, thereby completing the proof of the lemma.
\end{proof}

\subsection{Regular arcs}

Here, we estimate the tangent velocity, and more generally the singular integral with an arbitrary density, on arcs separated from the marked point. For $X$ in the geometric ball and a bounded density $g$ on $\T$, we write
\begin{equation}\label{eq:TX}
	\begin{aligned}
		\mathcal{N}_{X,g}(\theta,\eta)&:=w_X(\theta)\cdot\big(g(\eta)-g(\theta)\big)^\perp=\operatorname{Im}\Big(w_X(\theta)\,\overline{g(\eta)-g(\theta)}\Big),
		\\
		\mathcal{T}_Xg(\theta)&:=\int_\T\K\big(C_X(\theta,\eta)\big)\mathcal{N}_{X,g}(\theta,\eta)\,d\eta.
	\end{aligned}
\end{equation}
Observe that, with $g=w_X$, this is the tangent functional, that is $\mathcal{T}_Xw_X=\V(w_X)$, while, with $g=w^j_X$, it is the full interaction of the source $j$.

\begin{lemma}[Regular arcs]\label{lem:regular-arcs}
	Let $J\Subset J_1\Subset\T\setminus\{0\}$ be arcs with $|J_1|<\pi$, identified with real intervals through fixed lifts. For a bounded density $g$ with $g\in C^\beta(J_1)$, we set
	\begin{equation*}
		\norm{g}_*=\norm{g}_{L^\infty(\T)}+\norm{g}_{C^\beta(J_1)}.
	\end{equation*}
	Then, uniformly on the geometric ball, it holds that
	\begin{equation}\label{eq:chart}
		\norm{\mathcal{T}_Xg}_{C^\beta(J)}\leq C\norm{g}_*,\qquad \norm{\mathcal{T}_{X_1}g_1-\mathcal{T}_{X_2}g_2}_{C^\beta(J)}\leq C\big(\norm{X_1-X_2}_{\mathcal{Y}_Q}\norm{g_1}_*+\norm{g_1-g_2}_*\big),
	\end{equation}
	where $C>0$ depends on $J$ and $J_1$. Consequently, for every compact set $\Sigma\subset\T\setminus\{0\}$, one has that
	\begin{equation}\label{eq:map-regular}
		\norm{\V(w_X)}_{C^\beta(\Sigma)}\leq C_\Sigma,\qquad \norm{\V(w_{X_1})-\V(w_{X_2})}_{C^\beta(\Sigma)}\leq C_\Sigma\norm{X_1-X_2}_{\mathcal{Y}_Q}.
	\end{equation}
\end{lemma}

\begin{proof}
	We choose $0<h_0<\dist(J,\partial J_1)$ and an even function $\rho\in C^\infty_c(-h_0,h_0)$ which is equal to one on $[-h_0/2,h_0/2]$. Then, it holds that $\theta-\operatorname{supp}\rho\subset J_1$, for every $\theta\in J$. Let
	\begin{equation*}
		\rho_\T(h)=\sum_{k\in\Z}\rho(h+2\pi k)
	\end{equation*}
	be its periodic extension. We then have the exact splitting
	\begin{equation*}
		\mathcal{T}_Xg=\mathcal{T}^{\mathrm{loc}}_Xg+\mathcal{T}^{\mathrm{sep}}_Xg\quad\text{on }J,
	\end{equation*}
	where
	\begin{equation*}
		\begin{aligned}
			\mathcal{T}^{\mathrm{loc}}_Xg(\theta)&=\int_{J_1}\rho(\theta-\eta)\K\big(C_X(\theta,\eta)\big)\mathcal{N}_{X,g}(\theta,\eta)\,d\eta,
			\\
			\mathcal{T}^{\mathrm{sep}}_Xg(\theta)&=\int_\T\big[1-\rho_\T(\theta-\eta)\big]\K\big(C_X(\theta,\eta)\big)\mathcal{N}_{X,g}(\theta,\eta)\,d\eta.
		\end{aligned}
	\end{equation*}
	The support condition restricts the local integral to $J_1$, where $\rho_\T(\theta-\eta)=\rho(\theta-\eta)$. Note that only the local term contains the direct pole.

	\paragraph{\bf The local term.}
	For $\theta,\eta\in J_1$, we define the averaged tangent and the coefficient
	\begin{equation}\label{eq:mX-AX}
		m_X(\theta,\eta)=\int_0^1w_X\big(\eta+t(\theta-\eta)\big)\,dt,\qquad A_X(\theta,\eta)[z]=\K\big(m_X(\theta,\eta)\big)\operatorname{Im}\big(w_X(\theta)\overline z\big).
	\end{equation}
	The chord factorization $C_X(\theta,\eta)=(\theta-\eta)m_X(\theta,\eta)$ and the homogeneity
	\begin{equation*}
		\K(sz)=s^{-1}\K(z),\qquad s\in\R\setminus\{0\},
	\end{equation*}
	give that
	\begin{equation*}
		\mathcal{T}^{\mathrm{loc}}_Xg(\theta)=\int_{J_1}\frac{\rho(\theta-\eta)}{\theta-\eta}A_X(\theta,\eta)\big[g(\eta)-g(\theta)\big]d\eta=T_{A_X}g(\theta).
	\end{equation*}
	Moreover, the averaged tangent is jointly $C^\beta$. Indeed, one has that
	\begin{equation*}
		\begin{aligned}
			|m_X(\theta,\eta)-m_X(\theta',\eta')|&\leq[w_X]_{C^\beta(J_1)}\int_0^1\big(t|\theta-\theta'|+(1-t)|\eta-\eta'|\big)^\beta dt
			\\
			&\leq[w_X]_{C^\beta(J_1)}\big(|\theta-\theta'|+|\eta-\eta'|\big)^\beta.
		\end{aligned}
	\end{equation*}
	The same estimate holds for $\delta_Xm$, since $m_X$ is linear in $X$. Furthermore, by \eqref{eq:chord-arc}, it holds that $|m_X|\geq c_0$ off the diagonal, while, on the diagonal, we have that
	\begin{equation*}
		|m_X(\theta,\theta)|=|w_X(\theta)|\geq1-\zeta\geq c_0.
	\end{equation*}
	Along the affine segment $X_s$ joining $X_2$ to $X_1$, the averaged tangent $m_{X_s}$ is the convex combination of $m_{X_2}$ and $m_{X_1}$, and it obeys the same lower bound. Since $\K$ is smooth on $\{|z|\geq c_0\}$, writing that
	\begin{equation*}
		\K(m_{X_1})-\K(m_{X_2})=\int_0^1D\K(m_{X_s})[\delta_Xm]\,ds
	\end{equation*}
	and using \eqref{eq:reconstruction-bounds} and the product inequality, we obtain that
	\begin{equation*}
		\norm{A_X}_{C^\beta(J_1\times J_1)}\leq C,\qquad \norm{\delta_XA}_{C^\beta(J_1\times J_1)}\leq C\norm{X_1-X_2}_{\mathcal{Y}_Q}.
	\end{equation*}
	Therefore, Lemma \ref{lem:local-Cauchy}, applied with the coefficient-density pairs $(A_{X_1}-A_{X_2},g_1)$ and $(A_{X_2},g_1-g_2)$ for differences, gives the bounds \eqref{eq:chart} for $\mathcal{T}^{\mathrm{loc}}_X$.

	\paragraph{\bf The separated term.}
	We set
	\begin{equation*}
		B_X(\theta,\eta)=[1-\rho_\T(\theta-\eta)]\K(C_X(\theta,\eta)),
	\end{equation*}
	which we extend by zero near the diagonal. Wherever $1-\rho_\T$ or $\rho_\T'$ is nonzero, we have that $d_\T(\theta,\eta)\geq h_0/2$, so that the chord has modulus at least $c_0h_0/2$. Since $\partial_\theta C_X(\theta,\eta)=w_X(\theta)$, we compute that
	\begin{equation*}
		\partial_\theta B_X(\theta,\eta)=-\rho_\T'(\theta-\eta)\K\big(C_X(\theta,\eta)\big)+\big[1-\rho_\T(\theta-\eta)\big]D\K\big(C_X(\theta,\eta)\big)[w_X(\theta)].
	\end{equation*}
	Since $|\delta_XC|\leq2\pi\norm{\delta_Xw}_{L^\infty}$, the geometric bounds and \eqref{eq:reconstruction-bounds} imply that
	\begin{equation*}
		\sup_{\eta\in\T}\norm{B_X(\cdot,\eta)}_{C^1(J)}\leq C,\qquad \sup_{\eta\in\T}\norm{\delta_XB(\cdot,\eta)}_{C^1(J)}\leq C\norm{X_1-X_2}_{\mathcal{Y}_Q}.
	\end{equation*}
	Moreover, uniformly in $\eta$, the numerator satisfies
	\begin{equation*}
		\norm{\mathcal{N}_{X,g}(\cdot,\eta)}_{C^\beta(J)}\leq C\norm{g}_*.
	\end{equation*}
	As for differences, the identity
	\begin{equation*}
		\mathcal{N}_{X_1,g_1}-\mathcal{N}_{X_2,g_2}=\operatorname{Im}\Big(\delta_Xw(\theta)\,\overline{g_1(\eta)-g_1(\theta)}+w_{X_2}(\theta)\,\overline{(g_1-g_2)(\eta)-(g_1-g_2)(\theta)}\Big)
	\end{equation*}
	shows that they are bounded in $C^\beta(J)$ by $C(\norm{X_1-X_2}_{\mathcal{Y}_Q}\norm{g_1}_*+\norm{g_1-g_2}_*)$, uniformly in $\eta$. Thus, the product inequality, followed by an integration over $\T$, controls the separated term and its differences. Observe that only the boundedness of $g(\eta)$ is used away from $J_1$, in particular near the marked label.

	\paragraph{\bf Compact sets.}
	Taking $g=w_X$ and using \eqref{eq:reconstruction-bounds} establishes \eqref{eq:map-regular} on each chart $J$. Now, we cover $\Sigma$ by finitely many such charts and we let $d_0>0$ be a Lebesgue number of the cover. Then, every pair of points of $\Sigma$ at distance less than $d_0$ lies in a common chart, whereas, for the remaining pairs, the supremum norm and the factor $d_0^{-\beta}$ control the H\"older quotient. This proves \eqref{eq:map-regular}, with a constant depending on $\Sigma$, and concludes the proof of the lemma.
\end{proof}

\subsection{Local interactions near the marked point}

We now bound the three local errors \eqref{eq:EW}--\eqref{eq:EZ} in the two-weight annular norm \eqref{eq:annnorm}. At coarse scales, this follows from Lemma \ref{lem:regular-arcs}. At fine scales, we rescale the labels by the observation scale and we compare the rescaled integrals with explicit flat integrals, whose logarithmic moment produces the forcing $\mathfrak{A}(W)$.

\begin{lemma}\label{lem:map-local}
	Uniformly on the geometric ball, it holds that
	\begin{equation}\label{eq:map-local-bounds}
		\norm{\mathcal{E}^j_X}_{\ann}\leq C,\qquad \norm{\delta_X\mathcal{E}^j}_{\ann}\leq C\norm{X_1-X_2}_{\mathcal{Y}_Q},
	\end{equation}
	for $j=W,U,Z$.
\end{lemma}

\begin{proof}
	Throughout the proof, the functions $Q$, $b$ and $\chi$ are fixed, and $r_*$ denotes a small number such that
	\begin{equation*}
		0<r_*<\min\{\delta^2/16,e^{-8}\},
	\end{equation*}
	which will be decreased finitely many times below.

	\paragraph{\bf Coarse scales.}
	Let $\Sigma_*=\{r_*/e\leq|\theta|\leq\delta\}$, which is a compact subset of $\T\setminus\{0\}$. By definition of $\mathcal{I}^j_X$ and $\mathcal{G}^j_X$, we have that
	\begin{equation*}
		(\mathcal{I}^j_X+\mathcal{G}^j_X)(\theta)=\mathcal{T}_Xw^j_X(\theta)-S^j_X(\theta),
	\end{equation*}
	where
	\begin{equation*}
		S^j_X(\theta)=\int_{|\eta|>|\theta|}\K\big(C_X(0,\eta)\big)\mathcal{N}^j_X(\theta,\eta)\,d\eta.
	\end{equation*}
	The densities $w^j_X$ are linear in $X$, bounded, and they belong to $C^\beta$ on every chart of $\Sigma_*$, with norms bounded by $C\norm{X}_{\mathcal{Y}_Q}$, as shown in the proof of the reconstruction bounds in Lemma \ref{lem-geome-ball}. Therefore, Lemma \ref{lem:regular-arcs} bounds $\mathcal{T}_Xw^j_X$ and its input differences in $C^\beta(\Sigma_*)$.

	In $S^j_X$, the evaluation label stays away from zero, so that $|C_X(0,\eta)|\geq c_0r_*/e$ and the kernel is bounded. Moreover, the numerator is $C^\beta$ in $\theta$, uniformly in $\eta$, and the integration set $\{|\eta|>|\theta|\}$ changes by a set of measure at most $2|\theta-\theta'|$ when $\theta$ is replaced by $\theta'$. Thus, integrating the H\"older difference on the common domain and the value bound on the symmetric difference shows that $S^j_X$ is bounded in $C^\beta$ on every chart of $\Sigma_*$, with a Lipschitz dependence on $X$. Furthermore, the subtracted term $b\,\mathfrak{A}(W)(Q(|\theta|))$ is Lipschitz on $\Sigma_*$, by \eqref{eq:map-A-Lipschitz}. Hence, we obtain that
	\begin{equation*}
		\norm{\mathcal{E}^j_X}_{C^\beta(\Sigma_*)}\leq C_{r_*},\qquad \norm{\delta_X\mathcal{E}^j}_{C^\beta(\Sigma_*)}\leq C_{r_*}\norm{X_1-X_2}_{\mathcal{Y}_Q}.
	\end{equation*}
	For $r_*\leq r\leq\delta$, the annuli $A_{r,\pm}$ lie in $\Sigma_*$ and $\lambda(r)\geq\lambda(r_*)$, so that these bounds give the contribution of the coarse scales to \eqref{eq:map-local-bounds}.

	\paragraph{\bf Rescaling.}
	We fix $0<r\leq r_*$, a side $\epsilon\in \{ \pm \}$, and we set
	\begin{equation*}
		\theta=r\xi,\quad \eta=ry,\qquad J_\epsilon=\epsilon[1/e,1],\qquad D_r=(-\pi/r,\pi/r],\qquad M_r=\{y:\sqrt r\leq|y|\leq r^{-1/2}\}.
	\end{equation*}
	Here, $r$ is fixed while $\xi\in J_\epsilon$ varies. We define the rescaled tangents and chords
	\begin{equation*}
		P_r(y)=w_X(ry),\qquad P^j_r(y)=w^j_X(ry),\qquad Y_r(y)=\frac{C_X(ry,0)}r=\frac{\gamma_X(ry)-\gamma_X(0)}r,
	\end{equation*}
	so that
	\begin{equation*}
		Y_r'=P_r,\qquad C_X(r\xi,ry)=r(Y_r(\xi)-Y_r(y)),\qquad C_X(0,ry)=-rY_r(y).
	\end{equation*}
	By \eqref{eq:chord-arc}, it holds that
	\begin{equation*}
		|Y_r(\xi)-Y_r(y)|\geq c_0|\xi-y|,\quad\text{for }|\xi-y|\leq\pi/r,
		\qquad\text{and}\qquad
		|Y_r(y)|\geq c_0|y|.
	\end{equation*}
	Observe that the kernel factor $r^{-1}$ cancels the Jacobian $d\eta=r\,dy$. Therefore, adding the inner and outer component integrals gives that
	\begin{equation}\label{eq:rescaled}
		(\mathcal{I}^j_X+\mathcal{G}^j_X)(r\xi)=\int_{D_r}\mathsf{H}_r(\xi,y)\mathcal{N}^j_r(\xi,y)\,dy,
	\end{equation}
	where
	\begin{equation}\label{eq:Hr}
		\mathsf{H}_r(\xi,y)=\K\big(Y_r(\xi)-Y_r(y)\big)-\mathbf{1}_{\{|y|>|\xi|\}}\K\big(-Y_r(y)\big),\qquad \mathcal{N}^j_r(\xi,y)=\operatorname{Im}\Big(P_r(\xi)\,\overline{P^j_r(y)-P^j_r(\xi)}\Big).
	\end{equation}
	The first part of $\mathsf{H}_r$ is the direct kernel, which is singular at $y=\xi$, whereas the second part is the basepoint kernel, which is regular for $y$ away from $0$. We split the integral over $M_r$ and over $D_r\setminus M_r$, and only the moderate integral will be expanded. Since $r\leq r_*<\min\{\delta^2/16,e^{-8}\}$, we have, for $y\in M_r$, that
	\begin{equation*}
		r|y|\leq\sqrt r\leq\delta/4
		\qquad\text{and}\qquad
		|\log|y||\leq\frac12\log(1/r).
	\end{equation*}
	In particular, the cutoff equals one, and Lemmas \ref{lem:scale} and \ref{lem:Z-increments} apply with ratio $|y|$. For simplicity, we will use the abbreviations
	\begin{equation*}
		\lambda=\lambda(r),\quad p=Q(r),\quad a=a(r),\quad W=W(p),\quad W_p=W_p(p),\quad U=U(p),
	\end{equation*}
	and
	\begin{equation*}
		\ell(y)=1+|\log|y||.
	\end{equation*}

	\paragraph{\bf Expansion of the sources.}
	On $M_r$, the reconstruction gives that
	\begin{equation*}
		P^W_r(y)=W(Q(r|y|)),\quad P^U_r(y)=\sgn(y)a(r|y|)U(Q(r|y|)),\quad P^Z_r(y)=Z_{\mathrm{e}}(r|y|)+\sgn(y)Z_{\mathrm{o}}(r|y|).
	\end{equation*}
	We define the leading densities
	\begin{equation}\label{eq:leading-densities}
		f^W_r(y)=-aW_p\log|y|,\qquad f^U_r(y)=a\sgn(y)U,\qquad f^Z_r(y)=0.
	\end{equation}
	Then, we have the exact expansions
	\begin{equation}\label{eq:local-source-expansions}
		P^W_r=W+f^W_r+e^W_r,\qquad P^U_r=f^U_r+e^U_r,\qquad P^Z_r=Z_{\mathrm{e}}(r)+e^Z_r,
	\end{equation}
	where the errors are given by
	\begin{equation}\label{eq:density-errors}
		\begin{aligned}
			e^W_r(y)&=W_p\big[q_r(y)+a\log|y|\big]+q_r(y)^2\int_0^1(1-t)W_{pp}\big(p+tq_r(y)\big)\,dt,
			\\
			e^U_r(y)&=\sgn(y)\big[a(r|y|)U(Q(r|y|))-aU\big],
			\\
			e^Z_r(y)&=Z_{\mathrm{e}}(r|y|)-Z_{\mathrm{e}}(r)+\sgn(y)Z_{\mathrm{o}}(r|y|),
		\end{aligned}
	\end{equation}
	and where we have denoted $q_r(y)=Q(r|y|)-p$. Lemma \ref{lem:scale} gives that
	\begin{equation*}
		|q_r(y)|\leq C\lambda|\log|y||
		\qquad\text{and}\qquad
		|q_r(y)+a\log|y||\leq C\lambda^2|\log|y||^2.
	\end{equation*}
	For $U$, we use \eqref{eq:far-slow-increments}, and, for $Z$, we use Lemma \ref{lem:Z-increments}. Hence, it holds that
	\begin{equation}\label{eq:local-error-values}
		|e^j_r(y)|\leq C\lambda^2\ell(y)^2,\qquad y\in M_r.
	\end{equation}
	Now, let $J_1$ be a fixed compact interval of one sign away from zero, and decrease $r_*$ so that $J_1\subset M_r$. We claim that
	\begin{equation}\label{eq:local-error-holder}
		\norm{f^j_r}_{C^\beta(J_1)}\leq C\lambda,\qquad \norm{e^j_r}_{C^\beta(J_1)}\leq C\lambda^2.
	\end{equation} 
	For $f^j_r$, this is clear. For the source $W$, we differentiate the exact remainder to find, by Lemma \ref{lem:scale}, that
	\begin{equation*}
		\begin{aligned}
			y\partial_ye^W_r(y)&=-a(r|y|)W_p(Q(r|y|))+aW_p
			\\
			&=-\big[a(r|y|)-a\big]W_p(Q(r|y|))-a\big[W_p(Q(r|y|))-W_p\big]=O(\lambda^2),\qquad y\in J_1.
		\end{aligned}
	\end{equation*}
	It is to be emphasized that this uses $W_{pp}$, but no higher derivative. For the source $U$, we have that
	\begin{equation*}
		y\partial_ye^U_r(y)=\sgn(y)\,\widehat{\partial}_s\big[aU(Q)\big](r|y|)=O(\lambda^2),\qquad y\in J_1.
	\end{equation*}
	For the source $Z$, we use \eqref{eq:Z-rescaled-increments}. This completes the justification of \eqref{eq:local-error-holder}. Since $Q$ is fixed, all leading densities and errors are linear in their source profiles. Therefore, their input differences obey \eqref{eq:local-error-values}--\eqref{eq:local-error-holder} with an additional factor $\norm{X_1-X_2}_{\mathcal{Y}_Q}$.

	Next, we claim that the full tangent and its averaged chords satisfy
	\begin{equation}\label{eq:local-chord-freezing}
		\begin{aligned}
			|P_r(y)-W|+|Y_r(y)/y-W|&\leq C\lambda\ell(y),\qquad y\in M_r,
			\\
			\norm{P_r-W}_{C^\beta(J_1)}+\norm{Y_r-(\cdot)W}_{C^1(J_1)}&\leq C\lambda,
		\end{aligned}
	\end{equation}
	and that the same bounds hold for input differences with the factor $\norm{X_1-X_2}_{\mathcal{Y}_Q}$. Indeed, we have that
	\begin{equation*}
		P_r-W=f^W_r+e^W_r+f^U_r+e^U_r+Z_{\mathrm{e}}(r)+e^Z_r,
	\end{equation*}
	and $\lambda\ell(y)\leq1$ on $M_r$. As for the chords, we write that
	\begin{equation*}
		\frac{Y_r(y)}y=\int_0^1P_r(ty)\,dt.
	\end{equation*}
	For $0<t\leq1$, the bound $|w_X(s)-W(Q(s))|\leq C\lambda(s)$, which is valid for $s\leq\delta/2$ by \eqref{eq:inner} and \eqref{eq:Z-pointwise}, and Lemma \ref{lem:scale} give that
	\begin{equation*}
		|P_r(ty)-W|\leq C\lambda(\ell(y)+|\log t|).
	\end{equation*}
	Integrating in $t$ proves the bound on the chords, while the $C^1$ bound follows from the identity $(Y_r-yW)'=P_r-W$.

	\paragraph{\bf Comparison with the flat kernel.}
	Replacing the chords by their linearization $Y_r(y)\approx yW$ in \eqref{eq:Hr}, and the densities by their leading parts, leads to
	\begin{equation}\label{eq:flat}
		\mathsf{H}_0(\xi,y)=\K(W)\left(\frac1{\xi-y}+\frac{\mathbf{1}_{\{|y|>|\xi|\}}}y\right),\qquad n^j_0(\xi,y)=\operatorname{Im}\Big(P_r(\xi)\,\overline{f^j_r(y)-f^j_r(\xi)}\Big).
	\end{equation}
	By homogeneity, we have that
	\begin{equation*}
		\mathsf{H}_0(\xi,y)=\K(W(\xi-y))-\mathbf{1}_{\{|y|>|\xi|\}}\K(-yW).
	\end{equation*}
	Observe that the frozen constants in \eqref{eq:local-source-expansions} cancel out from the source increments. Thus, it holds that
	\begin{equation}\label{eq:N-n0}
		\mathcal{N}^j_r-n^j_0=\operatorname{Im}\Big(P_r(\xi)\,\overline{e^j_r(y)-e^j_r(\xi)}\Big)\qquad\text{on }J_\epsilon\times M_r,
	\end{equation}
	and, by \eqref{eq:local-error-values}--\eqref{eq:local-chord-freezing} with $J_1=J_\epsilon$, that
	\begin{equation}\label{eq:n0-bounds}
		\norm{n^j_0(\cdot,y)}_{C^\beta(J_\epsilon)}\leq C\lambda\ell(y),\qquad \norm{\mathcal{N}^j_r(\cdot,y)-n^j_0(\cdot,y)}_{C^\beta(J_\epsilon)}\leq C\lambda^2\ell(y)^2,\qquad y\in M_r.
	\end{equation}
	The first bound above actually holds for every $y\in\R\setminus\{0\}$. Moreover, input differences satisfy the same bounds times $\norm{X_1-X_2}_{\mathcal{Y}_Q}$.

	We now set
	\begin{equation*}
		\mathcal{R}^j_{r,X}(\xi):=\int_{D_r}\mathsf{H}_r(\xi,y)\mathcal{N}^j_r(\xi,y)\,dy-\int_\R\mathsf{H}_0(\xi,y)n^j_0(\xi,y)\,dy,
	\end{equation*}
	and we prove, for all three sources simultaneously, that
	\begin{equation}\label{eq:local-comparison-bound}
		\norm{\mathcal{R}^j_{r,X}}_{C^\beta(J_\epsilon)}\leq C\lambda^2,\qquad \norm{\delta_X\mathcal{R}^j_r}_{C^\beta(J_\epsilon)}\leq C\lambda^2\norm{X_1-X_2}_{\mathcal{Y}_Q}.
	\end{equation}
	First, notice that the flat integral converges absolutely. Indeed, $\mathsf{H}_0 n^j_0$ is bounded near $y=\xi$, because $n^j_0$ vanishes there, it is of order $O(\ell(y))$ near $y=0$, and
	\begin{equation*}
		\mathsf{H}_0=\K(W)\,\frac{\xi}{y(\xi-y)}=O(|y|^{-2})
	\end{equation*}
	at infinity. We write $\mathcal{R}^j_{r,X}$ as the sum of a moderate part, which is an integral over $M_r$, and of two tails. In the moderate part, we use the direct and the basepoint differences
	\begin{equation*}
		\mathcal{D}^j_r=\K\big(Y_r(\xi)-Y_r(y)\big)\mathcal{N}^j_r-\K\big(W(\xi-y)\big)n^j_0,\qquad \mathcal{B}^j_r=\K\big(-Y_r(y)\big)\mathcal{N}^j_r-\K(-yW)\,n^j_0,
	\end{equation*}
	so that
	\begin{equation*}
		\mathsf{H}_r\mathcal{N}^j_r-\mathsf{H}_0 n^j_0=\mathcal{D}^j_r-\mathbf{1}_{\{|y|>|\xi|\}}\mathcal{B}^j_r.
	\end{equation*}

	\emph{(a) The direct pole.} Let $h=1/(4e)$, choose an even function $\rho\in C^\infty_c(-h,h)$ which is equal to one on $[-h/2,h/2]$, and set $J_{1,\epsilon}=\epsilon[1/(2e),2]$. For $\xi\in J_\epsilon$, the support of $\rho(\xi-\cdot)$ lies in $J_{1,\epsilon}$, and we decrease $r_*$ so that $J_{1,\epsilon}\subset M_r$. We further set
	\begin{equation*}
		\begin{gathered}
			m_r(\xi,y)=\int_0^1P_r\big(y+t(\xi-y)\big)\,dt,
			\\
			A_r(\xi,y)[z]=\K\big(m_r(\xi,y)\big)\operatorname{Im}\big(P_r(\xi)\overline z\big),\qquad A_r^0(\xi,y)[z]=\K(W)\operatorname{Im}\big(P_r(\xi)\overline z\big).
		\end{gathered}
	\end{equation*}
	Since $Y_r(\xi)-Y_r(y)=(\xi-y)m_r(\xi,y)$ and since, on $J_{1,\epsilon}$, the density $P^j_r$ is equal to a constant plus $f^j_r+e^j_r$, the localized direct difference is exactly given by
	\begin{equation}\label{eq:local-Cauchy-comparison}
		\int_\R\rho(\xi-y)\mathcal{D}^j_r(\xi,y)\,dy=T_{A_r}\big(f^j_r+e^j_r\big)(\xi)-T_{A^0_r}f^j_r(\xi)=T_{A_r-A^0_r}f^j_r(\xi)+T_{A_r}e^j_r(\xi),
	\end{equation}
	with the notation of Lemma \ref{lem:local-Cauchy}. For the source $U$, the leading density $f^U_r$ is constant on $J_{1,\epsilon}$, so that its increment in this formula vanishes, while $f^Z_r=0$ for the source $Z$.

	The averages $m_r$ and $W$ lie in the disk $\{|z-1|<\frac13\}$, on which $\K$ is smooth. Moreover, averaging \eqref{eq:local-chord-freezing} gives that $\norm{m_r-W}_{C^\beta(J_{1,\epsilon}^2)}\leq C\lambda$, whence
	\begin{equation*}
		\begin{aligned}
			\norm{A_r}_{C^\beta}&\leq C,&\qquad \norm{A_r-A^0_r}_{C^\beta}&\leq C\lambda,
			\\
			\norm{\delta_XA_r}_{C^\beta}&\leq C\norm{X_1-X_2}_{\mathcal{Y}_Q},&\qquad \norm{\delta_X(A_r-A^0_r)}_{C^\beta}&\leq C\lambda\norm{X_1-X_2}_{\mathcal{Y}_Q}.
		\end{aligned}
	\end{equation*}
	The gain in the last estimate follows from the segment formula. More precisely, along the affine input path $X_s$, one has that
	\begin{equation*}
		\partial_s\big[\K(m_{r,s})-\K(W_s)\big]=D\K(m_{r,s})\big[\delta_X(m_r-W)\big]+\big[D\K(m_{r,s})-D\K(W_s)\big][\delta_XW],
	\end{equation*}
	and both terms carry one factor $\lambda$ and one factor $\norm{X_1-X_2}_{\mathcal{Y}_Q}$, also in the joint H\"older norm. Therefore, applying Lemma \ref{lem:local-Cauchy} with the pairs $(A_r-A^0_r,f^j_r)$ and $(A_r,e^j_r)$ bounds \eqref{eq:local-Cauchy-comparison} by $C\lambda^2$ in $C^\beta(J_\epsilon)$. As for differences, the four applications in
	\begin{equation*}
		\delta_X\big(T_{A_r-A^0_r}f^j_r+T_{A_r}e^j_r\big)=T_{\delta_X(A_r-A^0_r)}f^j_{r,1}+T_{A_{r,2}-A^0_{r,2}}\delta_Xf^j_r+T_{\delta_XA_r}e^j_{r,1}+T_{A_{r,2}}\delta_Xe^j_r
	\end{equation*}
	have norms of order $O(\lambda^2\norm{X_1-X_2}_{\mathcal{Y}_Q})$.

	\emph{(b) Small and large moderate labels.} We fix a small number $\kappa\in(0,\frac1{4e})$, which only depends on the geometric bounds, and we decrease $r_*$ so that
	\begin{equation*}
		\sqrt r<\kappa<\kappa^{-1}<r^{-1/2}.
	\end{equation*}
	For $y\in M_r$ with $|y|<\kappa$ or $|y|>\kappa^{-1}$, the cutoff $\rho(\xi-y)$ vanishes and the indicator is constant in $\xi\in J_\epsilon$. We then use the decomposition
	\begin{equation}\label{eq:local-product-comparison}
		\mathsf{H}_r\mathcal{N}^j_r-\mathsf{H}_0 n^j_0=(\mathsf{H}_r-\mathsf{H}_0)n^j_0+\mathsf{H}_r\big(\mathcal{N}^j_r-n^j_0\big).
	\end{equation}
	For $|y|<\kappa$, the indicator vanishes and $|\xi-y|\geq1/e-\kappa$. Hence, the chords $Y_r(\xi)-Y_r(y)$ and $W(\xi-y)$, as well as the segment joining them, stay at a distance at least $c>0$ from the origin. Their difference is
	\begin{equation*}
		(Y_r(\xi)-\xi W)-(Y_r(y)-yW)=O(\lambda),
	\end{equation*}
	with a $\xi$-derivative $P_r(\xi)-W=O(\lambda)$ in $C^\beta$, by \eqref{eq:local-chord-freezing} and the bound $|y|\ell(y)\leq C$. Consequently, we obtain that
	\begin{equation*}
		\norm{\mathsf{H}_r(\cdot,y)}_{C^\beta(J_\epsilon)}\leq C,\qquad \norm{(\mathsf{H}_r-\mathsf{H}_0)(\cdot,y)}_{C^\beta(J_\epsilon)}\leq C\lambda.
	\end{equation*}
	For $|y|>\kappa^{-1}$, we retain the combined kernel. More precisely, introducing
	\begin{equation*}
		\Psi_y(m,v)=\K(-ym+v)-\K(-ym)=\int_0^1D\K(-ym+tv)[v]\,dt,
	\end{equation*}
	we have that
	\begin{equation*}
		\mathsf{H}_r(\xi,y)=\Psi_y(Y_r(y)/y,Y_r(\xi))
		\qquad\text{and}\qquad
		\mathsf{H}_0(\xi,y)=\Psi_y(W,\xi W).
	\end{equation*}
	Both $m=Y_r(y)/y$ and $W$ lie in the disk $\{|z-1|<\frac13\}$, and $|v|\leq2$. For small values of $\kappa$, all arguments of $\K$ along the interpolation segments have modulus at least $c|y|$. Observe that differentiating in $v$ costs no power of $|y|$, whereas differentiating in $m$ supplies a factor $y$ and one more inverse power from the kernel. Hence, $\Psi_y$ and its derivatives through order two in $(m,v)$ are bounded by $C|y|^{-2}$ on these segments. Thus, freezing $m$ and $v$ at $W$ and $\xi W$, respectively, and using \eqref{eq:local-chord-freezing}, yields that
	\begin{equation*}
		\norm{\mathsf{H}_r(\cdot,y)}_{C^\beta(J_\epsilon)}\leq C|y|^{-2},\qquad \norm{(\mathsf{H}_r-\mathsf{H}_0)(\cdot,y)}_{C^\beta(J_\epsilon)}\leq C\lambda\ell(y)|y|^{-2}.
	\end{equation*}
	All in all, by \eqref{eq:n0-bounds}, the error \eqref{eq:local-product-comparison} has the majorants
	\begin{equation}\label{eq:local-error-majorants}
		\begin{cases}
			C\lambda^2\ell(y)^2, & \sqrt r\leq|y|<\kappa,
			\\
			C\lambda^2\ell(y)^2|y|^{-2}, & \kappa^{-1}<|y|\leq r^{-1/2},
		\end{cases}
	\end{equation}
	in $C^\beta(J_\epsilon)$, which are integrable at zero and at infinity.

	\emph{(c) Middle labels.} On the region $\kappa\leq|y|\leq\kappa^{-1}$, we write that
	\begin{equation*}
		\mathsf{H}_r\mathcal{N}^j_r-\mathsf{H}_0 n^j_0=\rho(\xi-y)\mathcal{D}^j_r+\big(1-\rho(\xi-y)\big)\mathcal{D}^j_r-\mathbf{1}_{\{|y|>|\xi|\}}\mathcal{B}^j_r.
	\end{equation*}
	The first term in the right-hand side above was treated in (a). In the second term, the direct chords are separated from zero, so that, as in (b), the expression
	\begin{equation*}
		\begin{aligned}
			\big(1-\rho(\xi-y)\big)\mathcal{D}^j_r=\big(1-\rho(\xi-y)\big)\Big(&\big[\K(Y_r(\xi)-Y_r(y))-\K(W(\xi-y))\big]n^j_0
			\\
			&+\K\big(Y_r(\xi)-Y_r(y)\big)\big(\mathcal{N}^j_r-n^j_0\big)\Big)
		\end{aligned}
	\end{equation*}
	has a $C^\beta(J_\epsilon)$ norm of order $O(\lambda^2)$, uniformly in $y$. As for the basepoint term, we write that
	\begin{equation*}
		\mathcal{B}^j_r=\K\big(-Y_r(y)\big)\big(\mathcal{N}^j_r-n^j_0\big)+\big[\K(-Y_r(y))-\K(-yW)\big]n^j_0.
	\end{equation*}
	Then, since $|Y_r(y)|\geq c_0\kappa$ and $|Y_r(y)-yW|\leq C\lambda$, we have that
	\begin{equation*}
		\norm{\mathcal{B}^j_r(\cdot,y)}_{C^\beta(J_\epsilon)}\leq C\lambda^2.
	\end{equation*}
	It is to be emphasized that the indicator moves with $\xi$. More precisely, for two evaluation points $\xi,\xi'\in J_\epsilon$, the sets $\{|y|>|\xi|\}$ and $\{|y|>|\xi'|\}$ differ on a set $S_{\xi,\xi'}$ of measure at most $2|\xi-\xi'|$. Thus, integrating the H\"older difference of $\mathcal{B}^j_r$ on the common domain and its value bound on $S_{\xi,\xi'}$ gives that
	\begin{equation*}
		\Big|\int\big[\mathbf{1}_{\{|y|>|\xi|\}}\mathcal{B}^j_r(\xi,y)-\mathbf{1}_{\{|y|>|\xi'|\}}\mathcal{B}^j_r(\xi',y)\big]dy\Big|\leq C\lambda^2|\xi-\xi'|^\beta+C\lambda^2|\xi-\xi'|\leq C\lambda^2|\xi-\xi'|^\beta.
	\end{equation*}
	This handles the moving cutoff without imposing a pointwise H\"older bound on the indicator.

	For input differences in (b) and (c), we change one factor at a time by writing that
	\begin{equation*}
		\begin{aligned}
			\delta_X\big(\mathsf{H}_r\mathcal{N}^j_r-\mathsf{H}_0 n^j_0\big)={}&\delta_X(\mathsf{H}_r-\mathsf{H}_0)\,n^j_{0,1}+(\mathsf H_{r,2}-\mathsf H_{0,2})\,\delta_Xn^j_0
			\\
			&+(\delta_X\mathsf{H}_r)\big(\mathcal{N}^j_{r,1}-n^j_{0,1}\big)+\mathsf H_{r,2}\,\delta_X\big(\mathcal{N}^j_r-n^j_0\big).
		\end{aligned}
	\end{equation*}
	The kernels and chords are either linear in $X$ or smooth functions of linear quantities along the affine segment. Therefore, every term above has the majorant \eqref{eq:local-error-majorants} times $\norm{X_1-X_2}_{\mathcal{Y}_Q}$, and the middle-label argument is unchanged. Combining this with (a), we have shown that
	\begin{equation*}
		\Big\|\int_{M_r}\big(\mathsf{H}_r\mathcal{N}^j_r-\mathsf{H}_0 n^j_0\big)\,dy\Big\|_{C^\beta(J_\epsilon)}\leq C\lambda^2,
	\end{equation*}
	as well as the corresponding difference bound with the factor $\norm{X_1-X_2}_{\mathcal{Y}_Q}$.

	\emph{(d) Tails.} For the nonmoderate part, we keep the exact sources. For $|y|<\sqrt r$, the indicator vanishes, the direct chord is separated from zero, and $\mathcal{N}^j_r(\cdot,y)$ is bounded in $C^\beta(J_\epsilon)$, because the densities $w^j_X$ are bounded. For $r^{-1/2}<|y|\leq\pi/r$, the combined kernel is $\Psi_y(Y_r(y)/y,Y_r(\xi))$, with $|Y_r(y)/y|\geq c_0$, whence it is of order $O(|y|^{-2})$ in $C^\beta(J_\epsilon)$. Thus, it holds that
	\begin{equation*}
		\Big\|\int_{D_r\setminus M_r}\mathsf{H}_r\mathcal{N}^j_r\,dy\Big\|_{C^\beta(J_\epsilon)}\leq C\left(\int_0^{\sqrt r}dy+\int_{r^{-1/2}}^\infty y^{-2}\,dy\right)\leq C\sqrt r.
	\end{equation*}
	As for the flat tails, we have that $\norm{n^j_0(\cdot,y)}_{C^\beta}\leq C\lambda\ell(y)$, so that
	\begin{equation*}
		\Big\|\int_{\R\setminus M_r}\mathsf{H}_0 n^j_0\,dy\Big\|_{C^\beta(J_\epsilon)}\leq C\lambda\left(\int_0^{\sqrt r}\ell(y)\,dy+\int_{r^{-1/2}}^\infty\frac{\ell(y)}{y^2}\,dy\right)\leq C\lambda\sqrt r\big(1+\log(1/r)\big)\leq C\sqrt r.
	\end{equation*}
	Both difference bounds retain a factor $\norm{X_1-X_2}_{\mathcal{Y}_Q}$, by the uniform chord bounds along the input segment. Since $\sqrt r\leq C\lambda(r)^2$, these estimates complete the proof of \eqref{eq:local-comparison-bound}.

	\paragraph{\bf Flat moments and the forcing.}
	We set
	\begin{equation*}
		L_\epsilon(t)=\frac1{\epsilon-t}+\frac{\mathbf{1}_{\{|t|>1\}}}t,
	\end{equation*}
	and we claim that the following scalar identities hold true:
	\begin{equation}\label{eq:moments}
		\int_\R L_\epsilon(t)\big(-\log|t|\big)\,dt=\epsilon\frac{\pi^2}2,\qquad \int_\R L_\epsilon(t)\big(\sgn t-\epsilon\big)\,dt=0.
	\end{equation}
	Indeed, for $\epsilon=1$, pairing $t$ with $-t$ cancels the terms $\mathbf{1}_{\{|t|>1\}}/t$, and the substitution $t\mapsto1/t$ on $(1,\infty)$ gives that
	\begin{equation*}
		\int_\R L_1(t)\big(-\log|t|\big)\,dt=-2\int_0^\infty\frac{\log t}{1-t^2}\,dt=4\int_0^1\frac{-\log t}{1-t^2}\,dt=4\sum_{k=0}^\infty\frac1{(2k+1)^2}=\frac{\pi^2}2.
	\end{equation*}
	The second moment only involves the values $t<0$, and we find that
	\begin{equation*}
		\int_\R L_1(t)\big(\sgn t-1\big)\,dt=-2\int_0^\infty\left(\frac1{1+t}-\frac{\mathbf{1}_{\{t>1\}}}t\right)dt=-2\lim_{A\to\infty}\log\frac{1+A}A=0.
	\end{equation*}
	Since $L_{-1}(t)=-L_1(-t)$, the case $\epsilon=-1$ follows by reflection, which establishes \eqref{eq:moments}.

	Now, we substitute $y=|\xi|t$, so that
	\begin{equation*}
		\mathsf{H}_0(\xi,y)\,dy=\K(W)L_\epsilon(t)\,dt,\qquad \xi\in J_\epsilon.
	\end{equation*}
	Then, since
	\begin{equation*}
		f^W_r(y)-f^W_r(\xi)=-aW_p\log|t|
		\qquad\text{and}\qquad
		f^U_r(y)-f^U_r(\xi)=aU(\sgn t-\epsilon),
	\end{equation*}
	the identities \eqref{eq:moments} yield that
	\begin{equation}\label{eq:flat-moments}
		\int_\R\mathsf{H}_0(\xi,y)n^j_0(\xi,y)\,dy=
		\begin{cases}
			\epsilon\,a\,\dfrac{\pi^2}2\K(W)\operatorname{Im}\big(P_r(\xi)\overline{W_p}\big), & j=W,
			\\[2mm]
			0, & j=U,Z.
		\end{cases}
	\end{equation}
	For the sources $U$ and $Z$, we have that $\mathcal{E}^j_X(r\xi)=\mathcal{R}^j_{r,X}(\xi)$, so that \eqref{eq:local-comparison-bound} is already the desired two-weight estimate. For the source $W$, it follows from \eqref{eq:KBS-complex} and \eqref{eq:Vdirect-A} that
	\begin{equation*}
		\frac{\pi^2}2\K(W)\operatorname{Im}\big(W\overline{W_p}\big)=\frac{i\pi}{4\overline W}\operatorname{Im}\big(W\overline{W_p}\big)=\mathfrak{A}(W)(p).
	\end{equation*}
	Therefore, since $b(r\xi)=\epsilon a(r|\xi|)$, we obtain the exact cancellation
	\begin{equation}\label{eq:EW-cancel}
		\begin{aligned}
			\mathcal{E}^W_X(r\xi)={}&\mathcal{R}^W_{r,X}(\xi)+\epsilon a\frac{\pi^2}2\K(W)\operatorname{Im}\big((P_r(\xi)-W)\overline{W_p}\big)
			\\
			&+\epsilon\big[a(r)\mathfrak{A}(W)(Q(r))-a(r|\xi|)\mathfrak{A}(W)(Q(r|\xi|))\big].
		\end{aligned}
	\end{equation}
	The middle term in the right-hand side above has a norm bounded by $C\lambda^2$ in $C^\beta(J_\epsilon)$, by \eqref{eq:local-chord-freezing} and the bound $|a|\leq C\lambda$, and its input difference is of order $O(\lambda^2\norm{X_1-X_2}_{\mathcal{Y}_Q})$. As for the last term, \eqref{eq:map-A-Lipschitz} and the identity
	\begin{equation*}
		\widehat{\partial}_s\big[a(s)\mathfrak{A}(W)(Q(s))\big]=\widehat{\partial}_s a(s)\,\mathfrak{A}(W)(Q(s))-a(s)^2\big(\mathfrak{A}(W)\big)_p(Q(s))
	\end{equation*}
	show that its logarithmic radial derivative has size $C\lambda(s)^2$, while its input difference has size $C\lambda(s)^2\norm{X_1-X_2}_{\mathcal{Y}_Q}$. Integrating between $r$ and $r|\xi|$, followed by a differentiation in $\xi$, gives the same bounds in $C^\beta(J_\epsilon)$, because $|\xi|\in[1/e,1]$. Together with \eqref{eq:local-comparison-bound}, this proves that
	\begin{equation}\label{eq:local-rescaled-two-weight}
\norm{\mathcal{E}^j_X(r\,\cdot)}_{C^\beta(J_\epsilon)}\leq C\lambda(r)^2,\qquad \norm{(\delta_X\mathcal{E}^j)(r\,\cdot)}_{C^\beta(J_\epsilon)}\leq C\lambda(r)^2\norm{X_1-X_2}_{\mathcal{Y}_Q},
	\end{equation}
	for all three sources at fine scales.

	\paragraph{\bf Conclusion of the proof.}
	By rescaling the left-hand side of the estimate \eqref{eq:local-rescaled-two-weight},  we deduce that 
    \begin{equation*}
  \norm { \mathcal{E}^j_X}_{L^\infty(A_{r,\pm})} +r^\beta[\mathcal{E}^j_X]_{C^\beta(A_{r,\pm})}\leq C \lambda^{2}(r)
    \end{equation*}
    and 
     \begin{equation*}
  \norm { \delta_X\mathcal{E}^j}_{L^\infty(A_{r,\pm})} +r^\beta[\delta_X\mathcal{E}^j]_{C^\beta(A_{r,\pm})}\leq C \lambda^{2}(r) \norm{X_1-X_2}_{\mathcal{Y}_Q},
    \end{equation*}
    for all $0<r\leq r_*$, whereas the analysis of coarse scales gives the same bound for $r_*\leq r\leq\delta$. This establishes \eqref{eq:map-local-bounds}, thereby completing the proof of the lemma.
\end{proof}

\section{Construction of the solution}
\label{sec:mapping}
The aim of this section is to construct a solution to the coupled
system
\[
 \partial_t X=\mathcal F(X),\qquad X=(W,U,Z),
\]
on any prescribed finite time interval $[0,T]$, provided that
the initial perturbation of the unit disk is sufficiently small
depending on $T$.
The main difficulty is to show that the decomposition of the
material tangent vector is preserved by the evolution, with
the remainder retaining the prescribed decay and regularity
near the marked point.
To this end, we combine the far-field and local interaction
estimates established in the preceding sections to prove that
$\mathcal F$ is locally Lipschitz in $\mathcal X_Q$ near $X_d$
and preserves the closure constraint.
We then pass to a rotating frame in which the disk becomes
an equilibrium and complete the construction by a fixed-point
argument.

\subsection{ \texorpdfstring{$\mathcal{F}:\mathcal X_Q\to \mathcal X_Q$}{F} is well-defined and Lipschitz}
We combine the coefficient and local-interaction estimates to control the coupled vector field.
After checking closure, we apply the contraction argument on a prescribed finite time interval. The following proposition gathers all the estimates established in Sections \ref{sec:decomposition} and \ref{sec:local-interactions}.

\begin{proposition}\label{prop:Vdirect-map}
The map $\mathcal{F}=(F_W,F_U,F_Z)$ is well defined on the geometric ball $\overline B_\rho(X_d)$, takes values in $\mathcal{X}_Q$, and is Lipschitz there. More precisely, for any $X,X_1,X_2\in\overline B_\rho(X_d)$, one has that
\begin{equation}\label{eq:F-bounds}
 \begin{aligned}
 \norm{F_W(X)}_{C^2(I)}+\norm{F_U(X)}_{C^1(I)}             +\norm{F_Z(X)}_{\mathcal Z}&\leqslant C,\\
 \norm{\mathcal F(X_1)-\mathcal F(X_2)}_{\mathcal Y_Q}
                    &\leqslant C\norm{X_1-X_2}_{\mathcal Y_Q}.
 \end{aligned}
\end{equation}
\end{proposition}
\begin{proof}
We successively treat the profile components, the remainder component and the closure constraint. Recall that all the local errors used here have already been estimated in Lemma \ref{lem:map-local}.

\paragraph{\bf The profile functionals $F_W$ and $F_U$.} We estimate the two profile components in their respective regularity spaces, where
product estimates and the coefficient bounds give their Lipschitz dependence on $X$.
 Combining the definitions \eqref{eq:Vdirect-FW} and \eqref{eq:Vdirect-FU} with the complex representation \eqref{eq:direct-B-profile} of $\mathcal B_X$ gives 
\begin{equation}\label{eq:FW-explicit}
		F_W(X)=\frac i4W+\kappa_X\overline W
	\end{equation}
	and
	\begin{equation}\label{eq:map-FU}
		F_U(X)=\frac i4U+\kappa_X\overline U+\mathfrak{A}(W).
	\end{equation}
Then, the product inequality in $C^2(I)$ and Lemma \ref{lem:map-coefficients} lead to the bounds
	\begin{equation}\label{eq:FW-bounds}
		\norm{F_W(X)}_{C^2(I)}\leq C,\qquad \norm{F_W(X_1)-F_W(X_2)}_{C^2(I)}\leq C\norm{X_1-X_2}_{\mathcal{Y}_Q}.
	\end{equation}
	By \eqref{eq:map-A-Lipschitz}, the forcing $\mathfrak{A}(W)$ is bounded and Lipschitz from $C^2(I)$ to $C^1(I)$. Thus, since $U\in C^1(I)$, the product inequality in $C^1(I)$ yields that
	\begin{equation}\label{eq:FU-bounds}
		\norm{F_U(X)}_{C^1(I)}\leq C,\qquad \norm{F_U(X_1)-F_U(X_2)}_{C^1(I)}\leq C\norm{X_1-X_2}_{\mathcal{Y}_Q}.
	\end{equation}

\paragraph{\bf The remainder away from the mark.}
	Let us consider the compact set
	\begin{equation*}
		\Sigma_*=\{\theta\in\T:|\theta|\geq\delta/(2e)\},
	\end{equation*}
	on which  we use the definition \eqref{eq:Vdirect-FZ} of the $Z$-component of the remainder. The regular-arc estimate \eqref{eq:map-regular} bounds $\V(w_X)$ in $C^\beta(\Sigma_*)$. On the set $\Sigma_*\cap\{|\theta|\leq\delta\}$, the functions $\chi$, $b$ and $Q(|\theta|)$ are Lipschitz, while $F_W(X)$ and $F_U(X)$ belong to $C^1(I)$ by \eqref{eq:FW-bounds} and \eqref{eq:FU-bounds}. Moreover, the cutoff profile terms vanish for $|\theta|\geq\delta$. Hence, we obtain that
	\begin{equation*}
		\norm{F_Z(X)}_{C^\beta(\Sigma_*)}\leq C,\qquad \norm{F_Z(X_1)-F_Z(X_2)}_{C^\beta(\Sigma_*)}\leq C\norm{X_1-X_2}_{\mathcal{Y}_Q}.
	\end{equation*}
	This controls the exterior norm in \eqref{eq:Zspace}, since $E_\delta\subset\Sigma_*$. Furthermore, for $\delta/2<r\leq\delta$, the annuli $A_{r,\pm}$ lie in $\Sigma_*$ and $\lambda(r)\geq\lambda(\delta/2)>0$, so that the corresponding terms of \eqref{eq:Zspace} are controlled as well.

\paragraph{\bf The remainder near the mark: size and oscillation of the factors.}
	Let $0<r\leq\delta/2$, so that $\chi=1$ on $A_{r,\pm}$. Near the mark, it is more convenient to consider the reformulation of the $Z$-remainder given by \eqref{eq:FZ-inner}; see also the corresponding parity decomposition  \eqref{eq:FZ-parity}. In particular, notice that each parity component of $F_Z(X)$ is a sum of products of radial operator-valued coefficients with vector-valued factors. We now record the size and the rescaled oscillation of every factor.

	 \emph{The far-field operator and the profiles along $Q$.} By \eqref{eq:annular-derivative} and \eqref{eq:Q}, we have that
		\begin{equation*}
r^\beta[Q(|\cdot|)]_{C^\beta(A_{r})} \leq e\sup_{A_r}|\widehat{\partial}_r Q|\leq C\lambda(r).
		\end{equation*}
		Hence, \eqref{eq:direct-B-final}, \eqref{eq:direct-B-profile-derivative} and \eqref{eq:correction-norm} give that
		\begin{equation}\label{eq:far-annular-coefficient}
			\begin{aligned}
			    \|B_{\far,X}\|_{L^\infty (A_{r,\pm})} &\leq C \\  r^\beta[B_{\far,X}]_{C^\beta(A_{r,\pm})}&\leq\norm{\partial_p\mathcal{B}_X}_{L^\infty(I)}r^\beta[Q(|\cdot|)]_{C^\beta(A_{r,\pm})}
                \\
                &\quad +r^\beta [\mathcal{C}_{\far,X}]_{C^\beta(A_{r,\pm })}\leq C\lambda(r).
			\end{aligned}
		\end{equation}
         In the same way, one has that
		\begin{equation*}
		   \|W(Q)\|_{L^\infty(A_{r})}+\|U(Q)\|_{L^\infty(A_{r})}\leq C
           \end{equation*}
           and
           \begin{equation*}  
			r^{\beta}\left([W(Q)]_{C^\beta(A_{r})}+[U(Q)]_{C^\beta(A_{r})} \right)\leq C\lambda(r).
		\end{equation*}
        
		  \emph{The coefficient $a$ and the correction.} By \eqref{eq:Q}, it holds that
		\begin{equation*}
			\|a\|_{L^\infty(A_{r})}\leq C\lambda(r)
			\qquad\text{and}\qquad
			r^{\beta}[a]_{C^\beta(A_{r})}\leq e\sup_{A_r}|\widehat{\partial}_r a|\leq C\lambda^2(r),
		\end{equation*}
		whereas \eqref{eq:correction-norm} gives that
		\begin{equation*}
			\|\mathcal{C}_{\far,X}\|_{L^\infty(A_{r,\pm})}\leq C\lambda(r)
			\qquad\text{and}\qquad
			r^{\beta}[\mathcal{C}_{\far,X}]_{C^{\beta}(A_{r,\pm})}\leq C\lambda^2(r).
		\end{equation*} 
        
		  \emph{The remainder and the local errors.} By \eqref{eq:Z-pointwise}, we have that
		\begin{equation*}
\|Z_{\mathrm{e}}\|_{L^\infty(A_{r})}\leq\lambda(r)\norm{Z}_{\mathcal{Z}}
			\end{equation*} 
            and
			\begin{equation*}			    
			r^{\beta}\left( [Z_{\mathrm{e}}]_{C^\beta(A_{r})}+[Z_{\mathrm{o}}]_{C^\beta(A_{r})} \right) + \|Z_{\mathrm{o}}\|_{L^\infty (A_{r})} \leq\lambda^2(r)\norm{Z}_{\mathcal{Z}}.
		\end{equation*}
		Moreover, by Lemma \ref{lem:map-local}, each parity component of $\mathcal{E}_X$ has size and oscillation bounded by
		\begin{equation*}
			2\lambda^2(r)\sum_j\norm{\mathcal{E}^j_X}_{\ann}\leq C\lambda^2(r).
		\end{equation*} 

\paragraph{\bf The remainder near the mark: the products.}
	We first give the details for the even part of the first term in \eqref{eq:FZ-parity}, namely
	\begin{equation*}
		H_X(\theta):=B_{\far,X}(|\theta|)[Z_{\mathrm{e}}(\theta)].
	\end{equation*}
	By the standard product lasw, combined with the bounds on the factors recorded above, it holds that
	\begin{equation*}
		\|H_X\|_{L^\infty (A_r)}\leq\|B_{\far,X}\|_{L^\infty (A_r)}\|Z_{\mathrm{e}}\|_{L^\infty (A_r)}\leq C\lambda(r)\norm{Z}_{\mathcal{Z}}
	\end{equation*}
	and  
	\begin{equation*}
		r^{\beta}[H_X]_{C^\beta(A_r)}\leq\|B_{\far,X}\|_{L^\infty(A_r)}r^{\beta}[Z_{\mathrm{e}}]_{C^\beta(A_r)}+r^\beta [B_{\far,X}]_{C^\beta(A_r)}\|Z_{\mathrm{e}}\|_{L^\infty(A_r)}\leq C\lambda^2(r)\norm{Z}_{\mathcal{Z}}.
	\end{equation*}
	Observe that, in the first summand above, both powers of $\lambda(r)$ come from the oscillation of $Z_{\mathrm{e}}$, whereas, in the second summand, one power comes from the oscillation of $B_{\far,X}$ and the other one comes from the size of $Z_{\mathrm{e}}$. Thus, $H_X$ has the size and oscillation required of an even part in \eqref{eq:Zspace}.

	The other terms are treated in the same way, the weights of each factor being those recorded above. For the even part, we have that
	\begin{equation*}
		\big\|\mathcal{C}_{\far,X}[W(Q)]\big\|_{L^\infty(A_r)}\leq C\lambda(r) 
        \end{equation*}
        and
        \begin{equation*}
            \begin{aligned}
                r^{\beta }\big[\mathcal{C}_{\far,X}[W(Q)]\big]_{C^{\beta}(A_r)} &\leq\|\mathcal{C}_{\far,X}\|_{L^\infty(A_r)} r^{\beta }[W(Q)]_{C^{\beta}(A_r)}
                \\ & \quad + r^{\beta }[\mathcal{C}_{\far,X}]_{C^{\beta}(A_r)}\|W(Q)\|_{L^\infty(A_r)}\leq C\lambda^2(r),
            \end{aligned}
        \end{equation*}
	where the roles of the factors are interchanged with respect to $H_X$. That is, the size comes from $\mathcal{C}_{\far,X}$, while the oscillation comes from either factor. As for the odd part, $Z_{\mathrm{o}}$ already has two weights in size and oscillation, so that
	\begin{equation*}
		\big\|B_{\far,X}[Z_{\mathrm{o}}]\big\|_{L^\infty(A_r)}\leq C\lambda^2(r)\norm{Z}_{\mathcal{Z}}
        \end{equation*}
        and
        \begin{equation*}
        \begin{aligned}
           r^\beta  \big[B_{\far,X}[Z_{\mathrm{o}}]\big]_{C^\beta(A_r)}
            &\leq\|B_{\far,X}\|_{L^\infty(A_r)} r^\beta  [Z_{\mathrm{o}}]_{C^\beta(A_r)}
            \\
            & \quad + r^\beta  [B_{\far,X}]_{C^\beta(A_r)}\|Z_{\mathrm{o}}\|_{L^\infty(A_r)}\leq C\lambda^2(r)\norm{Z}_{\mathcal{Z}},
        \end{aligned}
	\end{equation*}
	where the second summand even gains a further factor $\lambda(r)$. The term $a\,\mathcal{C}_{\far,X}[U(Q)]$ is a product of three factors, two of which, namely $a$ and $\mathcal{C}_{\far,X}$, have size $O(\lambda)$ and oscillation $O(\lambda^2)$, while $U(Q)$ has size $O(1)$ and oscillation $O(\lambda)$. Therefore, applying standard product laws gives that
	\begin{equation*}
		\begin{aligned}
			\big\|a\mathcal{C}_{\far,X}[U(Q)]\big\|_{L^\infty(A_r)}&\leq\|a\|_{{L^\infty(A_r)}}\|\mathcal{C}_{\far,X}\|_{L^\infty(A_r)}\|U(Q)\|_{L^\infty(A_r)}\leq C\lambda^2(r),
			\\
			r^{\beta }\big[a\mathcal{C}_{\far,X}[U(Q)]\big]_{C^\beta(A_r)}
            &\leq r^\beta [a]_{C^\beta(A_r)} \|\mathcal{C}_{\far,X}\|_{L^\infty(A_r)}\|U(Q)\|_{L^\infty(A_r)}\\
            &\quad +\|a\|_ {L^\infty (A_r)}r ^\beta [\mathcal{C}_{\far,X}]_{C^\beta(A_r)} \|U(Q)\|_{L^\infty(A_r)}
            \\
            &\quad + \|a\|_{L^\infty (A_r)} \|\mathcal{C}_{\far,X}\|_ {L^\infty(A_r)}r^\beta [U(Q)]_{C^\beta(A_r)}\leq C\lambda^3(r).
		\end{aligned}
	\end{equation*}
	Finally, the parity components of $\mathcal{E}_X$ are of order $O(\lambda^2)$ in size and oscillation. All in all, combining the four terms of \eqref{eq:FZ-parity}, we obtain, for $0<r\leq\delta/2$, that
	\begin{equation}\label{eq:FZ-inner-bound}
    \begin{aligned}
        \|(F_Z(X))_{\mathrm e}\|_{L^\infty(A_r)} &\leq C\lambda(r) 
        \\
         r^\beta \left(  [(F_Z(X))_{\mathrm e}]_{C^\beta(A_r)}+[(F_Z(X))_{\mathrm o}]_{C^\beta(A_r)} \right)& +\|(F_Z(X))_{\mathrm o}\|_{L^\infty(A_r)}\leq C\lambda^2(r).
    \end{aligned}
         \end{equation}
	Together with the control of the remainder away from the mark, this gives that $\norm{F_Z(X)}_{\mathcal{Z}}\leq C$.

\paragraph{\bf Differences.}
	For two inputs, we expand each product by employing the identity
	\begin{equation}\label{eq:map-annular-product-difference}
		A_1[f_1]-A_2[f_2]=(A_1-A_2)[f_1]+A_2[f_1-f_2].
	\end{equation}
	Since $Q$, $b$ and $\chi$ are fixed, the differences of the profiles and of the parity components of $Z$ satisfy the bounds recorded above with an additional factor $\norm{X_1-X_2}_{\mathcal{Y}_Q}$. Moreover, Lemmas \ref{lem:map-coefficients} and \ref{lem:map-local} give the corresponding bounds for the differences of $B_{\far,X}$, $\mathcal{C}_{\far,X}$ and $\mathcal{E}_X$. Thus, \eqref{eq:FZ-inner-bound} holds for $F_Z(X_1)-F_Z(X_2)$ with an additional factor $\norm{X_1-X_2}_{\mathcal{Y}_Q}$ in the right-hand side. Combined with the estimates on the profile functionals and on the remainder away from the mark, this proves \eqref{eq:F-bounds}.

	\paragraph{\bf Closure.}
	There only remains to verify that $\mathcal{F}(X)\in\mathcal{X}_Q$, that is, that the reconstructed tangent of $\mathcal{F}(X)$ has zero mean. By Lemma \ref{lem-geome-ball}, the curve $\gamma_X$ satisfies the assumptions of Section \ref{subsec:tangent-eq}. Moreover, by the reconstruction identity \eqref{eq:Vdirect-reconstruction}, we have that $w_{\mathcal{F}(X)}=\V(w_X)$, which is bounded on $\T\setminus\{0\}$ by \eqref{eq:reconstruction-bounds}, since $\mathcal{F}(X)\in\mathcal{Y}_Q$. Hence, \eqref{eq:zero-mean-V} applies and gives that
	\begin{equation*}
		\int_\T\Big\{\chi\big[F_W(X)(Q)+bF_U(X)(Q)\big]+F_Z(X)\Big\}\,d\theta=\int_\T\V(w_X)\,d\theta=0.
	\end{equation*}
	This is exactly the linear closure condition defining $\mathcal{F}(X)\in\mathcal{X}_Q$. It is to be emphasized that it does not require $F_Z$ itself to have zero mean. The proof of the proposition is now complete.

     \end{proof}

\subsection{Solution construction on a finite interval}
\label{sec:finite-horizon}

Let $R_\alpha$ denote the counterclockwise rotation through the angle $\alpha$, acting on the values of $W$, $U$ and $Z$, with $p$ and $\theta$ fixed. In complex notation, this reads $R_\alpha X=e^{i\alpha}X$.

In the study of uniformly rotating vortex patches, one seeks a frame in which the patch is stationary as a set (see, for instance, Hassainia, Masmoudi and Wheeler \cite[Section 1.1]{HMW}). For the unit disk, every rotating frame has this property, but only the frame with angular velocity $1/2$ keeps each boundary particle fixed. This distinction is essential in our setting, since we work with a material parametrization. Indeed, the material state of the disk at time $t$ is $R_{t/2}X_d$, which leaves the neighborhood of $X_d$ where the estimates of Proposition \ref{prop:Vdirect-map} hold. Therefore, following Constantin and Titi \cite[p. 180, (1.7)--(1.9)]{CT}, we introduce the rotating frame
\begin{equation*}
	Y(t)=R_{-t/2}X(t).
\end{equation*}
In these coordinates, $X_d$ is an equilibrium, which allows us to control the evolution of the perturbation in a fixed neighborhood of $X_d$ throughout the prescribed time interval.

\begin{proposition}[Existence and stability near the disk]
\label{prop:finite-horizon}
Fix $0<\beta<1$ and $Q$, $b$, $\chi$ as above. There exists $L>0$ such that, for every $T>0$ and every $X_0\in\mathcal{X}_Q$ satisfying
	\begin{equation*}
		\norm{X_0-X_d}_{\mathcal{Y}_Q}\leq\frac\rho4e^{-LT},
	\end{equation*}
	the Cauchy problem
	\begin{equation*}
		\partial_tX=\mathcal{F}(X),\qquad X(0)=X_0,
	\end{equation*}
	has a unique solution in the class
	\begin{equation*}
		X\in C^1([0,T];\mathcal{X}_Q),\qquad R_{-t/2}X(t)\in\overline B_\rho(X_d)\quad\text{for all }t\in[0,T].
	\end{equation*}
	Furthermore, for every $t\in[0,T]$, it holds that
	\begin{equation*}
		\norm{R_{-t/2}X(t)-X_d}_{\mathcal{Y}_Q}\leq e^{Lt}\norm{X_0-X_d}_{\mathcal{Y}_Q}\leq\frac\rho4,
	\end{equation*}
	and any two such solutions satisfy
	\begin{equation*}
		\norm{X_1(t)-X_2(t)}_{\mathcal{Y}_Q}\leq e^{Lt}\norm{X_1(0)-X_2(0)}_{\mathcal{Y}_Q},\qquad 0\leq t\leq T.
	\end{equation*}
	Moreover, the reconstructed tangent $w(t)=w_{X(t)}$ belongs to $C^1([0,T];L^\infty(\T;\R^2))$ and satisfies that $\partial_tw=\V(w)$ in $L^\infty(\T;\R^2)$. In particular, these conclusions hold for the initial data $X_0^\varepsilon$ from Section \ref{Sec-closure} whenever $0\leq\varepsilon\leq\varepsilon_0(T)$, for some $\varepsilon_0(T)>0$.
\end{proposition}
 
\begin{proof}
For convenience of notation, we write $\norm{\cdot}$ for the norm of $\mathcal{Y}_Q$ throughout the proof.

\paragraph{\bf Rotation invariance and the disk equilibrium.}
	Rotations act isometrically on $\mathcal{Y}_Q$ and preserve $\mathcal{X}_Q$, since $w_{R_\alpha X}=R_\alpha w_X$. The definitions from Section \ref{sec:decomposition} involve the geometric bounds only through rotation-invariant quantities, namely, the moduli $|w_X|$ and $|W|$, the chord-arc constant and the ratio $m_+/m_-$ of the secants. Hence, they define $\mathcal{F}$ on the rotated balls $R_\alpha\overline B_\rho(X_d)$ by the same formulas. Now, writing
	\begin{equation*}
		\mathcal{J} X=(W^\perp,U^\perp,Z^\perp)=iX,
	\end{equation*}
	we claim that
	\begin{equation}\label{eq:rotation-covariance}
		\mathcal{F}(R_\alpha X)=R_\alpha\mathcal{F}(X),\qquad \mathcal{F}(X_d)=\frac12\mathcal{J} X_d.
	\end{equation}

	In order to prove the first identity, we set $c=e^{i\alpha}$. Under the transformation $X\mapsto cX$, both $w_X$ and the secants $m_\pm$ are multiplied by $c$. Since $c/\overline c=c^2$, the definitions \eqref{eq:direct-G}, \eqref{eq:direct-E-global}, \eqref{eq:direct-M-T} and \eqref{eq:direct-B-profile} give that
	\begin{equation*}
		G_{cX}=c^2G_X,\qquad E_{cX}=c^2E_X,\qquad M_{cX}=c^2M_X,\qquad \kappa_{cX}=c^2\kappa_X,
	\end{equation*}
	while $F_{cX}=F_X$. It then follows from \eqref{eq:direct-B-profile} and \eqref{eq:Vdirect-A} that
	\begin{equation*}
		\mathcal{B}_{cX}(p)[cz]=c\,\mathcal{B}_X(p)[z],\qquad \mathfrak{A}(cW)=c\,\mathfrak{A}(W).
	\end{equation*}
	Moreover, we have that $\V(cw)=c\,\V(w)$, since $\K(cz)=c\K(z)$ and rotations preserve scalar products and commute with $z\mapsto z^\perp$. Thus, the first identity in \eqref{eq:rotation-covariance} follows from \eqref{eq:Vdirect-FW}--\eqref{eq:Vdirect-FZ}.

	As for the second identity, observe that, for $X_d$, we have $W=e_1$, $U=0$ and $w_{X_d}=e$. Thus, it holds that $G_{X_d}=0$ and, by \eqref{eq:direct-secants} and \eqref{eq:direct-E-global}, that
	\begin{equation*}
		m_\pm(u)=\frac{2\sin(u/2)}ue^{\pm iu/2},\qquad E_{X_d}(u)=iu\frac{\sin(3u/2)}{\sin(u/2)}=iu(1+2\cos u).
	\end{equation*}
	Hence, we find that
	\begin{equation*}
		M_{X_d}=-i\int_0^\pi(1+2\cos u)\,du=-i\pi
		\qquad\text{and}\qquad
		\kappa_{X_d}=\frac i4,
	\end{equation*}
	which give that
	\begin{equation*}
		F_W(X_d)=\frac i4+\frac i4=\frac12e_1^\perp
		\qquad\text{and}\qquad
		F_U(X_d)=\mathfrak{A}(e_1)=0.
	\end{equation*}
	By radial symmetry and circulation, the velocity of the unit disk patch is $v(x)=x^\perp/2$, for $|x|\leq1$. Therefore, differentiating $V(\theta)=\gamma_{\mathrm{circ}}(\theta)^\perp/2$ along the circle yields $\V(e)=e^\perp/2$, so that \eqref{eq:Vdirect-FZ} gives
	\begin{equation*}
		F_Z(X_d)=\frac12(e-\chi e_1)^\perp=\frac12Z_d^\perp.
	\end{equation*}
	This completes the proof of \eqref{eq:rotation-covariance}.

    \paragraph{\bf The rotating frame and local existence.}
	Since $\frac{d}{dt}R_{-t/2}=-\frac12\mathcal{J} R_{-t/2}$, it follows from \eqref{eq:rotation-covariance} that a function $X$ solves $\partial_tX=\mathcal{F}(X)$ if and only if $Y(t)=R_{-t/2}X(t)$ solves
	\begin{equation*}
		\partial_tY=\mathcal{G}(Y),\qquad Y(0)=X_0,
	\end{equation*}
	where we have denoted
	\begin{equation*}
		\mathcal{G}(Y):=\mathcal{F}(Y)-\frac12\mathcal{J} Y.
	\end{equation*}
	In particular, one has that $\mathcal{G}(X_d)=0$, and $\mathcal{G}$ maps $\overline B_\rho(X_d)$ into $\mathcal{X}_Q$. By Proposition \ref{prop:Vdirect-map}, the map $\mathcal{G}$ is Lipschitz on $\overline B_\rho(X_d)$, with some constant $L>0$. Consequently, it holds that
	\begin{equation*}
		\norm{\mathcal{G}(Y)}=\norm{\mathcal{G}(Y)-\mathcal{G}(X_d)}\leq L\norm{Y-X_d}\leq L\rho.
	\end{equation*}

	We now apply the Picard--Lindel\"of theorem in the Banach space $\mathcal{X}_Q$, by keeping track of the time of existence. To that end, we fix $h>0$ with $hL\leq\frac12$. For any $Y_*\in\overline B_{\rho/2}(X_d)$, we consider the Picard map
	\begin{equation*}
		(\Phi Y)(t)=Y_*+\int_0^t\mathcal{G}(Y(s))\,ds
	\end{equation*}
	on the complete metric space $C([0,h];\overline B_\rho(X_d))$, endowed with the uniform distance. The preceding bound gives that
	\begin{equation*}
		\sup_{0\leq t\leq h}\norm{(\Phi Y)(t)-X_d}\leq\frac\rho2+hL\rho\leq\rho,
	\end{equation*}
	whereas the Lipschitz estimate gives that
	\begin{equation*}
		\norm{\Phi Y_1-\Phi Y_2}_\infty\leq hL\norm{Y_1-Y_2}_\infty\leq\frac12\norm{Y_1-Y_2}_\infty.
	\end{equation*}
	Thus, $\Phi$ has a unique fixed point, which is a $C^1$ solution with initial value $Y_*$. It is to be emphasized that the same time step $h$ works for every initial state in $\overline B_{\rho/2}(X_d)$.

\paragraph{\bf Continuation and stability by Gr\"onwall's inequality.}
	Let $Y_1$ and $Y_2$ be two solutions taking values in $\overline B_\rho(X_d)$. On their common interval of existence starting at zero, we have that
	\begin{equation*}
		\norm{Y_1(t)-Y_2(t)}\leq\norm{Y_1(0)-Y_2(0)}+L\int_0^t\norm{Y_1(s)-Y_2(s)}\,ds,
	\end{equation*}
	whereby Gr\"onwall's inequality yields that
	\begin{equation*}
		\norm{Y_1(t)-Y_2(t)}\leq e^{Lt}\norm{Y_1(0)-Y_2(0)}.
	\end{equation*}
	Then, taking $Y_1=Y$, with $Y(0)=X_0$, and $Y_2(t)=X_d$, we obtain that
	\begin{equation*}
		\norm{Y(t)-X_d}\leq e^{Lt}\norm{X_0-X_d}\leq\frac\rho4e^{-L(T-t)}\leq\frac\rho4,
	\end{equation*}
	for every $t\leq T$ up to which the solution has been constructed. In particular, at the end of each time step before $T$, the solution lies in $\overline B_{\rho/2}(X_d)$. We can therefore restart the local existence argument with the same time step $h$, and reach $T$ in finitely many steps. The comparison estimate also gives the uniqueness in the stated class.

	Rotating back, we obtain that $X(t)=R_{t/2}Y(t)\in C^1([0,T];\mathcal{X}_Q)$, with $\partial_tX=\mathcal{F}(X)$. Since $R_{t/2}$ is an isometry, the comparison estimate for $Y_1$ and $Y_2$ gives the asserted stability and uniqueness for $X_1$ and $X_2$. Moreover, the reconstruction \eqref{eq:reconstruct} is bounded and linear from $\mathcal{X}_Q$ to $L^\infty(\T;\R^2)$. Thus, a differentiation in time and \eqref{eq:Vdirect-reconstruction}, which holds on the rotated balls by \eqref{eq:rotation-covariance}, give that
	\begin{equation*}
		\partial_tw_{X(t)}=w_{\mathcal{F}(X(t))}=\V(w_{X(t)}).
	\end{equation*}

	Finally, for the family constructed in Section \ref{Sec-closure}, let $C_0$ and $\varepsilon_{\mathrm{init}}$ be as in \eqref{eq:initial-data-admissibility}. Setting
	\begin{equation}\label{eq:finite-horizon-threshold}
		\varepsilon_0(T)=\min\Big\{\varepsilon_{\mathrm{init}},\frac\rho{4C_0}e^{-LT}\Big\},
	\end{equation}
	we obtain, for all $0\leq\varepsilon\leq\varepsilon_0(T)$, that
	\begin{equation}\label{eq:finite-horizon-bound}
		\norm{R_{-t/2}X^\varepsilon(t)-X_d}_{\mathcal{Y}_Q}\leq C_0\varepsilon e^{Lt}\leq\frac\rho4,\qquad 0\leq t\leq T,
	\end{equation}
	which concludes the proof of the proposition.

\end{proof}

\section{Oscillation near the singularity and ill-posedness in \texorpdfstring{$C^1$}{C1}}
\label{sec:geometric-loss} 

In this section, we derive exact identities for the profile determinants and we convert them into an angular variation. The resulting tangent and secant limits then determine the loss and recovery of geometric regularity.

Throughout this section, we assume that $0<\varepsilon\leq\varepsilon_0(T)$ and we denote by $X=(W,U,Z)\in C^1([0,T];\mathcal{X}_Q)$ the solution of \eqref{eq:structured-cauchy-system} with initial data $X_0^\varepsilon$, which is constructed in Proposition \ref{prop:finite-horizon}. By \eqref{eq:finite-horizon-bound}, the rotated state $Y(t)=R_{-t/2}X(t)$ stays in the geometric ball, for all $0\leq t\leq T$. Since rotations preserve the norm \eqref{eq:Xnorm}, every bound established on the geometric ball holds for $X(t)$, uniformly in $t\in[0,T]$, whenever it is rotation invariant.

\subsection{Exact determinant identities}

Recall that, for any $z,\zeta\in\C$, we use the notation $\det(z,\zeta)=\operatorname{Im}(\overline z\zeta)$. As $p$ varies, the direction of $W(t,p)$ turns at the signed rate
\begin{equation*}
	\frac{\det(W,W_p)}{|W|^2}.
\end{equation*}
This rate controls the spread of the tangent directions at the marked point. Initially, it vanishes, because $W(0,\cdot)=e_1$. As we show below, the numerator $\det(W,W_p)$ is driven by $\det(W,U)$, where $\det(W,U)/|W|$ is the signed component of $U$ perpendicular to $W$. It turns out that the two determinants, which are the quantities $d(t,p)$ and $c(t,p)$ from Section \ref{sec:strategy}, satisfy a closed linear system with constant coefficients. This is the content of the following lemma.

\begin{lemma}[Exact determinant identities]\label{lem:exact-determinants}
	For all $(t,p)\in[0,T]\times I$, it holds that
	\begin{equation}\label{eq:exact-determinants}
		\det\big(W(t,p),W_p(t,p)\big)=\frac{2\varepsilon}\pi\sin(t/2),\qquad \det\big(W(t,p),U(t,p)\big)=\varepsilon\cos(t/2).
	\end{equation}
	In particular, both determinants are independent of $p$.
\end{lemma}

\begin{proof}
	By the definition \eqref{eq:Xnorm} of the profile spaces, we have that
	\begin{equation*}
		W\in C^1([0,T];C^2(I))
		\qquad\text{and}\qquad
		U\in C^1([0,T];C^1(I)).
	\end{equation*}
	Since $\partial_p:C^2(I)\to C^1(I)$ is bounded, we may differentiate the $W$-equation of \eqref{eq:structured-cauchy-system} in $p$, which gives that
	\begin{equation*}
		\partial_tW_p=\mathcal{B}_X(p)[W_p]+(\partial_p\mathcal{B}_X)(p)[W].
	\end{equation*}
	Here, $\partial_p\mathcal{B}_X$ differentiates the explicit argument $p$, with $X=X(t)$ held fixed. In particular, the global coefficient $M_{X(t)}$ does not depend on this explicit variable.

	Observe that the equations for $W$, $W_p$ and $U$ share the same real-linear part $\mathcal{B}_X(p)$. By \eqref{eq:direct-B-profile} and \eqref{eq:real-linear}, this map is trace-free. Indeed, the term $z\mapsto iz/4$ is skew-symmetric, whereas the map $z\mapsto\kappa\overline z$, with $\kappa=\kappa_{X(t)}(p)$, has diagonal entries $\operatorname{Re}\kappa$ and $-\operatorname{Re}\kappa$ in real coordinates. Now, recall that, for every real $2\times2$ matrix $B$, one has that
	\begin{equation*}
		\det(Bu,v)+\det(u,Bv)=(\tr B)\det(u,v).
	\end{equation*}
	Thus, using this identity with $B=\mathcal{B}_X(p)$ in the time product rule cancels the common linear part and only leaves the forcing terms, that is
	\begin{equation*}
		\partial_t\det(W,W_p)=\det\big(W,(\partial_p\mathcal{B}_X)(p)[W]\big),\qquad \partial_t\det(W,U)=\det\big(W,\mathfrak{A}(W)(p)\big).
	\end{equation*}
	By \eqref{eq:direct-B-profile-derivative} and \eqref{eq:direct-G}, we have that
	\begin{equation*}
		\overline W\,(\partial_p\mathcal{B}_X)(p)[W]=\frac{G_X(p)}{2\pi}\overline W^{\,2}=\frac{U\overline W-W\overline U}{2\pi}=\frac i\pi\det(W,U).
	\end{equation*}
	Likewise, the local forcing \eqref{eq:Vdirect-A} gives that
	\begin{equation*}
		\overline W\,\mathfrak{A}(W)(p)=\frac{i\pi}4\operatorname{Im}\big(W\overline{W_p}\big)=-\frac{i\pi}4\det(W,W_p).
	\end{equation*}
	Therefore, since $\det(W,\zeta)=\operatorname{Im}(\overline W\zeta)$, taking imaginary parts yields the closed system
	\begin{equation*}
		\left\{
		\begin{aligned}
			\partial_t\det(W,W_p)&=\frac1\pi\det(W,U),
			\\
			\partial_t\det(W,U)&=-\frac\pi4\det(W,W_p).
		\end{aligned}
		\right.
	\end{equation*}
	It is to be emphasized that the first equation originates from the large-scale interaction, through $\partial_p\kappa_X$, whereas the second one originates from the local logarithmic moment, through $\mathfrak{A}$.

	Finally, the initial profiles from Section \ref{Sec-closure} are $W(0,p)=e_1$ and $U(0,p)=\varepsilon e_2$. Since $W(0,\cdot)$ is constant and $\det(e_1,e_2)=1$, the initial values are given by
	\begin{equation*}
		\det\big(W(0,p),W_p(0,p)\big)=0,\qquad \det\big(W(0,p),U(0,p)\big)=\varepsilon.
	\end{equation*}
	For each $p\in I$, the unique solution of the above linear system with these initial values is given by \eqref{eq:exact-determinants}, which completes the proof of the lemma.
\end{proof}

\begin{remark}\label{rem:determinants}
	In rescaled form, Lemma \ref{lem:exact-determinants} reads
	\begin{equation*}
		\Big(\det(W,U),\frac\pi2\det(W,W_p)\Big)=\varepsilon\Big(\cos\frac t2,\sin\frac t2\Big).
	\end{equation*}
	At $t=0$, only $\det(W,U)$ is nonzero. It is then transferred periodically to $\det(W,W_p)$, which vanishes exactly at the times $t\in2\pi\Z$. By \eqref{eq:inner}, the odd correction at the labels $\pm r$ is $\pm a(r)U(t,Q(r))$, so that its component perpendicular to $W$ tends to zero as $r\to0$. In contrast, the variation of the direction of $W(t,p)$ with $p$ is not damped. Indeed, when $q_-<q_+$, the profile $Q(r)$ accumulates at every point of $J$ as $r\to0$, and $\det(W,W_p)\neq0$ produces an arc of limiting directions at the marked point. This is the origin of the loss of the tangent line for $t\notin2\pi\Z$, and of its recovery at $t\in2\pi\Z$.

	The trace-free structure also explains why the system closes at each $p$. The full-curve quantity $M_{X(t)}$ enters $\kappa_{X(t)}$ through \eqref{eq:direct-B-profile}, and $\kappa$, including this contribution, cancels out from the common linear part. Since $M_{X(t)}$ does not depend on the explicit argument $p$, it also drops out of
	\begin{equation*}
		\partial_p\kappa_X=\frac{G_X}{2\pi},
	\end{equation*}
	which only depends on $W$ and $U$ at the same $p$. By \eqref{eq:direct-B-final}--\eqref{eq:direct-B-remainder}, the trace of the full far-field operator comes entirely from the correction, namely
	\begin{equation*}
		\tr B_{\far,X}(r)=\frac{\operatorname{Re}F_X(r)}{2\pi}=O(\lambda(r)),
	\end{equation*}
    where the bound results from \eqref{eq:direct-T-bounds}.
	Its contribution is accounted for in the remainder equation \eqref{eq:FZ-inner}.
\end{remark}

\subsection{Phase and angular variation}\label{sec:phase-variation}

We now determine the arc $\mathcal{A}_t$ of directions swept out by the leading profile $W(t,p)$ as $p$ ranges over the cluster set $J$ of $Q(r)$, as $r\downarrow0$. Later on, in Proposition \ref{prop:limiting-directions}, we will identify $\mathcal{A}_t$ with the common set of limiting unit tangents and oriented secant directions at the marked point.

The rotating chart provides us with a continuous real phase $\phi(t,p)$ such that $W/|W|=e^{i\phi}$. Once we show that $\phi(t,\cdot)$ is monotone on $J$ and has a range of width less than $\pi$, the arc length is given by $|\phi(t,q_+)-\phi(t,q_-)|$. To compute this difference, we integrate
\begin{equation*}
	\partial_p\phi=\frac{\det(W,W_p)}{|W|^2}
\end{equation*}
in $p$, and we observe that Lemma \ref{lem:exact-determinants} gives the numerator explicitly.

Applying Lemma \ref{lem-geome-ball} to the first component $e^{-it/2}W(t,\cdot)$ of $Y(t)$ gives that
\begin{equation}\label{eq:profile-nonvanishing}
	\big|e^{-it/2}W(t,p)-1\big|<\frac13,\qquad \frac23<|W(t,p)|<\frac43,\qquad (t,p)\in[0,T]\times I.
\end{equation}
The disk $\{z\in\C:|z-1|<1/3\}$ lies in the open right half-plane, where the principal argument $\operatorname{Arg}$ is smooth and takes values in $(-\pi/2,\pi/2)$. Thus,
\begin{equation*}
	\phi(t,p):=\frac t2+\operatorname{Arg}\big(e^{-it/2}W(t,p)\big)
\end{equation*}
is a continuous real-valued phase, which is $C^2$ in $p$ and satisfies
\begin{equation*}
	\frac{W(t,p)}{|W(t,p)|}=e^{i\phi(t,p)},\qquad \phi(0,p)=0.
\end{equation*}
Recall from Lemma \ref{lem:scale} that $J=[q_-,q_+]\subset I$ is the cluster set of $Q(r)$, as $r\downarrow0$. Then, for any $t\in[0,T]$, we set
\begin{equation*}
	\mathcal{A}_t:=\left\{\frac{W(t,p)}{|W(t,p)|}:p\in J\right\}.
\end{equation*}

\begin{lemma}[Profile phase and angular arc]\label{lem:phase-spread}
	For every $(t,p)\in[0,T]\times I$, it holds that
	\begin{equation}\label{eq:phase-derivative}
		\partial_p\phi(t,p)=\frac{\det(W(t,p),W_p(t,p))}{|W(t,p)|^2}=\frac{2\varepsilon}\pi\frac{\sin(t/2)}{|W(t,p)|^2}.
	\end{equation}
	Moreover, for each $t\in[0,T]$, the set $\mathcal{A}_t$ is a possibly degenerate arc contained in an open semicircle, whose angular length is given by
	\begin{equation}\label{eq:profile-arc-length}
		|\mathcal{A}_t|=\frac{2\varepsilon}\pi|\sin(t/2)|\int_{q_-}^{q_+}\frac{dp}{|W(t,p)|^2}.
	\end{equation}
	In particular, one has that
	\begin{equation}\label{eq:nondegenerate-arc}
		|\mathcal{A}_t|>0\quad\Longleftrightarrow\quad q_-<q_+\ \text{and}\ t\notin2\pi\Z.
	\end{equation}
	Finally, at each exceptional time $t_*\in[0,T]\cap2\pi\Z$, there exists a unit vector $\tau_*$ such that
	\begin{equation}\label{eq:resonant-profile}
		W(t_*,p)=|W(t_*,p)|\,\tau_*\qquad\text{for every }p\in I.
	\end{equation}
\end{lemma}

\begin{proof}
	Differentiating $W=|W|e^{i\phi}$ in $p$ and taking the imaginary part of $\overline WW_p$ gives that
	\begin{equation*}
		\det(W,W_p)=\operatorname{Im}\big(\overline WW_p\big)=|W|^2\partial_p\phi.
	\end{equation*}
	Thus, substituting the first identity of Lemma \ref{lem:exact-determinants} yields \eqref{eq:phase-derivative}.

	Now, we fix $t\in[0,T]$. By the choice of argument, the compact interval $\phi(t,I)$ lies in the set $(t/2-\pi/2,t/2+\pi/2)$, whence it has a length which is strictly less than $\pi$. Therefore, the exponential map $\alpha\mapsto e^{i\alpha}$ is injective on this interval, and its image lies in an open semicircle.

	If $t\notin2\pi\Z$, then $\partial_p\phi(t,p)$ has the same nonzero sign for every $p\in I$. Thus, $\phi(t,\cdot)$ is strictly monotone, and the endpoints of $\phi(t,J)$ are $\phi(t,q_-)$ and $\phi(t,q_+)$. The angular length of its image is therefore given by
	\begin{equation*}
		|\mathcal{A}_t|=|\phi(t,q_+)-\phi(t,q_-)|=\left|\int_{q_-}^{q_+}\partial_p\phi(t,p)\,dp\right|.
	\end{equation*}
	Then, \eqref{eq:phase-derivative} gives \eqref{eq:profile-arc-length}, which is positive precisely when $q_-<q_+$.

	If $t_*\in2\pi\Z$, then $\partial_p\phi(t_*,p)=0$ on $I$. Since $I$ is connected, the direction $e^{i\phi(t_*,p)}$ is a single unit vector $\tau_*$ throughout $I$. This proves \eqref{eq:resonant-profile}. In particular, one has that $\mathcal{A}_{t_*}=\{\tau_*\}$, and both sides of \eqref{eq:profile-arc-length} vanish, which completes the proof of the lemma.
\end{proof}

The bounds on $|W|$ from \eqref{eq:profile-nonvanishing} and the length formula \eqref{eq:profile-arc-length} give, uniformly for $t\in[0,T]$, that
\begin{equation}\label{eq:arc-comparable}
	\frac{9\varepsilon}{8\pi}(q_+-q_-)|\sin(t/2)|\leq|\mathcal{A}_t|\leq\frac{9\varepsilon}{2\pi}(q_+-q_-)|\sin(t/2)|.
\end{equation}
At the initial time, we have that $W(0,p)=e_1$. Since $W\in C^1([0,T];C^2(I))$, it holds that $W(t,\cdot)\to e_1$ uniformly on $I$, as $t\downarrow0$. Therefore, the exact initial rate at which the arc opens is given by
\begin{equation*}
	\lim_{t\downarrow0}\frac{|\mathcal{A}_t|}t=\frac\varepsilon\pi(q_+-q_-).
\end{equation*}

 \subsection{Tangent and secant accumulation sets} \label{sec:accumulation}

We now identify the profile arc $\mathcal{A}_t$ with the limiting directions of the curve at the marked point. In order to test whether the curve has a tangent line there, we consider the secants as well as the tangents. We orient each secant by increasing material label, so that its direction is obtained by normalizing the difference quotient
\begin{equation*}
	\frac{\gamma(t,\theta)-\gamma(t,0)}\theta.
\end{equation*}
This quotient averages the tangent between $0$ and $\theta$, and the scale estimate for $Q$ shows that this averaging preserves the leading profile $W(t,Q(|\theta|))$.

\begin{proposition}[Limiting directions at the marked point]\label{prop:limiting-directions}
	Let $\gamma$ be the material boundary parametrization reconstructed from $X$, as in Theorem \ref{thm:general}\,(ii), below. Then, for each $t\in[0,T]$, on each side of $0$, the unit tangents and the oriented unit secants both have the accumulation set $\mathcal{A}_t$. Moreover, it holds that
	\begin{equation}\label{eq:geometric-C1-criterion}
		\partial D_t^\varepsilon\text{ is geometrically }C^1\quad\Longleftrightarrow\quad|\mathcal{A}_t|=0\quad\Longleftrightarrow\quad q_-=q_+\ \text{or}\ t\in2\pi\Z.
	\end{equation}
	If $|\mathcal{A}_t|>0$, the boundary has no tangent line at $\gamma(t,0)$. If $q_-=q_+$, the material parametrization itself is a regular $C^1$ parametrization near $0$.
\end{proposition}

\begin{proof}
	We write $r=|\theta|$ and $w(t,\theta)=w_{X(t)}(\theta)=\partial_\theta\gamma(t,\theta)$. For $0<r\leq\delta/2$, the cutoff equals one, so that \eqref{eq:inner} applies. The odd profile correction has size $O(\lambda(r))$, by \eqref{eq:Q} and the bound on $U$, and the remainder has the same bound, by \eqref{eq:Z-pointwise}. These estimates are uniform in $t\in[0,T]$, by virtue of the rotated-ball bound \eqref{eq:finite-horizon-bound}, since rotations preserve the norm \eqref{eq:Xnorm}. Thus, we obtain that
	\begin{equation}\label{eq:tangent-leading-profile}
		|w(t,\theta)-W(t,Q(r))|\leq C\lambda(r).
	\end{equation}
	Since $w$ is the material tangent, it holds that
	\begin{equation*}
		\frac{\gamma(t,\theta)-\gamma(t,0)}\theta=\int_0^1w(t,u\theta)\,du.
	\end{equation*}
	At $u\theta$, the error in \eqref{eq:tangent-leading-profile} is bounded by $C\lambda(ur)\leq C\lambda(r)$. In order to replace $Q(ur)$ by $Q(r)$ in the leading profile, we use Lemma \ref{lem:scale} and the uniform bound on $W_p$, which give that
	\begin{equation*}
		|W(t,Q(ur))-W(t,Q(r))|\leq\norm{W_p(t,\cdot)}_{L^\infty(I)}|Q(ur)-Q(r)|\leq C\lambda(r)|\log u|,\qquad 0<u\leq1.
	\end{equation*}
	Therefore, integrating these two errors and using that $\int_0^1|\log u|\,du=1$, we arrive at
	\begin{equation}\label{eq:secant-leading-profile}
		\left|\frac{\gamma(t,\theta)-\gamma(t,0)}\theta-W(t,Q(r))\right|\leq C\lambda(r).
	\end{equation}

	By Lemma \ref{lem:scale}, $J$ is the cluster set of $Q(r)$, as $r\downarrow0$. For each $q\in J$, whenever $\theta_n\to0$ and $Q(|\theta_n|)\to q$, the estimates \eqref{eq:tangent-leading-profile} and \eqref{eq:secant-leading-profile} show that both the tangents and the difference quotients converge to $W(t,q)$. Moreover, every $q\in J$ is reached in this way from each side. Conversely, along any sequence approaching $0$ from one side, the compactness of $I$ provides us with a subsequence on which $Q(|\theta_n|)$ converges to a point of $J$. Thus, the limiting vectors on each side form exactly the set $W(t,J)$. By \eqref{eq:profile-nonvanishing}, we have that $|W(t,p)|>2/3$, so that the normalization is continuous at every limiting vector. Consequently, normalizing $W(t,J)$ gives $\mathcal{A}_t$, both for the unit tangents and for the oriented unit secants.

	By Lemma \ref{lem-geome-ball}, applied to $Y(t)$, the curve $\gamma(t,\cdot)$ is an embedding which is $C^{1,\beta}$ away from the marked point. Moreover, it holds that
	\begin{equation*}
		1-\zeta\leq|w(t,\theta)|\leq1+\zeta,\qquad \theta\neq0.
	\end{equation*}
	There only remains to decide the regularity at $\gamma(t,0)$.

	If $|\mathcal{A}_t|>0$, the arc contains two nonparallel limiting secant directions, since it is contained in an open semicircle. Hence, the boundary has no tangent line at the marked point. Indeed, suppose that a regular $C^1$ parametrization $\sigma$, with $\sigma(0)=\gamma(t,0)$, covers a neighborhood of that point homeomorphically. Then, for small values of $\theta$, we could write $\gamma(t,\theta)=\sigma(s(\theta))$, where $s(\theta)\to0$ as $\theta\to0$ and $s(\theta)\neq0$ for $\theta\neq0$. It would follow that
	\begin{equation*}
		\gamma(t,\theta)-\gamma(t,0)=s(\theta)\big(\sigma'(0)+o(1)\big),
	\end{equation*}
	so that every limiting secant direction would lie on the line spanned by $\sigma'(0)$, which is a contradiction.

	If $|\mathcal{A}_t|=0$, Lemma \ref{lem:phase-spread} shows that $\mathcal{A}_t$ is a singleton $\{\tau_*\}$. The unit tangent therefore converges to $\tau_*$ from both sides. We now use the signed arclength from the marked point
	\begin{equation*}
		s(\theta)=\int_0^\theta|w(t,\eta)|\,d\eta.
	\end{equation*}
	Since the speed is bounded from above and away from zero, $s$ is strictly increasing and has a Lipschitz inverse near $0$. In this parametrization, the curve $\Gamma(s)=\gamma(t,\theta(s))$ is Lipschitz and, for $s\neq0$, its derivative is the unit tangent. Since that derivative has the common limit $\tau_*$ from both sides, the fundamental theorem of calculus gives that
	\begin{equation*}
		\frac{\Gamma(s)-\Gamma(0)}s=\frac1s\int_0^s\Gamma'(\sigma)\,d\sigma\longrightarrow\tau_*.
	\end{equation*}
	Therefore, the arclength parametrization is regular and $C^1$ across the marked point. As $\gamma(t,\cdot)$ is an embedding, this parametrizes a neighborhood of the marked point in the boundary. This proves the first equivalence in \eqref{eq:geometric-C1-criterion}, while the second one follows from \eqref{eq:nondegenerate-arc}.

	Finally, if $q_-=q_+$, then $Q(r)\to q_-$, and \eqref{eq:tangent-leading-profile} gives that $w(t,\theta)\to W(t,q_-)$, as $\theta\to0$. The same argument, based on the fundamental theorem of calculus, shows that $\gamma(t,\cdot)$ is differentiable at $0$, with $\partial_\theta\gamma(t,0)=W(t,q_-)$, so that $\partial_\theta\gamma(t,\cdot)$ is continuous on $\T$. This vector is nonzero by \eqref{eq:profile-nonvanishing}, which establishes the assertion about the material parametrization and concludes the proof of the proposition.
\end{proof}

At an exceptional time $t_*\in[0,T]\cap2\pi\Z$, one can also read off when the material parametrization is $C^1$ at $0$. Indeed, by \eqref{eq:resonant-profile}, all vectors in $W(t_*,J)$ have the same direction. Since $W(t_*,J)$ is the set of limiting vectors for both the tangents and the difference quotients, the material parametrization is $C^1$ at $0$ precisely when $p\mapsto|W(t_*,p)|$ is constant on $J$.

\subsection{Proof of Theorem \ref{thm:main}}

We now collect the conclusions for the patch constructed above. Recall that the arc $\mathcal{A}_t$ describes the directions approached by tangents and secants at the marked point, and that its angular length determines when the boundary loses or recovers its geometric $C^1$ regularity.

\begin{theorem}[Detailed form of Theorem~\ref{thm:main}]
\label{thm:general}
Fix $0<\beta<1$, an admissible profile $Q$ and $T>0$. Let $\varepsilon_0(T)>0$ be given by \eqref{eq:finite-horizon-threshold}. Then, for every $0\leq\varepsilon\leq\varepsilon_0(T)$, there is a bounded simply connected domain $D_0^\varepsilon$ with the following properties.

\begin{enumerate}[label=\textup{(\roman*)}]

\item \emph{Initial curve.}
The boundary of $D_0^\varepsilon$ admits a counterclockwise arclength parametrization
		\begin{equation*}
			\gamma_0^\varepsilon\in C^1(\T)\cap C^2_{\loc}(\T\setminus\{0\}),
		\end{equation*}
		whose tangent on the marked arc satisfies
		\begin{equation*}
			\partial_\theta\gamma_0^\varepsilon(\theta)=e\big(\theta+\varepsilon b(\theta)\big),\qquad|\theta|\leq\delta.
		\end{equation*}
		With the common basepoint $\gamma_0^\varepsilon(0)=\gamma_{\mathrm{circ}}(0)=(0,-1)$, it holds that
		\begin{equation*}
			\norm{\gamma_0^\varepsilon-\gamma_{\mathrm{circ}}}_{C^1(\T)}\leq C\varepsilon,\qquad \gamma_{\mathrm{circ}}(\theta)=(\sin\theta,-\cos\theta).
		\end{equation*}

\item \emph{Material evolution.}
The Yudovich solution of \eqref{eq:euler} with initial vorticity
$\mathbf 1_{D_0^\varepsilon}$ is a patch $\mathbf 1_{D_t^\varepsilon}$. Its
boundary admits a material parametrization $\gamma(t,\cdot)$ which
is uniformly Lipschitz on $\T$ and uniformly $C^{1,\beta}$ on each
compact subset of $\T\setminus\{0\}$, for $0\leq  t\leq  T$.

\item \emph{Limiting directions.}
Let $W$ be the first component of the solution $X=(W,U,Z)$ constructed in Proposition \ref{prop:finite-horizon} with initial data $X_0^\varepsilon$, and let $J=[q_-,q_+]$ be the cluster set of $Q(r)$, as $r\downarrow0$. For every $t\in[0,T]$, on each side of the marked point, the unit tangents and the oriented unit secants have the same accumulation set
\begin{equation*}
			\mathcal{A}_t=\left\{\frac{W(t,p)}{|W(t,p)|}:p\in J\right\}.
		\end{equation*}
		Here, the secant is oriented by increasing material label, so that its direction is
		\begin{equation*}
			\sgn(\theta)\frac{\gamma(t,\theta)-\gamma(t,0)}{|\gamma(t,\theta)-\gamma(t,0)|}.
		\end{equation*}
		The set $\mathcal{A}_t$ is a possibly degenerate arc of the unit circle, with angular length
		\begin{equation*}
			|\mathcal{A}_t|=\frac{2\varepsilon}\pi|\sin(t/2)|\int_{q_-}^{q_+}\frac{dp}{|W(t,p)|^2}.
		\end{equation*}

\item \emph{Loss and recovery of regularity.}
For any $\varepsilon\in (0,\varepsilon_0(T)]$ and $t\in[0,T]$, it holds that
		\begin{equation*}
			\partial D_t^\varepsilon\text{ is geometrically }C^1\quad\Longleftrightarrow\quad|\mathcal{A}_t|=0\quad\Longleftrightarrow\quad\lim_{r\downarrow0}Q(r)\text{ exists or }t\in2\pi\Z.
		\end{equation*}
		If $Q(r)$ converges as $r\downarrow0$, the material parametrization itself is a regular $C^1$ parametrization across the marked point, for every $t\in[0,T]$. If $Q(r)$ does not converge, the boundary has no tangent line at the marked point at non-exceptional times. At each exceptional time $t\in[0,T]\cap2\pi\Z$, it admits a regular $C^1$ arclength parametrization across that point.

\end{enumerate}
\end{theorem}

\begin{proof}[Proof of Theorems~\ref{thm:general} and~\ref{thm:main}]

We successively construct the initial curve and the evolving curve, we show that the latter moves with the fluid and coincides with the boundary of the Yudovich solution, and we finally analyze its limiting directions.

	\paragraph{\bf The initial curve.}
	The construction from Section \ref{Sec-closure} gives a continuous unit tangent $w_0^\varepsilon$ with zero mean, which is locally $C^1$ away from $0$ and has the prescribed form on $|\theta|\leq\delta$. Its primitive with basepoint $(0,-1)$ is a closed arclength parametrization $\gamma^\varepsilon_0$. By \eqref{eq:initial-data-admissibility} and the choice \eqref{eq:finite-horizon-threshold}, the initial state $X_0^\varepsilon$ lies in the geometric ball, and Lemma \ref{lem-geome-ball} gives its embeddedness and positive orientation. We let $D_0^\varepsilon$ be the bounded interior of $\gamma_0^\varepsilon$. Since the initial curve and the circle have the same basepoint, the bound
	\begin{equation*}
		\norm{w_0^\varepsilon-e}_{L^\infty(\T)}\leq C\varepsilon
	\end{equation*}
	also gives the asserted $C^1$ bound on their parametrizations. This proves (i).

	\paragraph{\bf The evolving curve.}
	Let $w(t)=w_{X(t)}$ be the tangent reconstructed in Proposition \ref{prop:finite-horizon}, and let $V_{w(t)}$ be the boundary velocity given by the contour formula \eqref{eq:boundary-velocity}. The tangent determines the curve up to translation. We fix its position by moving the marked point with the boundary velocity, that is, we set
	\begin{equation*}
		\gamma(t,\theta)=\gamma_0^\varepsilon(0)+\int_0^tV_{w(s)}(0)\,ds+\int_0^\theta w(t,\alpha)\,d\alpha.
	\end{equation*}
	The zero-mean condition makes $\gamma(t,\cdot)$ periodic, and we have that $\gamma(0,\cdot)=\gamma_0^\varepsilon$. Furthermore, Lemma \ref{lem-geome-ball}, applied to $Y(t)=R_{-t/2}X(t)$ in the geometric ball, shows that $\gamma(t,\cdot)$ is a positively oriented Lipschitz Jordan curve, with the uniform chord-arc bound \eqref{eq:chord-arc}. Note that rotations and translations do not affect these properties. The bounds \eqref{eq:reconstruction-bounds} and \eqref{eq:finite-horizon-bound} then give the uniform $C^{1,\beta}$ bounds on compact subsets away from the marked label. We let $D_t^\varepsilon$ be the bounded interior of this curve, and we set $v(t)=\K*\mathbf{1}_{D_t^\varepsilon}$.

	\paragraph{\bf The curve moves with the fluid.}
	By Proposition \ref{prop:finite-horizon}, we have that $\partial_tw=\V(w)$ in $L^\infty(\T)$ and that $w\in C^1([0,T];L^\infty(\T))$. In particular, the map $t\mapsto V_{w(t)}(0)$ is continuous. At every regular label, the computation from Section \ref{subsec:tangent-eq} gives that $\partial_\theta V_w=\V(w)$, and $V_w$ is continuous on $\T$. Since $\V(w(t))$ is bounded, it follows that $V_{w(t)}$ is Lipschitz and that its derivative integrates across $0$. Therefore, differentiating the reconstructed curve yields that
	\begin{equation*}
		\partial_t\gamma(t,\theta)=V_{w(t)}(0)+\int_0^\theta\V(w(t))(\alpha)\,d\alpha=V_{w(t)}(\theta)=v(t,\gamma(t,\theta)),
	\end{equation*}
	where the last equality is the boundary velocity formula \eqref{eq:boundary-velocity} for the domain $D^\varepsilon_t$.

	\paragraph{\bf Identification with the Yudovich solution.}
	We now show that $\mathbf{1}_{D_t^\varepsilon}$ is a weak solution of \eqref{eq:euler}. To that end, let $\psi\in C^\infty_c(\R\times\R^2)$ and let $\Phi=(\Phi_1,0)$, with
	\begin{equation*}
		\Phi_1(t,x)=\int_{-\infty}^{x_1}\psi(t,s,x_2)\,ds,
	\end{equation*}
	so that $\operatorname{div}\Phi=\psi$. Writing $n$ for the outward unit normal and using that $n\,d\ell=-w^\perp d\theta$, the divergence theorem gives that
	\begin{equation*}
		\int_{D_t^\varepsilon}\psi(t,x)\,dx=\int_{\partial D_t^\varepsilon}\Phi\cdot n\,d\ell=\int_\T\det\big(\Phi(t,\gamma(t,\theta)),w(t,\theta)\big)\,d\theta.
	\end{equation*}
	We differentiate under the integral sign, which is justified by the facts that $w\in C^1([0,T];L^\infty)$ and $\partial_t\gamma=V_w$. Since $\partial_tw=\partial_\theta V_w$ and both $\Phi(t,\gamma(t,\cdot))$ and $V_w$ are Lipschitz, an integration by parts in $\theta$ gives that
	\begin{equation*}
		\frac{d}{dt}\int_{D_t^\varepsilon}\psi\,dx=\int_\T\det(\partial_t\Phi(\gamma),w)\,d\theta+\int_\T\Big[\det\big(D\Phi(\gamma)V_w,w\big)-\det\big(D\Phi(\gamma)w,V_w\big)\Big]d\theta.
	\end{equation*}
	Now, recall that, for every real $2\times2$ matrix $A$, it holds that
	\begin{equation*}
		\det(Au,v)-\det(Av,u)=(\tr A)\det(u,v),
	\end{equation*}
	and observe that $\tr D\Phi=\psi$. Then, applying the divergence theorem to the first integral and the identity $\det(V_w,w)\,d\theta=v\cdot n\,d\ell$ to the second one, we obtain that
	\begin{equation*}
		\frac{d}{dt}\int_{D_t^\varepsilon}\psi\,dx=\int_{D_t^\varepsilon}\partial_t\psi\,dx+\int_{\partial D_t^\varepsilon}\psi\,v\cdot n\,d\ell=\int_{D_t^\varepsilon}\big(\partial_t\psi+v\cdot\nabla\psi\big)\,dx,
	\end{equation*}
	where the last equality follows from the divergence theorem and the fact that $\operatorname{div}v=0$, the velocity being log-Lipschitz with $\nabla v\in L^p_{\loc}$, for every $p<\infty$. Integrating in time, we conclude that $\omega(t)=\mathbf{1}_{D_t^\varepsilon}$ is a weak solution in $L^\infty(0,T;L^1\cap L^\infty)$ with initial vorticity $\mathbf{1}_{D_0^\varepsilon}$. Finally, Yudovich's uniqueness theorem \cite{Yudovich} identifies it with the Yudovich evolution, and $\gamma$ is a material parametrization of its boundary. This proves (ii).

	\paragraph{\bf Limiting directions and regularity.}
	For $\varepsilon>0$, Proposition \ref{prop:limiting-directions} identifies the accumulation sets in (iii), and Lemma \ref{lem:phase-spread} gives their angular length \eqref{eq:profile-arc-length}. The criterion \eqref{eq:geometric-C1-criterion} then gives (iv), since $q_-=q_+$ precisely when $Q(r)$ converges, as $r\downarrow0$. Moreover, the same proposition gives the asserted material regularity when $Q$ converges, as well as the absence of a tangent line when the arc is nondegenerate, while its arclength construction gives the geometric recovery at the exceptional times.

	For $\varepsilon=0$, the construction gives the unit disk. Its material parametrization rotates with angular velocity $1/2$, and $W(t,p)=R_{t/2}e_1$, for every $p\in I$, by the disk identity in \eqref{eq:rotation-covariance}. Thus, $\mathcal{A}_t$ is a singleton, and the length formula in (iii) gives zero. This completes the proof of Theorem \ref{thm:general}. Its conclusions for $\varepsilon>0$, with $\varepsilon_0=\varepsilon_0(T)$ given by \eqref{eq:finite-horizon-threshold}, are exactly those of Theorem \ref{thm:main}.

\end{proof}

\section{Loss and recovery of regularity on the Dini scale}
\label{sec:prescribed}

The existence of a limiting tangent leaves open the rate at which the nearby tangents approach it. In particular, can a patch lose the Dini continuity of its tangent while retaining a regular $C^1$ boundary? In this section, we quantify this loss by prescribing the initial modulus and by measuring the oscillation of the evolved tangent in arclength.

The mechanism is the same as in Section \ref{sec:geometric-loss}. Indeed, by \eqref{eq:phase-derivative}, the angular spread of the tangents at the scale $r$ is proportional to the oscillation $D_Q(r)$ of the profile on $(0,r]$. The new difficulty is that the remainder must now be shown to be smaller than this spread in an integrated sense, which requires the propagation of stronger weighted bounds.

\paragraph{\bf Dini moduli.}
For a nonnegative bounded nondecreasing function $g$ on $(0,\delta]$, set
\begin{equation*}
	\mathcal J_1(g)=\int_0^\delta g(h)\,\frac{dh}{h},\qquad
	\mathcal J_2(g)=\int_0^\delta g(h)L(h)\,\frac{dh}{h}.
\end{equation*}
We write $g\in\mathcal M_1$ if $\mathcal J_1(g)<\infty$ and
$g\in\mathcal M_2$ if $\mathcal J_2(g)<\infty$.
For a regular $C^1$ Jordan curve $\Gamma$, we use $d_\Gamma$ for the shorter
arclength distance and $\omega_\tau$ for the modulus of continuity of its
unit tangent in arclength, as defined before Theorem \ref{intro:dini}.
Thus $\Gamma\in C^{1,\mathrm{Dini}}$ precisely when $\omega_\tau\in\mathcal M_1$.

In this notation, the assumption \eqref{eq:dini-modulus} reads
\begin{equation}\label{eq:unified-hyp}
	\omega\in\mathcal M_1,\qquad \omega\notin\mathcal M_2,
\end{equation}
and the loss and recovery statement of Theorem~\ref{intro:dini} takes the form
\begin{equation}\label{eq:unified-loss}
	\partial D_t^\varepsilon\in C^{1,\mathrm{Dini}}\quad\Longleftrightarrow\quad
	t\in2\pi\Z,\qquad 0\leq t\leq T.
\end{equation}
The proof in Section~\ref{sec:scale-proof} uses the oscillation criterion
and the estimates on the initial curve.

\stepcounter{theorem}

\subsection{Oscillation estimates and preparation of the initial data}

The initial tangent depends on $a(r)=-rQ'(r)$, whereas the evolved direction depends on $Q(r)$, through $W(t,Q(r))$. In the variable $x=L(r)$, these quantities are related by the identity
\begin{equation*}
	Q(e^{-x})-Q(e^{-y})=\int_y^x a(e^{-s})\,ds,\qquad x\geq y\geq L(\delta).
\end{equation*}
We first estimate the tangent oscillation in terms of the variation of $Q$ on $(0,r]$. Then, we choose $a$ subject to the prescribed initial modulus.

\subsubsection{The oscillation criterion}

Observe that the oscillation of $Q$ on $(0,r]$ tends to zero precisely when $Q$ has a limit at the origin. The phase identity \eqref{eq:phase-derivative} then converts this oscillation into an angular variation.

For any admissible profile, we define
\begin{equation}\label{eq:tail-Q-new}
	I_r=[\underline q(r),\overline q(r)]=\left[\inf_{0<u\leq r}Q(u),\sup_{0<u\leq r}Q(u)\right],\qquad D_Q(r)=\overline q(r)-\underline q(r).
\end{equation}
By continuity, the closure of $Q((0,r])$ is $I_r$, and $D_Q$ is the oscillation introduced before \eqref{eq:dini-profile}. For the material curve of Theorem \ref{thm:general}, we define the modulus on the regular labels by
\begin{equation*}
	\Omega_t(h)=\sup\Big\{|\tau(t,\theta)-\tau(t,\eta)|:\theta,\eta\neq0,\ d_{\partial D_t^\varepsilon}\big(\gamma(t,\theta),\gamma(t,\eta)\big)\leq h\Big\},
\end{equation*}
where $\tau=w/|w|$. Moreover, we set
\begin{equation*}
	\mathscr O_\tau(t,r)=\operatorname{diam}\{\tau(t,\theta):0<|\theta|\leq r\},
\end{equation*}
as well as
\begin{equation}\label{eq:tail-angle-new}
	L_Q(t,r)=\frac{2\varepsilon}{\pi}|\sin(t/2)|\int_{\underline q(r)}^{\overline q(r)}\frac{dp}{|W(t,p)|^2}
\end{equation}
and
\begin{equation}\label{eq:mod-law}
	\mathcal L(t,r)=2\sin\big(L_Q(t,r)/2\big).
\end{equation}
Arguing as in the proof of Lemma \ref{lem:phase-spread}, we see that $L_Q(t,r)$ is the angular length of the arc $\{W(t,p)/|W(t,p)|:p\in I_r\}$, and that $\mathcal L(t,r)$ is the length of its chord.

Let us fix the auxiliary exponent $0<\beta<1$ of the preceding sections. Let $Q$ be an admissible profile and assume that
\begin{equation}\label{eq:mod-ass}
	|a(r)|\leq C\lambda^2(r),\qquad |\widehat{\partial}_r a(r)|\leq C\lambda^3(r),\qquad 0<r\leq\delta.
\end{equation}

\begin{proposition}[Oscillation criterion]\label{thm:law}
	Assume \eqref{eq:mod-ass} and consider the initial data of Section \ref{sec:initial}, with $0<\varepsilon\leq\varepsilon_0(T)$. Then, uniformly for $t\in[0,T]$ and $0<r,h\leq\delta$, it holds that
	\begin{equation}\label{eq:mod-law-local}
		\mathscr O_\tau(t,r)=\mathcal L(t,r)+O_T(\lambda^2(r))
	\end{equation}
	and
	\begin{equation}\label{eq:mod-law-global}
		|\Omega_t(h)-\mathcal L(t,h)|\leq C_T\lambda^2(h) .
	\end{equation}
	Consequently, for every $t\in[0,T]$, one has that
	\begin{equation}\label{eq:mod-iff}
		\partial D_t^\varepsilon\in C^{1,\mathrm{Dini}}\quad\Longleftrightarrow\quad
		t\in2\pi\Z\quad\text{or}\quad D_Q\in\mathcal M_1 .
	\end{equation}
\end{proposition}
We   prove this proposition in Section \ref{sec:scale-arc}, after establishing stronger bounds on the remainder $Z$.

\subsubsection{The weighted estimate for the remainder}\label{sec:scale-weight}

Throughout this section, for $0<r\leq\delta$, we use the short-hand notations
\begin{equation*}
	A_r=[r/e,r],\qquad |f|_r=\norm{f}_{L^\infty(A_r)},\qquad [f]_r=r^\beta[f]_{C^\beta(A_r)}.
\end{equation*}
We will only apply them to radial functions and to the even and odd parts of functions defined on the marked arc, so that their restrictions to the positive annulus $A_r$ determine their behavior on both sides of the mark.

The bound $|Z_{\mathrm e}|_r\lesssim\lambda(r)$, established in Section \ref{sec:mapping}, cannot distinguish a Dini modulus from a non-Dini one by itself, since
\begin{equation*}
	\int_0^\delta\lambda(r)\,\frac{dr}r=\infty.
\end{equation*}
The stronger bound of order $\lambda^2(r)$ gives an error which is integrable against $dr/r$. As in Section \ref{subsec:spaces}, the odd part requires one additional power of $\lambda$, because it enters the far field through an integration against $dr/r$. Indeed, one has that
\begin{equation*}
	\int_0^r\lambda^3(u)\,\frac{du}{u}=\frac12\lambda^2(r).
\end{equation*}

\begin{lemma}[Propagation of the weighted remainder bounds]\label{lem:mod-strong}
	Assume \eqref{eq:mod-ass} and $0<\varepsilon\leq\varepsilon_0(T)$. Then, uniformly on $[0,T]$, the remainder $Z(t)$ of the solution constructed in Proposition \ref{prop:finite-horizon} with initial data $X_0^\varepsilon$ satisfies
	\begin{equation}\label{eq:mod-strong}
		|Z_{\mathrm e}(t)|_r\leq C_T\lambda^2(r),\qquad [Z_{\mathrm e}(t)]_r+|Z_{\mathrm o}(t)|_r+[Z_{\mathrm o}(t)]_r\leq C_T\lambda^3(r),\qquad 0<r\leq\delta.
	\end{equation}
\end{lemma}

We prove the lemma at the end of this subsection, by employing the truncated weights introduced below, as well as the estimates on the far-field correction and on the local interactions which are established in Lemmas \ref{lem:dini-far} and \ref{lem:dini-local}, respectively.

\paragraph{\bf Truncation of the weights.}
We write
\begin{equation*}
	H_r(Z)=\frac{|Z_{\mathrm e}|_r}{\lambda(r)}+\frac{[Z_{\mathrm e}]_r+|Z_{\mathrm o}|_r+[Z_{\mathrm o}]_r}{\lambda^2(r)} .
\end{equation*}
The solution constructed in Proposition \ref{prop:finite-horizon} satisfies
\begin{equation*}
	\sup_{0<r\leq\delta}H_r(Z(t))\leq\norm{Z(t)}_{\mathcal Z}.
\end{equation*}
The desired estimate \eqref{eq:mod-strong} is equivalent to
\begin{equation*}
	\sup_{0\leq t\leq T}P_\infty(Z(t))<\infty,
\end{equation*}
where we have denoted
\begin{equation*}
	P_\infty(Z):=\sup_{0<r\leq\delta}L(r)H_r(Z).
\end{equation*}
Since $L(r)\to\infty$ as $r\downarrow0$, the bound in $\mathcal Z$ does not imply that $P_\infty(Z(t))$ is finite. For instance, the function defined by
\begin{equation*}
	Z_{\mathrm e}(r)=\lambda(r)v,\qquad Z_{\mathrm o}(r)=0
\end{equation*}
near zero, with $|v|=1$ and a smooth cutoff away from zero, is an element of $\mathcal Z$, since $r\lambda'(r)=\lambda^2(r)$. Yet, it holds that $H_r(Z)\geq1$, for all sufficiently small $r$. Therefore, we cannot apply $P_\infty$ directly to the integral equation satisfied by $Z$.

To overcome this issue, for any $N\geq1$, we only truncate the additional factor by setting
\begin{equation*}
	m_N(r)=\min\{N,L(r)\},\qquad P_N(Z)=\sup_{0<r\leq\delta}m_N(r)H_r(Z).
\end{equation*}
Thus, all radii are retained. For $r\geq e^{-N}$, the full weight is already attained, whereas, at smaller radii, one has that $m_N(r)H_r(Z)=NH_r(Z)$. In particular, it holds that
\begin{equation*}
	|P_N(Z)-P_N(\widetilde Z)|\leq P_N(Z-\widetilde Z)\leq N\norm{Z-\widetilde Z}_{\mathcal Z}.
\end{equation*}
For each fixed $N$, this justifies the application of $P_N$ to the integral equation in $\mathcal Z$. In order to pass to the full weight, we need a bound which is independent of $N$.

To that end, we set
\begin{equation*}
	\lambda_{1,N}(r)=\frac{\lambda(r)}{m_N(r)}\qquad\text{and}\qquad \lambda_{2,N}(r)=\frac{\lambda^2(r)}{m_N(r)}=\lambda(r)\lambda_{1,N}(r).
\end{equation*}
Then, these functions replace the weights $\lambda$ and $\lambda^2$ of \eqref{eq:Zspace}, in the sense that
\begin{equation*}
	P_N(Z)=\sup_{0<r\leq\delta}\left(\frac{|Z_{\mathrm e}|_r}{\lambda_{1,N}(r)}+\frac{[Z_{\mathrm e}]_r+|Z_{\mathrm o}|_r+[Z_{\mathrm o}]_r}{\lambda_{2,N}(r)}\right).
\end{equation*}
In what follows, $X=(W,U,Z)$ belongs to the ball \eqref{ball-closed} and, for a fixed radius $r$, we write
\begin{equation*}
	\lambda=\lambda(r),\qquad \lambda_1=\lambda_{1,N}(r),\qquad \lambda_2=\lambda_{2,N}(r),\qquad \mathcal P=1+P_N(Z).
\end{equation*}
All the constants below are independent of $N$, $r$ and $X$. We have that
\begin{equation}\label{eq:mod-weight}
	\lambda^2\leq\lambda_1\leq\lambda,\qquad \lambda^3\leq\lambda_2\leq\lambda^2,\qquad \int_0^r\lambda_{2,N}(u)\,\frac{du}{u}\leq\lambda_{1,N}(r).
\end{equation}
The integral estimate above converts the odd error in the far field into a term of size $\lambda_{1,N}(r)$, exactly as the identity $\int_0^r\lambda^2(u)\,du/u=\lambda(r)$ does for the original weights. Indeed, since $m_N(u)\geq m_N(r)$ for $u\leq r$, it holds that
\begin{equation*}
	\int_0^r\frac{\lambda^2(u)}{m_N(u)}\,\frac{du}{u}\leq\frac1{m_N(r)}\int_0^r\lambda^2(u)\,\frac{du}{u}=\lambda_{1,N}(r).
\end{equation*}
Moreover, since $\lambda_{1,N}=\max\{\lambda/N,\lambda^2\}$, both weights are nondecreasing, and we have that
\begin{equation*}
	\lambda_1^2\leq\lambda\lambda_1=\lambda_2.
\end{equation*}
Finally, the weights are comparable on moderate ranges. More precisely, for any $0<u\leq\delta$, it follows from \eqref{eq:moderate} that
\begin{equation*}
	|\log(u/r)|\leq\frac{L(r)}2\quad\Longrightarrow\quad\frac23\leq\frac{\lambda(u)}{\lambda(r)}\leq2\quad\Longrightarrow\quad\lambda_{k,N}(u)\asymp\lambda_{k,N}(r),\qquad k=1,2,
\end{equation*}
where the implicit constants are independent of $N$.

The main step of the proof of Lemma \ref{lem:mod-strong} consists in establishing that
\begin{equation}\label{eq:mod-tame}
	P_N(F_Z(X))\leq C(1+P_N(Z)).
\end{equation}
To that end, we choose $r_*$ as in Lemma \ref{lem:map-local}. For $r\geq r_*$, the factor $m_N(r)$ is at most $L(r_*)$, so that the contribution of these radii to \eqref{eq:mod-tame} is bounded by
\begin{equation*}
	L(r_*)\norm{F_Z(X)}_{\mathcal Z}\leq C,
\end{equation*}
by Proposition \ref{prop:Vdirect-map}. The small radii are controlled by the following two lemmas.

\begin{lemma}[Far-field correction]\label{lem:dini-far}
	For any $0<r\leq r_*$ and every $N\geq1$, it holds that
	\begin{equation}\label{eq:mod-corr}
		|\mathcal C_{\far,X}|_r\leq C(1+P_N(Z))\lambda_{1,N}(r),\qquad [\mathcal C_{\far,X}]_r\leq C(1+P_N(Z))\lambda_{2,N}(r).
	\end{equation}
\end{lemma}

\begin{proof}
	Let $0<u\leq r_*$ and set $p=Q(u)$. We use the secant structure \eqref{eq:secant-structure}--\eqref{eq:secant-errors}, where the odd quantities are now estimated with the truncated weights, while the even ones keep their original bounds
	\begin{equation*}
		|\sigma_w(u)|+|\sigma_m(u)|\leq C\lambda(u),
	\end{equation*}
	from \eqref{eq:secant-error-bounds}. By \eqref{eq:mod-ass}, the leading odd part satisfies
	\begin{equation*}
		|a(u)U(p)|\leq C\lambda^2(u)\leq C\lambda_{1,N}(u),
	\end{equation*}
	whereas the definition of $P_N$ gives that
	\begin{equation*}
		|e_w(u)|=|Z_{\mathrm o}(u)|\leq P_N(Z)\lambda_{2,N}(u).
	\end{equation*}
	Furthermore, the chain rule and \eqref{eq:mod-ass} give that
	\begin{equation*}
		\big|\widehat{\partial}_s\big(aU(Q)\big)(s)\big|\leq C\lambda^3(s)\leq C\lambda_{2,N}(s).
	\end{equation*}
	Thus, integrating from $ut$ to $u$, averaging over $0<t<1$ and using the monotonicity of $\lambda_{2,N}$, we obtain from \eqref{eq:secant-errors} that
	\begin{equation*}
		|e_m(u)|\leq C\lambda_{2,N}(u)\int_0^1|\log t|\,dt+P_N(Z)\int_0^1\lambda_{2,N}(ut)\,dt\leq C\mathcal P\lambda_{2,N}(u).
	\end{equation*}

	Next, we insert these bounds in the expression \eqref{eq:EX-formula} of the residual $E_X$. Since
	\begin{equation*}
		|\mathcal D|\geq c_0^2,\qquad |\overline W^2-\mathcal D|\leq C\lambda(u),\qquad |\mathcal N_0|\leq C|a(u)|\leq C\lambda_{1,N}(u)
	\end{equation*}
	and
	\begin{equation*}
		|\mathcal N_1|\leq|aU(p)|\,|\sigma_m|+|\sigma_w|\,|aU(p)|+|e_w|\,|m_{\mathrm e}|+|w_{\mathrm e}|\,|e_m|\leq C\lambda(u)\lambda_{1,N}(u)+C\mathcal P\lambda_{2,N}(u),
	\end{equation*}
	we deduce, by virtue of \eqref{eq:mod-weight} and the identity $\lambda\lambda_{1,N}=\lambda_{2,N}$, that
	\begin{equation*}
		|E_X(u)|\leq C\mathcal P\lambda_{2,N}(u),\qquad 0<u\leq r_*.
	\end{equation*}
	Therefore, by \eqref{eq:direct-M-T} and \eqref{eq:mod-weight}, it holds that
	\begin{equation*}
		|T_X(r)|\leq C\mathcal P\int_0^r\lambda_{2,N}(u)\,\frac{du}{u}\leq C\mathcal P\lambda_{1,N}(r),\qquad |\widehat{\partial}_r T_X(r)|=|E_X(r)|\leq C\mathcal P\lambda_{2,N}(r).
	\end{equation*}

	As for the secant jump $\Delta m=m_+-m_-=2aU(p)+2e_m$, see \eqref{eq:jump-identities}, we have that
	\begin{equation*}
		|\Delta m|\leq C\mathcal P\lambda_{1,N}
		\qquad\text{and}\qquad
		|\widehat{\partial}_r\Delta m|=2|e_w-e_m|\leq C\mathcal P\lambda_{2,N}.
	\end{equation*}
	Hence, \eqref{eq:direct-F-segment} gives that $|F_X|\leq C\mathcal P\lambda_{1,N}$. On the other hand, in \eqref{eq:direct-F-derivative-identity}, the first term is bounded by $C\mathcal P\lambda_{2,N}$, whereas the second one, which contains the product of $\widehat{\partial}_r m_-$ with $\Delta m$, is bounded by
	\begin{equation*}
		C\lambda\cdot\mathcal P\lambda_{1,N}=C\mathcal P\lambda_{2,N},
	\end{equation*}
	where we have used the original bound $|\widehat{\partial}_r m_-|\leq C\lambda$ from \eqref{eq:jump-bounds}. Thus, we find that
	\begin{equation*}
		|\widehat{\partial}_r F_X|\leq C\mathcal P\lambda_{2,N}.
	\end{equation*}
	All in all, by \eqref{eq:direct-B-remainder}, the correction $\mathcal C_{\far,X}$ has size $C\mathcal P\lambda_{1,N}$ and a logarithmic derivative bounded by $C\mathcal P\lambda_{2,N}$. Finally, the mean value theorem on $A_r$, see \eqref{eq:annular-derivative}, gives that
	\begin{equation*}
		[g]_r\leq C\sup_{u\in A_r}|ug'(u)|,
	\end{equation*}
	for any differentiable function $g$ on $A_r$. Applying this to the correction proves \eqref{eq:mod-corr}, which concludes the proof of the lemma.
\end{proof}

\begin{lemma}[Local interactions with truncated weights]\label{lem:dini-local}
	For $X$ in \eqref{ball-closed}, $N\geq1$, $0<r\leq r_*$ and $\epsilon=\pm1$, let $J_\epsilon=\epsilon[e^{-1},1]$. Then, it holds that
	\begin{equation}\label{eq:mod-local}
		\norm{\mathcal E_X^j(r\,\cdot)}_{C^\beta(J_\epsilon)}\leq C(1+P_N(Z))\lambda_{2,N}(r),\qquad j=W,U,Z .
	\end{equation}
\end{lemma}

\begin{proof}
We follow the proof of Lemma \ref{lem:map-local}, with the same notation, and we only indicate where the weights improve. To that end, we fix $r$, $\xi\in J_\epsilon$ and $p=Q(r)$, and we evaluate $W$, $U$ and their derivatives at $p$. As in Lemma \ref{lem:map-local}, we set
	\begin{equation*}
		P_r(y)=w_X(ry),\qquad P_r^j(y)=w_X^j(ry),\qquad Y_r(y)=r^{-1}C_X(ry,0),\qquad D_r=(-\pi/r,\pi/r),
	\end{equation*}
	and we use the abbreviations $\lambda$, $\lambda_1$, $\lambda_2$ and $\mathcal P$ introduced before \eqref{eq:mod-weight}.

\paragraph{\bf The three densities.}
	On the moderate region
	\begin{equation*}
		M_r=\{y:\sqrt r\leq|y|\leq r^{-1/2}\},
	\end{equation*}
	the cutoff is equal to one at $ry$. We write
	\begin{equation*}
		\ell(y)=1+|\log|y||,\qquad q_r(y)=Q(r|y|)-Q(r).
	\end{equation*}
	Recall that, in \eqref{eq:local-source-expansions}, the three leading terms are given by \eqref{eq:leading-densities}, that is
	\begin{equation*}
		f_r^W(y)=-a(r)W_p\log|y|,\qquad f_r^U(y)=a(r)\sgn(y)U,\qquad f_r^Z(y)=0 .
	\end{equation*}
	We claim that the densities and their errors \eqref{eq:density-errors} satisfy
	\begin{equation}\label{eq:dini-sources}
		\begin{aligned}
			|f_r^j(y)|&\leq C\lambda_1\ell(y), &\qquad |e_r^j(y)|&\leq C\mathcal P\lambda_2\ell(y)^2 &&(y\in M_r),
			\\
			\norm{f_r^j}_{C^\beta(J_1)}&\leq C\lambda_1, &\qquad \norm{e_r^j}_{C^\beta(J_1)}&\leq C\mathcal P\lambda_2 .
		\end{aligned}
	\end{equation}
	In the second line above, $J_1$ is any fixed compact interval of one sign away from zero, the constants are allowed to depend on $J_1$, and $r$ is small enough so that $J_1\subset M_r$.

	The bounds on $f_r^j$ follow from the estimate $|a|\leq C\lambda^2\leq C\lambda_1$. For the $W$ term, we integrate
	\begin{equation*}
		q_r(y)=-\int_0^{\log|y|}a(re^s)\,ds.
	\end{equation*}
	By \eqref{eq:moderate}, the weights are comparable along the entire integration segment. Hence, using \eqref{eq:mod-ass} once for $a$ and once for its logarithmic derivative gives that
	\begin{equation*}
		|q_r(y)|\leq C\lambda_1|\log|y||,\qquad |q_r(y)+a(r)\log|y||\leq C\lambda_2|\log|y||^2 .
	\end{equation*}
	Then, Taylor's formula and the bound $\lambda_1^2\leq\lambda_2$ give the value bound for $e_r^W$. In order to estimate the seminorm, we differentiate the exact difference, which gives that
	\begin{equation*}
		y\partial_y e_r^W(y)=-\big[a(r|y|)-a(r)\big]W_p(Q(r|y|))-a(r)\big[W_p(Q(r|y|))-W_p(p)\big].
	\end{equation*}
	On $J_1$, this is of order $O(\lambda_2+\lambda_1^2)=O(\lambda_2)$, by only using that $W\in C^2(I)$. For the $U$ term, the error is given by
	\begin{equation*}
		e_r^U(y)=\sgn(y)\big[a(r|y|)U(Q(r|y|))-a(r)U(p)\big],
	\end{equation*}
	and the bound $|\widehat{\partial}_u(aU(Q))(u)|\leq C\lambda_{2,N}(u)$, which was proved in Lemma \ref{lem:dini-far}, yields a value bound $C\lambda_2|\log|y||$ and a derivative bound $C\lambda_2$ on $J_1$.

	For the $Z$ term, we have that
	\begin{equation*}
		e_r^Z(y)=Z_{\mathrm e}(r|y|)-Z_{\mathrm e}(r)+\sgn(y)Z_{\mathrm o}(r|y|).
	\end{equation*}
	Let us introduce
	\begin{equation*}
		k=\max\{1,\lceil|\log|y||\rceil\},\qquad r_j=r\exp\left(\frac{j}{k}\log|y|\right),\qquad 0\leq j\leq k.
	\end{equation*}
	Then, we have that $r_0=r$, $r_k=r|y|$ and
	\begin{equation*}
		|\log(r_{j+1}/r_j)|\leq 1.
	\end{equation*}
	Therefore, setting $u_j=\max\{r_j,r_{j+1}\}$, it holds that $r_j,r_{j+1}\in A_{u_j}$. Hence, by the definition of $P_N$ and the comparability of the weights on $M_r$, we find that
	\begin{equation*}
		|Z_{\mathrm e}(r_{j+1})-Z_{\mathrm e}(r_j)|\leq[Z_{\mathrm e}]_{u_j}\left(\frac{|r_{j+1}-r_j|}{u_j}\right)^\beta\leq P_N(Z)\lambda_{2,N}(u_j)\leq C\mathcal P\lambda_2.
	\end{equation*}
	Consequently, we obtain that
	\begin{equation*}
		|e_r^Z(y)|\leq\sum_{j=0}^{k-1}|Z_{\mathrm e}(r_{j+1})-Z_{\mathrm e}(r_j)|+|Z_{\mathrm o}(r|y|)|\leq C\mathcal P\lambda_2(k+1)\leq C\mathcal P\lambda_2\ell(y).
	\end{equation*}
	Now, let $y,y'\in J_1$ and set
	\begin{equation*}
		u=r\max\{|y|,|y'|\}.
	\end{equation*}
	Since $J_1$ is a compact interval of fixed sign away from zero, we have that $u\asymp r$ and $\lambda_{2,N}(u)\asymp\lambda_2$. If
	\begin{equation*}
		\frac{\max\{|y|,|y'|\}}{\min\{|y|,|y'|\}}\leq e,
	\end{equation*}
	then $r|y|,r|y'|\in A_u$, whence
	\begin{equation*}
		|e_r^Z(y)-e_r^Z(y')|\leq\big([Z_{\mathrm e}]_u+[Z_{\mathrm o}]_u\big)\left(\frac{r|y-y'|}{u}\right)^\beta\leq C\mathcal P\lambda_2|y-y'|^\beta.
	\end{equation*}
	Otherwise, it holds that
	\begin{equation*}
		|y-y'|\geq(e-1)\inf_{z\in J_1}|z|>0.
	\end{equation*}
	Thus, since $\sup_{y\in J_1}\ell(y)\leq C_{J_1}$, the value estimate gives that
	\begin{equation*}
		|e_r^Z(y)-e_r^Z(y')|\leq C_{J_1}\mathcal P\lambda_2\leq C_{J_1,\beta}\mathcal P\lambda_2|y-y'|^\beta.
	\end{equation*}
	All in all, we have shown that
	\begin{equation*}
		|e_r^Z(y)|\leq C\mathcal P\lambda_2\ell(y),\qquad \norm{e_r^Z}_{C^\beta(J_1)}\leq C\mathcal P\lambda_2,
	\end{equation*}
	which completes the proof of \eqref{eq:dini-sources}.

\paragraph{\bf Comparison at the singularity.}
	Recall the kernels \eqref{eq:Hr} and \eqref{eq:flat}, namely
	\begin{equation*}
		\begin{aligned}
			\mathsf H_r(\xi,y)&=\K\big(Y_r(\xi)-Y_r(y)\big)-\mathbf1_{\{|y|>|\xi|\}}\K\big(-Y_r(y)\big),
			\\
			\mathsf H_0(\xi,y)&=\K(W)\left(\frac1{\xi-y}+\frac{\mathbf1_{\{|y|>|\xi|\}}}y\right).
		\end{aligned}
	\end{equation*}
	For any complex-valued function $g$, we set
	\begin{equation*}
		N[g](\xi,y)=\operatorname{Im}\Big(P_r(\xi)\overline{g(y)-g(\xi)}\Big).
	\end{equation*}
	Thus, we have that $\mathcal N_r^j=N[P_r^j]$ and $n_0^j=N[f_r^j]$, while $\mathcal N_r^j-n_0^j=N[e_r^j]$ on $M_r$, see \eqref{eq:N-n0}. We now consider
	\begin{equation*}
		\mathcal R_{r,X}^j=\int_{D_r}\mathsf H_r\mathcal N_r^j\,dy-\int_\R\mathsf H_0 n_0^j\,dy .
	\end{equation*}
	We localize the direct pole with the even cutoff $\rho(\xi-y)$ from the proof of Lemma \ref{lem:map-local}. On its support, both variables belong to $J_{1,\epsilon}=\epsilon[e^{-1}/2,2]$. Then, setting
	\begin{equation*}
		m_r(\xi,y)=\int_0^1P_r\big(y+s(\xi-y)\big)\,ds,
	\end{equation*}
	the original estimate \eqref{eq:local-chord-freezing} gives that $\norm{P_r-W}_{C^\beta(J_{1,\epsilon})}\leq C\lambda$, and averaging gives the same bound for $m_r-W$ in the joint norm. Consequently, the coefficients of \eqref{eq:local-Cauchy-comparison} satisfy
	\begin{equation*}
		\norm{A_r-A_r^0}_{C^\beta}\leq C\lambda,\qquad \norm{A_r}_{C^\beta}\leq C .
	\end{equation*}
	Indeed, the two coefficients share the factor $z\mapsto\operatorname{Im}(P_r(\xi)\overline z)$, and they only differ by $\K(m_r)-\K(W)$, where the segment joining $m_r$ to $W$ stays away from zero, for small values of $r$. Therefore, Lemma \ref{lem:local-Cauchy} and \eqref{eq:dini-sources} give that
	\begin{equation*}
		\norm{T_{A_r-A_r^0}f_r^j+T_{A_r}e_r^j}_{C^\beta(J_\epsilon)}\leq C(\lambda\lambda_1+\mathcal P\lambda_2)\leq C\mathcal P\lambda_2 .
	\end{equation*}
	Note that the first term in the left-hand side above vanishes for $U$ and $Z$, because their leading densities are constant on $J_{1,\epsilon}$.

\paragraph{\bf Regular terms and moving integration domains.}
	We use the notation $\norm{\cdot}_\beta$ for the $C^\beta$ norm in the variable $\xi\in J_\epsilon$. By the product estimate, \eqref{eq:dini-sources} and the original bound $\norm{P_r}_\beta\leq C$, it holds that
	\begin{equation*}
		\norm{n_0^j}_\beta\leq C\lambda_1\ell(y),\qquad \norm{\mathcal N_r^j-n_0^j}_\beta\leq C\mathcal P\lambda_2\ell(y)^2 .
	\end{equation*}
	Now, we fix a small number $\kappa>0$, as in the proof of Lemma \ref{lem:map-local}. On $M_r$, for $|y|<\kappa$ or $|y|>\kappa^{-1}$, the indicator is constant in $\xi$. Then, setting
	\begin{equation*}
		b_*(y)=\min\{1,|y|^{-2}\},
	\end{equation*}
	the geometric bounds which lead to \eqref{eq:local-error-majorants} give that
	\begin{equation*}
		\norm{\mathsf H_r}_\beta\leq Cb_*(y),\qquad \norm{\mathsf H_r-\mathsf H_0}_\beta\leq C\lambda\ell(y)b_*(y).
	\end{equation*}
	For small values of $|y|$, the direct chord is separated from zero. For large values of $|y|$, we retain the difference of the kernels as the single expression
	\begin{equation*}
		\int_0^1D\K(-ym+s v)[v]\,ds,\qquad m=\frac{Y_r(y)}y,\quad v=Y_r(\xi).
	\end{equation*}
	The interpolation from $(m,v)$ to $(W,\xi W)$ stays in the region $\{|-ym+s v|\geq c|y|\}$, since $m$ and $W$ lie in the fixed disk about $e_1$ given by the geometric bounds, and $v$ is bounded. Moreover, differentiating up to order two in $(m,v)$ preserves the bound $C|y|^{-2}$, by homogeneity. Thus, the mean value formula and \eqref{eq:local-chord-freezing} give the preceding difference estimate. Consequently, we obtain that
	\begin{equation*}
		\norm{(\mathsf H_r-\mathsf H_0)n_0^j+\mathsf H_r(\mathcal N_r^j-n_0^j)}_\beta\leq C(\lambda\lambda_1+\mathcal P\lambda_2)\ell(y)^2b_*(y)\leq C\mathcal P\lambda_2\ell(y)^2b_*(y).
	\end{equation*}
	It is readily seen that this majorant is integrable, with an integral bounded by $C\mathcal P\lambda_2$.

	On the region $\kappa\leq|y|\leq\kappa^{-1}$, the direct term multiplied by $1-\rho(\xi-y)$ satisfies the same two geometric bounds, where $b_*$ and $\ell$ are replaced by constants. As for the basepoint term, we write that
	\begin{equation*}
		\mathcal B^j_r(\xi,y)=\K(-Y_r(y))\big(\mathcal N_r^j-n_0^j\big)+\big[\K(-Y_r(y))-\K(-yW)\big]n_0^j .
	\end{equation*}
	Then, the chord bound and the same comparison give that $\norm{\mathcal B^j_r}_\beta\leq C\mathcal P\lambda_2$. Furthermore, the sets $\{|y|>|\xi|\}$ and $\{|y|>|\xi'|\}$ differ on a set of measure at most $2|\xi-\xi'|$. Hence, integrating the increment of $\mathcal B^j_r$ on the common part and its value bound on the symmetric difference gives the bound
	\begin{equation*}
		C\mathcal P\lambda_2\big(|\xi-\xi'|^\beta+|\xi-\xi'|\big)\leq C\mathcal P\lambda_2|\xi-\xi'|^\beta.
	\end{equation*}

	\paragraph{\bf Tails and subtraction of the leading term.}
	Outside $M_r$, we use the original bounded densities in the exact integral and the bound $C\lambda\ell(y)$ in the flat one. Then, the two tails together have a norm which is bounded by
	\begin{equation*}
		C\left(\int_0^{\sqrt r}+\int_{1/\sqrt r}^\infty\right)\big(1+\lambda\ell(y)\big)b_*(y)\,dy\leq C\sqrt r\leq C\lambda^3\leq C\lambda_2,
	\end{equation*}
	where the bound on $\sqrt r$ follows from the boundedness of the function $x\mapsto e^{-x/2}x^3$, for $x=\log(1/r)\geq L(\delta)$. Thus, we have proved that
	\begin{equation*}
		\norm{\mathcal R_{r,X}^j}_\beta\leq C\mathcal P\lambda_2.
	\end{equation*}

	Finally, the flat integrals for $U$ and $Z$ vanish by the moment identities \eqref{eq:flat-moments}, so that $\mathcal E^j_X(r\xi)=\mathcal R^j_{r,X}(\xi)$, for $j=U,Z$. For $W$, the identity \eqref{eq:EW-cancel} gives that
	\begin{equation*}
		\mathcal E_X^W(r\xi)-\mathcal R_{r,X}^W(\xi)=\epsilon a(r)\frac{\pi^2}{2}\K(W)\operatorname{Im}\Big((P_r(\xi)-W)\overline{W_p}\Big)+\epsilon\big[g(r)-g(r|\xi|)\big],
	\end{equation*}
	where we have set
	\begin{equation*}
		g(u)=a(u)\mathfrak A(W)(Q(u)).
	\end{equation*}
	The first term in the right-hand side above costs $C\lambda_1\lambda=C\lambda_2$. As for the second term, the logarithmic derivative
	\begin{equation*}
		\widehat{\partial}_u g=(\widehat{\partial}_u a)\mathfrak A(W)(Q)-a^2(\mathfrak A(W))_p(Q)
	\end{equation*}
	is bounded by $C\lambda^3\leq C\lambda_2$ on $A_r$, by \eqref{eq:map-A-Lipschitz}. Therefore, the mean value theorem on $J_\epsilon$ bounds both its value and its seminorm by $C\lambda_2$. This proves \eqref{eq:mod-local} and completes the proof of the lemma.
\end{proof}

\begin{proof}[Proof of Lemma \ref{lem:mod-strong}]
	Recall that the contribution of the radii $r\geq r_*$ to \eqref{eq:mod-tame} has already been controlled above. We first complete the proof of \eqref{eq:mod-tame}, and we then turn to the initial data and to the propagation of the bounds in time.

	\paragraph{\bf Proof of \eqref{eq:mod-tame}.}
	Let $0<r\leq r_*$. For convenience of notation, we write
	\begin{equation*}
		B=B_{\far,X},\qquad C_*=\mathcal C_{\far,X},\qquad \widetilde W=W(Q),\qquad \widetilde U=U(Q).
	\end{equation*}
	On $A_r$, the two parity components of \eqref{eq:FZ-inner} are given by
	\begin{equation*}
		\begin{aligned}
			(F_Z)_{\mathrm e}&=B[Z_{\mathrm e}]+C_*[\widetilde W]+(\mathcal E_X)_{\mathrm e},
			\\
			(F_Z)_{\mathrm o}&=B[Z_{\mathrm o}]+aC_*[\widetilde U]+(\mathcal E_X)_{\mathrm o}.
		\end{aligned}
	\end{equation*}
	The original bounds on the factors, which are recorded in the proof of Proposition \ref{prop:Vdirect-map}, give that
	\begin{equation*}
		|B|_r+|\widetilde W|_r+|\widetilde U|_r\leq C
		\qquad\text{and}\qquad
		[B]_r+[\widetilde W]_r+[\widetilde U]_r\leq C\lambda.
	\end{equation*}
	Moreover, by the definition of $P_N$, it holds that
	\begin{equation*}
		|Z_{\mathrm e}|_r\leq P_N(Z)\lambda_1
		\qquad\text{and}\qquad
		[Z_{\mathrm e}]_r+|Z_{\mathrm o}|_r+[Z_{\mathrm o}]_r\leq P_N(Z)\lambda_2.
	\end{equation*}
	For the even part, the two products have size $C\mathcal P\lambda_1$, by Lemma \ref{lem:dini-far} for the second one, and we have that
	\begin{equation*}
		\begin{aligned}
			\big[B[Z_{\mathrm e}]\big]_r&\leq|B|_r[Z_{\mathrm e}]_r+[B]_r|Z_{\mathrm e}|_r\leq C\mathcal P(\lambda_2+\lambda\lambda_1),
			\\
			\big[C_*[\widetilde W]\big]_r&\leq|C_*|_r[\widetilde W]_r+[C_*]_r|\widetilde W|_r\leq C\mathcal P(\lambda_1\lambda+\lambda_2).
		\end{aligned}
	\end{equation*}
	Since $\lambda\lambda_1=\lambda_2$, both are bounded by $C\mathcal P\lambda_2$. As for the odd part, the term $B[Z_{\mathrm o}]$ has a size and an oscillation which are bounded by $C\mathcal P\lambda_2$. Moreover, since
	\begin{equation*}
		|a|_r+[a]_r\leq C\lambda^2\leq C\lambda_1,
	\end{equation*}
	the original estimate $|C_*|_r+[C_*]_r\leq C\lambda$ bounds the remaining product by $C\lambda_1\lambda=C\lambda_2$, in size and oscillation. Finally, rescaling $\theta=r\xi$ in \eqref{eq:mod-local} gives a bound $C\mathcal P\lambda_2$ for the value and the rescaled seminorm of each parity component of $\mathcal E_X$. Thus, dividing by the respective weights and taking the supremum in $r$ gives \eqref{eq:mod-tame}.

	\paragraph{\bf Initial data.}
	On the inner plateau, \eqref{eq:Z0-near} gives, up to the fixed unit vectors $e_1$ and $e_2$, the initial remainders
	\begin{equation*}
		\cos\Theta_\varepsilon-1
		\qquad\text{and}\qquad
		r+(\sin\Theta_\varepsilon-\Theta_\varepsilon),
	\end{equation*}
	where $\Theta_\varepsilon=r+\varepsilon a(r)$. Their logarithmic derivatives are given by
	\begin{equation*}
		-\sin\Theta_\varepsilon\,\widehat{\partial}_r\Theta_\varepsilon
		\qquad\text{and}\qquad
		r+(\cos\Theta_\varepsilon-1)\widehat{\partial}_r\Theta_\varepsilon,
	\end{equation*}
	respectively. Thus, by \eqref{eq:mod-ass} and \eqref{eq:annular-derivative}, we obtain that
	\begin{equation*}
		\begin{aligned}
			|Z_{0,\mathrm e}|_r+[Z_{0,\mathrm e}]_r&\leq C(r+\lambda^4),
			\\
			|Z_{0,\mathrm o}|_r+[Z_{0,\mathrm o}]_r&\leq C(r+\lambda^6).
		\end{aligned}
	\end{equation*}
	Both right-hand sides above are bounded by $C\lambda^3$. Together with the fixed outer annuli, on which $Z_0$ is smooth, this gives that
	\begin{equation*}
		\sup_{N\geq1}P_N(Z_0)<\infty.
	\end{equation*}

	\paragraph{\bf Uniformity in time.}
	By \eqref{eq:rotation-covariance} and the invariance of $P_N$ under rotations of the values, the estimate \eqref{eq:mod-tame} holds along $X(t)$. Then, since $P_N$ is a continuous seminorm on $\mathcal Z$, the integral equation
	\begin{equation*}
		Z(t)=Z_0+\int_0^tF_Z(X(s))\,ds
	\end{equation*}
	gives that
	\begin{equation*}
		1+P_N(Z(t))\leq1+P_N(Z_0)+C\int_0^t\big(1+P_N(Z(s))\big)\,ds .
	\end{equation*}
	Therefore, Gr\"onwall's inequality yields that
	\begin{equation*}
		1+P_N(Z(t))\leq\Big(1+\sup_{M\geq1}P_M(Z_0)\Big)e^{CT}=:C_T .
	\end{equation*}
	Since the same solution $Z(t)$ occurs for every $N$, we may interchange the two suprema to obtain that
	\begin{equation*}
		\sup_{N\geq1}P_N(Z(t))=\sup_{0<r\leq\delta}\Big(\sup_{N\geq1}m_N(r)\Big)H_r(Z(t))=P_\infty(Z(t))\leq C_T.
	\end{equation*}
	This proves \eqref{eq:mod-strong} on the original interval $[0,T]$, thereby completing the proof of the lemma.
\end{proof}

\subsubsection{Passage to arclength and proof of Proposition \ref{thm:law}}\label{sec:scale-arc}

The diameter on the marked arc gives a lower bound for the full modulus, after a fixed change of scale. For the reverse bound, we must also control pairs whose distance from the mark is much larger than their separation. For labels separated by $k$, at a distance comparable to $r$ from the mark, the rescaled H\"older estimate supplies the factor $(k/r)^\beta$.

\begin{proof}[Proof of Proposition \ref{thm:law}]
	We first establish the local law \eqref{eq:mod-law-local}. Then, we compare the arclength with the label distance, which allows us to deduce the two-sided bound \eqref{eq:mod-law-global} and, finally, the criterion \eqref{eq:mod-iff}.

	\paragraph{\bf The local law \eqref{eq:mod-law-local}.}
	By \eqref{eq:inner}, \eqref{eq:mod-ass} and Lemma \ref{lem:mod-strong}, we have that
	\begin{equation*}
		|w(t,\epsilon r)-W(t,Q(r))|\leq C_T\lambda^2(r),\qquad 0<r\leq\delta/2.
	\end{equation*}
	Let us set
	\begin{equation*}
		n(t,p)=\frac{W(t,p)}{|W(t,p)|}.
	\end{equation*}
	Since $|w(t,\theta)|\geq c_T>0$ and $|W(t,p)|\geq c_T>0$, the elementary inequality
	\begin{equation*}
		\left|\frac{u}{|u|}-\frac{v}{|v|}\right|\leq\frac{2|u-v|}{\min\{|u|,|v|\}}
	\end{equation*}
	and the monotonicity of $\lambda$ yield that
	\begin{equation}\label{eq:two-dir-new}
		\sup_{0<|\theta|\leq r}\big|\tau(t,\theta)-n(t,Q(|\theta|))\big|\leq C_T\lambda^2(r).
	\end{equation}
	Next, we write $n(t,p)=e^{i\phi(t,p)}$, with the phase $\phi$ from Section \ref{sec:geometric-loss}. By continuity of $Q$ and $n$, together with \eqref{eq:tail-Q-new}, it holds that
	\begin{equation*}
		\overline{\{n(t,Q(|\theta|)):0<|\theta|\leq r\}}=n(t,I_r).
	\end{equation*}
	Moreover, by \eqref{eq:phase-derivative}, we have that
	\begin{equation*}
		\partial_p\phi(t,p)=\frac{2\varepsilon}{\pi|W(t,p)|^2}\sin\frac t2.
	\end{equation*}
	Thus, $\phi(t,\cdot)$ is monotone on $I_r$ and, by \eqref{eq:profile-nonvanishing}, its oscillation is less than $\pi$. Consequently, we find that
	\begin{equation*}
		\operatorname{diam}n(t,I_r)=\sup_{p,q\in I_r}2\left|\sin\frac{\phi(t,p)-\phi(t,q)}{2}\right|=2\sin\left(\frac{|\phi(t,\overline q(r))-\phi(t,\underline q(r))|}{2}\right)=\mathcal L(t,r).
	\end{equation*}
	On the other hand, by \eqref{eq:two-dir-new}, it holds that
	\begin{equation*}
		\Big||\tau(t,\theta)-\tau(t,\eta)|-|n(t,Q(|\theta|))-n(t,Q(|\eta|))|\Big|\leq2C_T\lambda^2(r),
	\end{equation*}
	for every $0<|\theta|,|\eta|\leq r$. Therefore, taking the supremum over $\theta$ and $\eta$ gives that
	\begin{equation*}
		\big|\mathscr O_\tau(t,r)-\mathcal L(t,r)\big|\leq2C_T\lambda^2(r),
	\end{equation*}
	which proves \eqref{eq:mod-law-local} for $r\leq\delta/2$. Larger values of $r$ are covered by increasing the constant.

	\paragraph{\bf Change of scale.}
	We claim that, for any fixed $c>0$, it holds that
	\begin{equation}\label{eq:mod-dilate}
		|\mathcal L(t,ch)-\mathcal L(t,h)|\leq C_{T,c}\lambda^2(h),\qquad ch,h\leq\delta.
	\end{equation}
	Indeed, by \eqref{eq:mod-ass} and the bound $\lambda(u)\leq C_c\lambda(h)$, for $u$ between $h$ and $ch$, we have that
	\begin{equation*}
		\int_{\min(h,ch)}^{\max(h,ch)}|a(u)|\,\frac{du}{u}\leq C_c\lambda^2(h) .
	\end{equation*}
	This bounds the displacement of each endpoint of the nested intervals $I_h$ and $I_{ch}$. Then, using \eqref{eq:profile-nonvanishing} in \eqref{eq:tail-angle-new} bounds the change of $L_Q$, and we conclude by observing, from \eqref{eq:mod-law}, that $\mathcal L$ is a $1$-Lipschitz function of $L_Q$.

	\paragraph{\bf Arclength and label distance.}
	By Lemma \ref{lem-geome-ball}, applied to $R_{-t/2}X(t)$, there are $0<m_T\leq M_T$ such that
	\begin{equation*}
		m_T\leq|w(t,\theta)|\leq M_T,
	\end{equation*}
	at all regular labels. Thus, integrating on each of the two connecting arcs and taking the smaller length yields that
	\begin{equation*}
		m_T\, d_\T(\theta,\eta)\leq d_{\partial D_t^\varepsilon}\big(\gamma(t,\theta),\gamma(t,\eta)\big)\leq M_T\, d_\T(\theta,\eta).
	\end{equation*}

	\paragraph{\bf Lower bound.}
	Labels with $0<|\theta|,|\eta|\leq h/(2M_T)$ are at an arclength distance at most $h$. Hence, \eqref{eq:mod-law-local} and \eqref{eq:mod-dilate} give that
	\begin{equation*}
		\Omega_t(h)\geq\mathscr O_\tau\big(t,h/(2M_T)\big)\geq\mathcal L(t,h)-C_T\lambda^2(h) .
	\end{equation*}

	\paragraph{\bf Upper bound.}
	Conversely, let $\theta,\eta\in\T\setminus\{0\}$ satisfy
	\begin{equation*}
		d_{\partial D_t^\varepsilon}\big(\gamma(t,\theta),\gamma(t,\eta)\big)\leq h.
	\end{equation*}
	The lower speed bound $|w(t,\cdot)|\geq m_T>0$ then gives that
	\begin{equation*}
		d_\T(\theta,\eta)\leq k,\qquad\text{where }k:=\frac{h}{m_T}.
	\end{equation*}
	If $k\geq\delta/4$, then $h$ is bounded from below, and the trivial bound $\Omega_t(h)\leq2$ suffices. Thus, we assume that $k<\delta/4$ and we distinguish three cases.

	\emph{Case 1: $\min\{|\theta|,|\eta|\}\leq2k$.} By the triangle inequality, we have that
	\begin{equation*}
		\max\{|\theta|,|\eta|\}\leq3k.
	\end{equation*}
	Therefore, using \eqref{eq:mod-law-local} and \eqref{eq:mod-dilate}, we obtain that
	\begin{equation*}
		|\tau(t,\theta)-\tau(t,\eta)|\leq\mathscr O_\tau(t,3k)\leq\mathcal L(t,3k)+C_T\lambda^2(3k)\leq\mathcal L(t,h)+C_T\lambda^2(h).
	\end{equation*}

	\emph{Case 2: $2k<\min\{|\theta|,|\eta|\}<\delta/4$.} Since $d_\T(\theta,\eta)\leq k$, the two labels have the same sign $\epsilon$ and they satisfy
	\begin{equation*}
		r:=\max\{|\theta|,|\eta|\}<\delta/2,\qquad \min\{|\theta|,|\eta|\}\geq r-k\geq\frac r2>\frac re.
	\end{equation*}
	In particular, both labels belong to the signed annulus $A_{r,\epsilon}$, on which the reconstruction formula reads
	\begin{equation*}
		w(t,\epsilon u)=W(t,Q(u))+\epsilon a(u)U(t,Q(u))+Z_{\mathrm e}(t,u)+\epsilon Z_{\mathrm o}(t,u).
	\end{equation*}
	By the chain rule and \eqref{eq:mod-ass}, we have that
	\begin{equation*}
		\begin{aligned}
			\left|\widehat\partial_u W(t,Q(u))\right|&=|a(u)W_p(t,Q(u))|\leq C_T\lambda^2(u),
			\\
			\left|\widehat\partial_u\big(a(u)U(t,Q(u))\big)\right|&\leq C_T\big(|\widehat\partial_u a(u)|+|a(u)|^2\big)\leq C_T\lambda^3(u),
		\end{aligned}
	\end{equation*}
	where we have used that $\lambda^4(u)\leq\lambda^3(u)$. Moreover, for any differentiable function $f$ on $A_r$, the mean value theorem gives that
	\begin{equation*}
		r^\beta[f]_{C^\beta(A_r)}\leq C\sup_{u\in A_r}|\widehat\partial_u f(u)|.
	\end{equation*}
	Thus, combining these estimates with the weighted remainder bounds \eqref{eq:mod-strong}, namely
	\begin{equation*}
		[Z_{\mathrm e}(t)]_r+[Z_{\mathrm o}(t)]_r\leq C_T\lambda^3(r),
	\end{equation*}
	we infer that
	\begin{equation*}
		r^\beta[w(t)]_{C^\beta(A_{r,\epsilon})}\leq C_T\lambda^2(r).
	\end{equation*}
	Since $|w|\geq m_T$, a normalization yields that
	\begin{equation*}
		r^\beta[\tau(t)]_{C^\beta(A_{r,\epsilon})}\leq C_T\lambda^2(r),
	\end{equation*}
	whence
	\begin{equation*}
		|\tau(t,\theta)-\tau(t,\eta)|\leq C_T\lambda^2(r)\left(\frac{k}{r}\right)^\beta.
	\end{equation*}
	Now, if $r\leq\sqrt{k}$, then $L(r)\geq\frac12L(k)$ and $k/r<1$, so that
	\begin{equation*}
		\lambda^2(r)\left(\frac{k}{r}\right)^\beta\leq4\lambda^2(k).
	\end{equation*}
	Otherwise, if $r>\sqrt{k}$, then
	\begin{equation*}
		\lambda^2(r)\left(\frac{k}{r}\right)^\beta\leq k^{\beta/2}\leq C_\beta\lambda^2(k).
	\end{equation*}
	Therefore, using that $\lambda(k)\lesssim_T\lambda(h)$, we arrive at
	\begin{equation*}
		|\tau(t,\theta)-\tau(t,\eta)|\leq C_T\lambda^2(h).
	\end{equation*}

	\emph{Case 3: $\min\{|\theta|,|\eta|\}\geq\delta/4$.} The uniform regularity of the tangent away from the mark, given by \eqref{eq:reconstruction-bounds} and \eqref{eq:finite-horizon-bound}, yields that
	\begin{equation*}
		|\tau(t,\theta)-\tau(t,\eta)|\leq C_T\,d_\T(\theta,\eta)^\beta\leq C_Tk^\beta\leq C_T\lambda^2(h).
	\end{equation*}
	Note that this estimate also holds across the periodic seam.

	All in all, taking the supremum over all admissible pairs, we obtain that
	\begin{equation*}
		\Omega_t(h)\leq\mathcal L(t,h)+C_T\lambda^2(h),
	\end{equation*}
	which, combined with the lower bound, completes the proof of \eqref{eq:mod-law-global}.

	\paragraph{\bf The criterion \eqref{eq:mod-iff}.}
	By \eqref{eq:mod-ass}, $\int_0^r |a(u)|\,du/u\leq C\lambda(r)$.
	Thus $Q$ has a limit at zero, and Proposition \ref{prop:limiting-directions}
	gives a regular $C^1$ material parametrization across the marked point.
	The modulus $\Omega_t$ agrees with the full arclength modulus $\omega_\tau$.
	Indeed, simultaneous translation of both arclength coordinates preserves
	the shorter distance and approximates any pair by pairs of regular labels.

	We have that
	\begin{equation*}
		\mathcal J_1(\lambda^2)=\int_0^\delta\lambda^2(h)\,\frac{dh}{h}
		=\lambda(\delta)<\infty.
	\end{equation*}
	If $t\in2\pi\Z$, then $\mathcal L(t,h)=0$. Hence \eqref{eq:mod-law-global}
	gives $\Omega_t(h)\leq C_T\lambda^2(h)$ and
	$\partial D_t^\varepsilon\in C^{1,\mathrm{Dini}}$.

	If $t\notin2\pi\Z$, then \eqref{eq:phase-derivative} gives that
	\begin{equation*}
		L_Q(t,h)=\frac{2\varepsilon}{\pi}\left|\sin\frac t2\right|\int_{I_h}\frac{dp}{|W(t,p)|^2}.
	\end{equation*}
	Thus, using \eqref{eq:profile-nonvanishing} and the identity $|I_h|=D_Q(h)$, we obtain that
	\begin{equation*}
		c_{t,\varepsilon}D_Q(h)\leq L_Q(t,h)\leq C_{t,\varepsilon}D_Q(h),
	\end{equation*}
	for some $c_{t,\varepsilon}>0$. Moreover, since $L_Q(t,h)<\pi$, it holds that
	\begin{equation*}
		\frac2\pi L_Q(t,h)\leq\mathcal L(t,h)=2\sin\left(\frac{L_Q(t,h)}2\right)\leq L_Q(t,h).
	\end{equation*}
	Combining these estimates with \eqref{eq:mod-law-global} yields that
	\begin{equation}\label{eq:proof-lower}
		\begin{aligned}
			\Omega_t(h)&\leq C_{t,\varepsilon}D_Q(h)+C_T\lambda^2(h),
			\\
			c_{t,\varepsilon}D_Q(h)&\leq\Omega_t(h)+C_T\lambda^2(h).
		\end{aligned}
	\end{equation}
	Integrating \eqref{eq:proof-lower} against $dh/h$ and using that
	$\lambda^2\in\mathcal M_1$ gives
	\begin{equation*}
		\Omega_t\in\mathcal M_1\quad\Longleftrightarrow\quad D_Q\in\mathcal M_1 .
	\end{equation*}
	This proves \eqref{eq:mod-iff} and completes the proof of the proposition.
\end{proof}

\subsubsection{Construction of a profile with prescribed modulus}

In the variable $x=L(r)$, the hypothesis $\omega\notin\mathcal M_2$ becomes
\begin{equation*}
	\int_{L(\delta)}^\infty x\omega(e^{-x})\,dx=\infty.
\end{equation*}
In order to meet \eqref{eq:mod-ass}, we need a smooth minorant of $\omega(e^{-x})$ which is bounded by $x^{-2}$, with a corresponding derivative bound. The key point consists in preserving the divergent moment under both truncation and smoothing.

\begin{lemma}[Preservation of the divergent moment]\label{lem:mod-smooth}
	Let us set $x_0=L(\delta)$ and $m(x)=\omega(e^{-x})$. Under the assumption \eqref{eq:unified-hyp}, there exists a smooth nonnegative function $B$ on $[x_0,\infty)$, which vanishes on $[x_0,x_0+2]$, such that
	\begin{equation*}
		0\leq B(x)\leq f(x):=\min\{m(x),x^{-2}\},\qquad |B^{(k)}(x)|\leq C_k x^{-k}f(x)\quad(k\geq1),
	\end{equation*}
	and
	\begin{equation*}
		\int_{x_0}^\infty x B(x)\,dx=\infty .
	\end{equation*}
\end{lemma}

\begin{proof}
	For any nonincreasing nonnegative function $g$ and any $2^l\geq x_0$, one has that
	\begin{equation*}
		2^{2l}g(2^{l+1})\leq\int_{2^l}^{2^{l+1}}x g(x)\,dx\leq2\cdot 2^{2l}g(2^l).
	\end{equation*}
	The two dyadic sums differ by an index shift and a constant factor. Thus, it holds that
	\begin{equation*}
		\int_{x_0}^\infty x g(x)\,dx=\infty\quad\Longleftrightarrow\quad\sum_{2^l\geq x_0}2^{2l}g(2^l)=\infty.
	\end{equation*}
	Since $m$ is nonincreasing, we have that
	\begin{equation*}
		\int_{x_0}^\infty x m(x)\,dx=\mathcal J_2(\omega)=\infty .
	\end{equation*}
	Moreover, since $2^{2l}f(2^l)=\min\{2^{2l}m(2^l),1\}$, the series for $f$ either has infinitely many terms equal to one, or it agrees eventually with the divergent series for $m$. Hence, the moment of $f$ diverges as well. Note that $f$ is nonincreasing.

	Now, we choose a nonnegative function $\varrho\in C_c^\infty((1,2))$ of integral one, and a smooth cutoff $0\leq\varsigma\leq1$ which vanishes up to $x_0+2$ and is equal to one from $x_0+3$ onwards. Then, we set
	\begin{equation*}
		B(x)=\varsigma(x)\int_1^2\varrho(u)f(xu)\,du=\frac{\varsigma(x)}x\int_x^{2x}\varrho(y/x)f(y)\,dy .
	\end{equation*}
	The monotonicity of $f$ gives that $0\leq B(x)\leq f(x)$ everywhere, and that $B(x)\geq f(2x)$ for $x\geq x_0+3$. The substitution $z=2x$ shows that the latter lower bound still has a divergent moment.

	In order to justify all derivatives without differentiating $f$, we extend $\varrho$ by zero and we set
	\begin{equation*}
		K_0=\varrho,\qquad K_{k+1}(u)=-(k+1)K_k(u)-uK_k'(u).
	\end{equation*}
	By induction, it holds that
	\begin{equation*}
		\partial_x^k\big[x^{-1}\varrho(y/x)\big]=x^{-k-1}K_k(y/x).
	\end{equation*}
	The kernels $K_k$ are smooth and supported in $\{1<y/x<2\}$. Therefore, on any compact $x$-interval, the differentiation under the integral sign is justified by a common integrable majorant. Moreover, by monotonicity, the integral of the absolute value of these kernels against $f(y)$ is at most $C_k x^{-k}f(x)$. Finally, the derivatives of $\varsigma$ are supported on a fixed compact interval and obey the same estimate, after increasing $C_k$. This completes the proof of the lemma.
\end{proof}

\begin{lemma}[Control of the initial curve]\label{lem:scale-initial}
	Let $Q$ be an admissible profile, smooth away from zero, satisfying
	\begin{equation}\label{eq:mod-control}
		|a(r)|+r|a'(r)|\leq C\omega(r),\qquad 0<r\leq\delta.
	\end{equation}
	Then, the arclength parametrization constructed in Section \ref{Sec-closure} is smooth off the marked label and satisfies
	\begin{equation*}
		\norm{\gamma_0^\varepsilon-\gamma_{\mathrm{circ}}}_{C^{1,\omega}(\T)}\leq C\varepsilon .
	\end{equation*}
\end{lemma}

\begin{proof}
	We first establish the modulus of continuity of the functions $a$ and $b$, and we then deduce the estimates on the initial tangent and on the initial curve.

	\paragraph{\bf The modulus of $a$.}
	Let $0<u<r\leq\delta$ and set $h=r-u$. By concavity of $\omega$ and the fact that $\omega(0)=0$, we have that
	\begin{equation*}
		\omega(\sigma r)\geq\sigma\omega(r),\qquad 0\leq\sigma\leq1.
	\end{equation*}
	In particular, the function $\omega(s)/s$ is nonincreasing and $\omega(2s)\leq2\omega(s)$. If $h\geq r/2$, then \eqref{eq:mod-control} gives that
	\begin{equation*}
		|a(r)-a(u)|\leq C\big(\omega(r)+\omega(u)\big)\leq2C\omega(r)\leq2C\omega(2h)\leq4C\omega(h).
	\end{equation*}
	If $h<r/2$, then $u>r/2$, and hence
	\begin{equation*}
		|a(r)-a(u)|\leq\int_u^r|a'(s)|\,ds\leq C\int_u^r\frac{\omega(s)}{s}\,ds\leq2C\frac{h}{r}\omega(r)\leq2C\omega(h).
	\end{equation*}
	Consequently, we obtain that
	\begin{equation*}
		|a(r)-a(u)|\leq C\omega(|r-u|),\qquad 0<u,r\leq\delta.
	\end{equation*}

	\paragraph{\bf The modulus of $b$.}
	We recall that
	\begin{equation*}
		b(\theta)=
		\begin{cases}
			\sgn(\theta)a(|\theta|), & 0<|\theta|\leq\delta,
			\\
			0, & \theta=0\ \text{or}\ |\theta|>\delta,
		\end{cases}
	\end{equation*}
	and we claim that
	\begin{equation*}
		|b(\theta)-b(\eta)|\leq C\omega(d_\T(\theta,\eta)),\qquad \theta,\eta\in\T.
	\end{equation*}
	Indeed, for two labels of the same sign in the marked arc, this is the preceding estimate. For two labels of opposite signs in the marked arc, the monotonicity of $\omega$ gives that
	\begin{equation*}
		|b(\theta)-b(\eta)|\leq C\big(\omega(|\theta|)+\omega(|\eta|)\big)\leq2C\omega(|\theta|+|\eta|)=2C\omega(d_\T(\theta,\eta)),
	\end{equation*}
	while the estimate at $\theta=0$ follows directly from \eqref{eq:mod-control}. Finally, if only one label $\theta$ lies in the marked arc, we use that $a$ vanishes on $[\delta e^{-2},\delta]$, by \eqref{eq:Q}, to write that
	\begin{equation*}
		|b(\theta)-b(\eta)|=|a(|\theta|)-a(\delta)|\leq C\omega(\delta-|\theta|)\leq C\omega(d_\T(\theta,\eta)).
	\end{equation*}
	Therefore, introducing the norm
	\begin{equation*}
		\norm{f}_{C^\omega(\T)}:=\norm{f}_{L^\infty(\T)}+[f]_\omega,\qquad [f]_\omega:=\sup_{\theta\neq\eta}\frac{|f(\theta)-f(\eta)|}{\omega(d_\T(\theta,\eta))},
	\end{equation*}
	we have shown that $\norm{b}_{C^\omega(\T)}\leq C$.

	\paragraph{\bf The initial tangent.}
	Let $g$ and $\mu(\varepsilon)=O(\varepsilon)$ be constructed as in Section \ref{Sec-closure}, and let us set
	\begin{equation*}
		v=\varepsilon b+\mu(\varepsilon)g,\qquad w_0^\varepsilon(\theta)=e\big(\theta+v(\theta)\big).
	\end{equation*}
	By the definition of $\mu(\varepsilon)$ and the oddness of $v$, it holds that
	\begin{equation*}
		\int_\T\cos(\theta+v(\theta))\,d\theta=0,\qquad \int_\T\sin(\theta+v(\theta))\,d\theta=0,
	\end{equation*}
	whence
	\begin{equation*}
		\int_\T w_0^\varepsilon(\theta)\,d\theta=0,\qquad |w_0^\varepsilon(\theta)|=1.
	\end{equation*}
	By concavity, we also have that
	\begin{equation*}
		\omega(h)\geq\frac{h}{\pi}\omega(\pi),\qquad 0\leq h\leq\pi.
	\end{equation*}
	In particular, it holds that $C^1(\T)\hookrightarrow C^\omega(\T)$, and that
	\begin{equation*}
		\norm{v}_{C^\omega(\T)}\leq\varepsilon\norm{b}_{C^\omega(\T)}+|\mu(\varepsilon)|\norm{g}_{C^\omega(\T)}\leq C\varepsilon.
	\end{equation*}
	Now, we employ the identity
	\begin{equation*}
		w_0^\varepsilon(\theta)-e(\theta)=v(\theta)H(\theta),\qquad H(\theta)=\int_0^1e'\big(\theta+sv(\theta)\big)\,ds,
	\end{equation*}
	where $\norm{H}_{L^\infty}\leq1$. For periodic lifts such that $|\theta-\eta|=d_\T(\theta,\eta)=h$, it holds that
	\begin{equation*}
		\begin{aligned}
			|H(\theta)-H(\eta)|&\leq\norm{e''}_{L^\infty}\int_0^1\big(h+s|v(\theta)-v(\eta)|\big)\,ds
			\\
			&\leq C\big(h+[v]_\omega\,\omega(h)\big)\leq C(1+[v]_\omega)\,\omega(h).
		\end{aligned}
	\end{equation*}
	Consequently, we have that
	\begin{equation*}
		\norm{H}_{C^\omega(\T)}\leq C\big(1+\norm{v}_{C^\omega(\T)}\big)\leq C.
	\end{equation*}
	Then, the product estimate yields that
	\begin{equation*}
		[vH]_\omega\leq\norm{v}_{L^\infty}[H]_\omega+\norm{H}_{L^\infty}[v]_\omega\leq C\varepsilon,
	\end{equation*}
	which, together with the bound $\norm{vH}_{L^\infty}\leq C\varepsilon$, gives that
	\begin{equation*}
		\norm{w_0^\varepsilon-e}_{C^\omega(\T)}\leq C\varepsilon.
	\end{equation*}

	\paragraph{\bf The initial curve.}
	Finally, we define
	\begin{equation*}
		\gamma_0^\varepsilon(\theta)=\gamma_{\mathrm{circ}}(0)+\int_0^\theta w_0^\varepsilon(s)\,ds.
	\end{equation*}
	The zero-mean condition ensures its periodicity, whereas the identity $|w_0^\varepsilon|=1$ ensures that it is an arclength parametrization. Moreover, we have that
	\begin{equation*}
		\begin{aligned}
			\norm{\gamma_0^\varepsilon-\gamma_{\mathrm{circ}}}_{L^\infty}&\leq\pi\norm{w_0^\varepsilon-e}_{L^\infty},
			\\
			\norm{\partial_\theta\gamma_0^\varepsilon-\partial_\theta\gamma_{\mathrm{circ}}}_{C^\omega}&=\norm{w_0^\varepsilon-e}_{C^\omega},
		\end{aligned}
	\end{equation*}
	and it follows that
	\begin{equation*}
		\norm{\gamma_0^\varepsilon-\gamma_{\mathrm{circ}}}_{C^{1,\omega}(\T)}\leq C\varepsilon.
	\end{equation*}
	Since $Q$ is smooth away from zero and vanishes in a neighborhood of $\delta$, its associated function $b$ belongs to $C^\infty(\T\setminus\{0\})$. Therefore, we conclude that
	\begin{equation*}
		\gamma_0^\varepsilon\in C^{1,\omega}(\T)\cap C^{\infty}_{\mathrm{loc}}(\T\setminus\{0\}),
	\end{equation*}
	which completes the proof of the lemma.
\end{proof}

\subsection{Proof of Theorem~\ref{intro:dini}}\label{sec:scale-proof}

\paragraph{\bf Construction of the Dini profile.}
Let $B$ be the function given by Lemma \ref{lem:mod-smooth} and set
\begin{equation*}
	Q(r)=\int_{x_0}^{L(r)}B(x)\,dx,\qquad 0<r\leq\delta.
\end{equation*}
Since $B(x)\leq x^{-2}$, it holds that $0\leq Q(r)\leq x_0^{-1}<1$ and
$Q(r)\to q_*=\int_{x_0}^\infty B(x)\,dx$ as $r\downarrow0$.
Moreover, $Q=0$ on $[\delta e^{-2},\delta]$. By differentiation,
$a(r)=B(L(r))$ and $\widehat\partial_r a(r)=-B'(L(r))$, so that
\begin{equation*}
	|a(r)|\leq\min\{\omega(r),\lambda^2(r)\},\qquad
	|\widehat\partial_r a(r)|\leq C\lambda(r)\min\{\omega(r),\lambda^2(r)\}.
\end{equation*}
Thus, $Q$ is admissible with $I=[-1,1]$ and satisfies
\eqref{eq:dini-profile-bounds}. By monotonicity,
\begin{equation*}
	D_Q(h)=q_*-Q(h)=\int_{L(h)}^\infty B(y)\,dy.
\end{equation*}
Making the substitution $h=e^{-x}$ and applying Tonelli's theorem gives
\begin{equation}\label{eq:dini-moment-tail}
	\begin{aligned}
		\mathcal J_1(D_Q)
		&=\int_0^\delta D_Q(h)\,\frac{dh}{h}
		=\int_{x_0}^\infty\int_x^\infty B(y)\,dy\,dx\\
		&=\int_{x_0}^\infty(y-x_0)B(y)\,dy=\infty,
	\end{aligned}
\end{equation}
since $\int_{x_0}^\infty B(y)\,dy<\infty$ and
$\int_{x_0}^\infty yB(y)\,dy=\infty$. This proves \eqref{eq:dini-profile}
and supplies the profile announced after \eqref{eq:dini-profile-bounds}.

\begin{proof}[Proof of Theorem \ref{intro:dini}]
	Let $(\omega,Q)$ satisfy \eqref{eq:dini-modulus}--\eqref{eq:dini-profile-bounds}, with $Q$ admissible and smooth away from the origin, and let $0<\varepsilon\leq\varepsilon_0(T)$, where $\varepsilon_0(T)$ is given by \eqref{eq:finite-horizon-threshold}. Observe that \eqref{eq:dini-profile-bounds} gives both \eqref{eq:mod-control} and \eqref{eq:mod-ass}.

	\paragraph{\bf Initial geometry.}
	The initial tangent is given by \eqref{eq:initial-tangent}, which is equal to $e(\theta+\varepsilon b(\theta))$ for $|\theta|\leq\delta$. Thus, Lemma \ref{lem:scale-initial} gives that
	\begin{equation*}
		\gamma_0^\varepsilon\in C^{1,\omega}(\T)\cap C^\infty_{\loc}(\T\setminus\{0\}),\qquad \norm{\gamma_0^\varepsilon-\gamma_{\mathrm{circ}}}_{C^{1,\omega}(\T)}\leq C\varepsilon,
	\end{equation*}
	which proves (i).

	\paragraph{\bf Persistence of $C^1$ regularity.}
	By Theorem \ref{thm:general}, the Yudovich evolution is a patch whose boundary has the material parametrization $\gamma^\varepsilon(t,\cdot)$, uniformly in $C^{1,\beta}_{\loc}(\T\setminus\{0\})$. Moreover, since $q_-=q_+$, by \eqref{eq:dini-profile}, Proposition \ref{prop:limiting-directions} shows that $\gamma^\varepsilon(t,\cdot)$ is a regular $C^1$ parametrization across the marked point. Therefore, we have that $\gamma^\varepsilon(t,\cdot)\in C^1(\T)$, for every $t\in[0,T]$, which proves (ii).

	\paragraph{\bf Loss and recovery of Dini regularity.}
	By \eqref{eq:dini-profile}, we have that $\mathcal J_1(D_Q)=\infty$.
	Proposition \ref{thm:law} therefore gives \eqref{eq:unified-loss},
	which proves (iii) and completes the proof of the theorem.
\end{proof}

\section*{Funding and Acknowledgments}
    J. C. C., M. M and J.M. are supported by the grant ``Análisis y Ecuaciones en Derivadas Parciales'' (Ref. PID2024-155320NB-I00) of the Spanish Ministry of Science, Innovation and Universities and by grant ``Anàlisi real i complexa i equacions en derivades parcials (Ref. 2025 SGR 01602) of the Agència de Gestió d'Ajuts Universitaris i de Recerca.
    H. H.  acknowledges support from the BAGEP Award of the Science Academy, T\"urkiye.

\section*{Declaration on the use of AI}
During the preparation of this manuscript, the authors used
ChatGPT (OpenAI) and Claude (Anthropic) as research assistance
tools to explore possible proof strategies, develop and refine
intermediate arguments, and improve the mathematical exposition.
The authors critically reviewed the AI-generated material,
independently verified the mathematical results and proofs,
and assume full responsibility for the content of the manuscript.

\phantomsection
\addcontentsline{toc}{section}{\refname}
\bibliographystyle{amsplain}
\bibliography{references}

@article{BC,
  AUTHOR = {Bertozzi, Andrea L. and Constantin, Peter},
     TITLE = {Global regularity for vortex patches},
   JOURNAL = {Comm. Math. Phys.},
  FJOURNAL = {Communications in Mathematical Physics},
    VOLUME = {152},
      YEAR = {1993},
    NUMBER = {1},
     PAGES = {19--28},
      ISSN = {0010-3616,1432-0916},
   MRCLASS = {35Q35 (76C99)},
  MRNUMBER = {1207667},
MRREVIEWER = {A.\ Elcrat},
       URL = {http://projecteuclid.org/euclid.cmp/1104252307},
}

@article{ZHR1979,
  author  = {Zabusky, N. J. and Hughes, M. H. and Roberts, K. V.},
  title   = {Contour dynamics for the {Euler} equations in two dimensions},
  journal = {J. Comput. Phys.},
  volume  = {30},
  number  = {1},
  pages   = {96--106},
  year    = {1979},
  doi     = {10.1016/0021-9991(79)90089-5}
}

@article{Chemin,
    AUTHOR = {Chemin, Jean-Yves},
     TITLE = {Persistance de structures g\'eom\'etriques dans les fluides
              incompressibles bidimensionnels},
   JOURNAL = {Ann. Sci. \'Ecole Norm. Sup. (4)},
  FJOURNAL = {Annales Scientifiques de l'\'Ecole Normale Sup\'erieure.
              Quatri\`eme S\'erie},
    VOLUME = {26},
      YEAR = {1993},
    NUMBER = {4},
     PAGES = {517--542},
      ISSN = {0012-9593},
   MRCLASS = {35Q35 (76C05)},
  MRNUMBER = {1235440},
MRREVIEWER = {Paolo\ Secchi},
       URL = {http://www.numdam.org/item?id=ASENS_1993_4_26_4_517_0},
}

@article{CMOV,
    AUTHOR = {Cantero, Juan Carlos and Mateu, Joan and Orobitg, Joan and
              Verdera, Joan},
    TITLE = {The regularity of the boundary of vortex patches for some
              nonlinear transport equations},
   JOURNAL = {Analysis \& PDE},
   VOLUME = {16},
   YEAR = {2023},
   NUMBER = {7},
   PAGES = {1621--1650},
   DOI = {10.2140/apde.2023.16.1621},
}

@article{HMW,
	title={Global bifurcation of rotating vortex patches},
	author={Hassainia, Zineb and Masmoudi, Nader and Wheeler, Miles H.},
	journal={Communications on Pure and Applied Mathematics},
	volume={73},
	number={9},
	pages={1933--1980},
	year={2020},
	publisher={Wiley Online Library}
}

@article{KL,
  title={Illposedness of ${C}^2$ Vortex Patches},
  author={Kiselev, Alexander and Luo, Xiaoyutao},
  journal={Archive for Rational Mechanics and Analysis},
  volume={247},
  number={3},
  pages={57},
  year={2023},
  publisher={Springer},
  doi={10.1007/s00205-023-01892-7}
}

@article{Verdera,
    AUTHOR = {Verdera, Joan},
     TITLE = {The global regularity of vortex patches revisited},
   JOURNAL = {Adv. Math.},
  FJOURNAL = {Advances in Mathematics},
    VOLUME = {416},
      YEAR = {2023},
     PAGES = {Paper No. 108917, 15},
      ISSN = {0001-8708,1090-2082},
   MRCLASS = {35Q31 (35Q35 35Q49 42B20)},
  MRNUMBER = {4549427},
       DOI = {10.1016/j.aim.2023.108917},
       URL = {https://doi.org/10.1016/j.aim.2023.108917},
}

@book{Chemin1995,
  author    = {Chemin, Jean-Yves},
  title     = {Fluides parfaits incompressibles},
  series    = {Ast\'erisque},
  number    = {230},
  publisher = {Soci\'et\'e Math\'ematique de France},
  address   = {Paris},
  year      = {1995},
  pages     = {192},
  language  = {French},
  url       = {https://www.numdam.org/item/AST_1995__230__1_0/}
}

@book {Bertozzi,
    AUTHOR = {Bertozzi, Andrea L.},
     TITLE = {Existence, uniqueness, and a characterization of solutions to
              the contour dynamics equation},
      NOTE = {Thesis (Ph.D.)--Princeton University},
 PUBLISHER = {ProQuest LLC, Ann Arbor, MI},
      YEAR = {1991},
     PAGES = {174},
   MRCLASS = {99-05},
  MRNUMBER = {2686124},
       URL =
              {http://gateway.proquest.com/openurl?url_ver=Z39.88-2004&rft_val_fmt=info:ofi/fmt:kev:mtx:dissertation&res_dat=xri:pqdiss&rft_dat=xri:pqdiss:9127056},
}

@article {CT,
    AUTHOR = {Constantin, Peter and Titi, Edriss S.},
     TITLE = {On the evolution of nearly circular vortex patches},
   JOURNAL = {Comm. Math. Phys.},
  FJOURNAL = {Communications in Mathematical Physics},
    VOLUME = {119},
      YEAR = {1988},
    NUMBER = {2},
     PAGES = {177--198},
      ISSN = {0010-3616,1432-0916},
   MRCLASS = {76C05 (76E30)},
  MRNUMBER = {968694},
MRREVIEWER = {Charles\ J.\ Amick},
       URL = {http://projecteuclid.org/euclid.cmp/1104162397},
}

@article {Danchin,
    AUTHOR = {Danchin, Rapha\"el},
     TITLE = {{\'E}volution temporelle d'une poche de tourbillon singuli\`ere},
   JOURNAL = {Comm. Partial Differential Equations},
  FJOURNAL = {Communications in Partial Differential Equations},
    VOLUME = {22},
      YEAR = {1997},
    NUMBER = {5-6},
     PAGES = {685--721},
      ISSN = {0360-5302,1532-4133},
   MRCLASS = {35Q30 (35K55 76C05)},
  MRNUMBER = {1452164},
MRREVIEWER = {Hamid\ Bellout},
       DOI = {10.1080/03605309708821280},
       URL = {https://doi.org/10.1080/03605309708821280},
}

@article {DanchinCusp,
    AUTHOR = {Danchin, Rapha\"el},
     TITLE = {{\'E}volution d'une singularit\'e{} de type cusp dans une poche
              de tourbillon},
   JOURNAL = {Rev. Mat. Iberoamericana},
  FJOURNAL = {Revista Matem\'atica Iberoamericana},
    VOLUME = {16},
      YEAR = {2000},
    NUMBER = {2},
     PAGES = {281--329},
      ISSN = {0213-2230},
   MRCLASS = {35Q35 (76B03)},
  MRNUMBER = {1809342},
MRREVIEWER = {Denis\ Serre},
       DOI = {10.4171/RMI/276},
       URL = {https://doi.org/10.4171/RMI/276},
}

@article {EJ1,
    AUTHOR = {Elgindi, Tarek M. and Jeong, In-Jee},
     TITLE = {On singular vortex patches, {I}: {W}ell-posedness issues},
   JOURNAL = {Mem. Amer. Math. Soc.},
  FJOURNAL = {Memoirs of the American Mathematical Society},
    VOLUME = {283},
      YEAR = {2023},
    NUMBER = {1400},
     PAGES = {v+89},
      ISSN = {0065-9266,1947-6221},
      ISBN = {978-1-4704-5682-5; 978-1-4704-7401-0},
   MRCLASS = {76B47 (35Q31 37B55 76D03)},
  MRNUMBER = {4537304},
MRREVIEWER = {Francesco\ Fanelli},
       DOI = {10.1090/memo/1400},
       URL = {https://doi.org/10.1090/memo/1400},
}

@article {EJ2,
    AUTHOR = {Elgindi, Tarek M. and Jeong, In-Jee},
     TITLE = {On singular vortex patches, {II}: long-time dynamics},
   JOURNAL = {Trans. Amer. Math. Soc.},
  FJOURNAL = {Transactions of the American Mathematical Society},
    VOLUME = {373},
      YEAR = {2020},
    NUMBER = {9},
     PAGES = {6757--6775},
      ISSN = {0002-9947,1088-6850},
   MRCLASS = {35Q31 (35B30 37N10)},
  MRNUMBER = {4155190},
       DOI = {10.1090/tran/8134},
       URL = {https://doi.org/10.1090/tran/8134},
}

@article{CanteroMagana,
  title={Persistence of ${C}^2$ regularity for aggregation patches},
  author={Cantero, Juan Carlos and Magaña, Marc},
  journal={arXiv preprint arXiv:2611.03258},
  year={2026},
  url = {https://arxiv.org/abs/2611.03258}
}

@article{Magana,
  title   = {Unified theory for regularity persistence of vortex patch boundaries},
  author  = {Magaña, Marc},
  journal = {arXiv preprint arXiv:2608.02033},
  year    = {2026},
  url     = {https://arxiv.org/abs/2608.02033}
}

@article{Serfati,
  author  = {Serfati, Philippe},
  title   = {Une preuve directe d'existence globale des vortex patches 2{D}},
  journal = {C. R. Acad. Sci. Paris S\'er. I Math.},
  fjournal = {Comptes Rendus de l'Acad\'emie des Sciences. S\'erie I. Math\'ematique},
  volume  = {318},
  year    = {1994},
  number  = {6},
  pages   = {515--518},
}

@article{Yudovich,
  author  = {Yudovich, Viktor I.},
  title   = {Non-stationary flows of an ideal incompressible fluid},
  journal = {USSR Comput. Math. Math. Phys.},
  fjournal = {USSR Computational Mathematics and Mathematical Physics},
  volume  = {3},
  year    = {1963},
  number  = {6},
  pages   = {1407--1456},
  note    = {Translated from Zh. Vychisl. Mat. Mat. Fiz. 3 (1963), no. 6, 1032--1066},
  doi     = {10.1016/0041-5553(63)90247-7},
  url     = {https://doi.org/10.1016/0041-5553(63)90247-7},
}

@article{EJo,
  author  = {Elgindi, Tarek M. and Jo, Min Jun},
  title   = {Cusp formation in vortex patches},
  journal = {arXiv preprint arXiv:2504.02705},
  note    = {To appear in Duke Math. J.},
  year    = {2025},
  url     = {https://arxiv.org/abs/2504.02705},
}

@article{HTZ,
  author  = {Huang, De and Tong, Jiajun and Zheng, Xiaopeng},
  title   = {Uniformly rotating vortex patches with 90-degree corners},
  journal = {arXiv preprint arXiv:2608.13134},
  year    = {2026},
  url     = {https://arxiv.org/abs/2608.13134},
}

@article{Lee,
  author  = {Lee, Seungjae},
  title   = {Sharp local well-posedness of {$C^1$} vortex patches},
  journal = {arXiv preprint arXiv:2509.26046},
  year    = {2025},
  url     = {https://arxiv.org/abs/2509.26046},
}

@article{Majda1986,
  author  = {Majda, Andrew},
  title   = {Vorticity and the mathematical theory of
             incompressible fluid flow},
  journal = {Comm. Pure Appl. Math.},
  volume  = {39},
  year    = {1986},
  pages   = {S187--S220},
  doi     = {10.1002/cpa.3160390711}
}

@article{Buttke1989,
  author  = {Buttke, Thomas F.},
  title   = {The observation of singularities in the boundary
             of patches of constant vorticity},
  journal = {Phys. Fluids A},
  volume  = {1},
  number  = {7},
  year    = {1989},
  pages   = {1283--1285},
  doi     = {10.1063/1.857353}
}

@article{DritschelMcIntyre1990,
  author  = {Dritschel, David G. and McIntyre, Michael E.},
  title   = {Does contour dynamics go singular?},
  journal = {Phys. Fluids A},
  volume  = {2},
  number  = {5},
  year    = {1990},
  pages   = {748--753},
  doi     = {10.1063/1.857728}
}

@misc{ElgindiMasmoudi2014,
  author = {Elgindi, Tarek M. and Masmoudi, Nader},
  title  = {Note on the {Euler} equations in {$C^k$} spaces},
  year   = {2014},
  note   = {arXiv:1405.7891}
}

@article{ElgindiMasmoudi2020,
  author  = {Elgindi, Tarek M. and Masmoudi, Nader},
  title   = {{$L^\infty$} ill-posedness for a class of equations
             arising in hydrodynamics},
  journal = {Arch. Ration. Mech. Anal.},
  volume  = {235},
  number  = {3},
  pages   = {1979--2025},
  year    = {2020},
  doi     = {10.1007/s00205-019-01457-7}
}

@article{BourgainLi2015,
  author  = {Bourgain, Jean and Li, Dong},
  title   = {Strong illposedness of the incompressible {Euler}
             equation in integer {$C^m$} spaces},
  journal = {Geom. Funct. Anal.},
  volume  = {25},
  number  = {1},
  year    = {2015},
  pages   = {1--86},
  doi     = {10.1007/s00039-015-0311-1}
}

@article{HmidiLi2019,
  author  = {Hmidi, Taoufik and Li, Dong},
  title   = {Dynamics of one-fold symmetric patches for the
             aggregation equation and collapse to singular measure},
  journal = {Anal. PDE},
  volume  = {12},
  number  = {8},
  year    = {2019},
  pages   = {2003--2065},
  doi     = {10.2140/apde.2019.12.2003}
}

@article{CFMR2005,
  author  = {C{\'o}rdoba, Diego and Fontelos, Marco A.
             and Mancho, Ana M. and Rodrigo, Jos{\'e} L.},
  title   = {Evidence of singularities for a family of
             contour dynamics equations},
  journal = {Proc. Natl. Acad. Sci. USA},
  volume  = {102},
  number  = {17},
  year    = {2005},
  pages   = {5949--5952},
  doi     = {10.1073/pnas.0501977102}
}

@article{Rodrigo2005,
  author  = {Rodrigo, Jos{\'e} Luis},
  title   = {On the evolution of sharp fronts for the
             quasi-geostrophic equation},
  journal = {Comm. Pure Appl. Math.},
  volume  = {58},
  number  = {6},
  year    = {2005},
  pages   = {821--866},
  doi     = {10.1002/cpa.20059}
}

@article{Gancedo2008,
  author  = {Gancedo, Francisco},
  title   = {Existence for the {$\alpha$}-patch model and
             the {QG} sharp front in {Sobolev} spaces},
  journal = {Adv. Math.},
  volume  = {217},
  number  = {6},
  year    = {2008},
  pages   = {2569--2598},
  doi     = {10.1016/j.aim.2007.10.010}
}

@article{CCG2018,
  author  = {C{\'o}rdoba, Antonio and C{\'o}rdoba, Diego
             and Gancedo, Francisco},
  title   = {Uniqueness for {SQG} patch solutions},
  journal = {Trans. Amer. Math. Soc. Ser. B},
  volume  = {5},
  year    = {2018},
  pages   = {1--31},
  doi     = {10.1090/btran/20}
}

@article{GNP2022,
  author  = {Gancedo, Francisco and Nguyen, Huy Q.
             and Patel, Neel},
  title   = {Well-posedness for {SQG} sharp fronts
             with unbounded curvature},
  journal = {Math. Models Methods Appl. Sci.},
  volume  = {32},
  number  = {13},
  year    = {2022},
  pages   = {2551--2599},
  doi     = {10.1142/S0218202522500610}
}

@article{KiselevLuo2025,
  author  = {Kiselev, Alexander and Luo, Xiaoyutao},
  title   = {The {$\alpha$}-{SQG} patch problem is illposed
             in {$C^{2,\beta}$} and {$W^{2,p}$}},
  journal = {Comm. Pure Appl. Math.},
  volume  = {78},
  number  = {4},
  year    = {2025},
  pages   = {742--820},
  doi     = {10.1002/cpa.22236}
}

@article{chen2026,
      title={On {SQG} Patches with ${H}^2$ Regularity}, 
      author={Shaoqing Chen and Yongzhong Sun},
      year={2026},
       journal = {arXiv preprint arXiv:2611.31923},
      url={https://arxiv.org/abs/2611.31923}, 
}

@misc{Soler2026,
  author        = {Soler, Juan},
  title         = {Euler vortex patches beyond {D}ini regularity},
  year          = {2026},
  eprint        = {2612.27154},
  archivePrefix = {arXiv},
  primaryClass  = {math.AP},
  note          = {arXiv:2612.27154}
}
\end{document}